\pdfoutput=1
\documentclass[reqno]{amsart}

\usepackage{a4wide}
\usepackage{amsfonts}
\usepackage{amsmath}
\usepackage{amssymb}
\usepackage{mathtools}
\usepackage{enumitem}
\usepackage{xcolor}
\usepackage{graphicx}
\usepackage{booktabs}
\usepackage{bm}
\usepackage{upgreek}
\usepackage[square,numbers,sort&compress]{natbib}

\usepackage{hyperref}
\hypersetup{colorlinks=true,linkcolor=blue,citecolor=red}
\allowdisplaybreaks

\newtheorem{theorem}{Theorem}[section]
\newtheorem{lemma}[theorem]{Lemma}
\newtheorem{corollary}[theorem]{Corollary}
\newtheorem{proposition}[theorem]{Proposition}

\theoremstyle{definition}
\newtheorem{definition}[theorem]{Definition}

\numberwithin{equation}{section}
\numberwithin{table}{section}

\newcommand{\mc}{\mathcal}

\newcommand{\E}{\mathbb{E}}
\newcommand{\Sp}{\mathbb{S}}

\newcommand{\loc}{\operatorname{loc}}
\newcommand{\osc}{\operatorname*{osc}}
\newcommand{\tr}{\operatorname{tr}}
\newcommand{\diag}{\operatorname{diag}}
\newcommand{\sym}{\operatorname{sym}}
\newcommand{\sgn}{\operatorname{sgn}}
\newcommand{\spn}{\operatorname{span}}
\newcommand{\He}{\mathrm{He}}

\renewcommand{\div}{\operatorname{div}}

\begin{document}
\title[The $C^{p'}$-regularity conjecture]{Proof of the $C^{p'}$-regularity conjecture}

\author{Taehun Lee}\address{Department of Mathematics, Konkuk University, Seoul, 05029, Republic of Korea} \email{taehun@konkuk.ac.kr}

\author{Jehan Oh}\address{Department of Mathematics, Kyungpook National University, Daegu, 41566, Republic of Korea} \email{jehan.oh@knu.ac.kr}


\begin{abstract}
For $n\ge 2$ and $p>2$, we prove that the gradient of any weak solution of the $p$-Poisson equation is locally H\"older continuous with the sharp exponent $1/(p-1)$ when the right-hand side is bounded. This proves the $C^{p'}$-regularity conjecture. More generally, if the right-hand side belongs to $L^q$ for $q\in(n,\infty]$, we obtain the optimal gradient H\"older exponent $(1-n/q)/(p-1)$. Both estimates follow from a Liouville theorem for entire $p$-harmonic functions. We prove the Liouville theorem using a weighted Hessian estimate in Gaussian variables for $p$ near $2$ and a two-point maximum principle for the remaining exponents. We verify certain inequalities with computer assistance.
\end{abstract}
\maketitle

\section{\bf Introduction}\label{sec: introduction}
For $p>2$ and an open set $\Omega\subset\mathbb{R}^{n}$ with $n\geq2$, we study weak solutions of the $p$-Poisson equation
\begin{equation}\label{eq: p-Poisson}
-\Delta_pu: = -\div\bigl(|Du|^{p-2}Du\bigr) = f\quad\text{in }\Omega.
\end{equation}
The ellipticity of the $p$-Laplacian fails at points where $Du$ vanishes, and solutions are not twice differentiable in general. By classical results of Ural'tseva \cite{Ura68}, Uhlenbeck \cite{Uhl77}, Evans \cite{Eva82} and Lewis \cite{Lew83} for $p$-harmonic functions, and of DiBenedetto \cite{DiB83} and Tolksdorf \cite{Tol84} for more general equations, weak solutions with a bounded right-hand side belong to $C^{1,\eta}_{\loc}(\Omega)$ for some $\eta\in(0,1)$ depending only on $n$ and $p$. The largest possible value of $\eta$ is suggested by the function $|x|^{p'}$, where $p': = \frac{p}{p-1}$. Its $p$-Laplacian is the constant $n(p')^{p-1}$, whereas its gradient has modulus $p'|x|^{\frac{1}{p-1}}$ and is H\"older continuous at the origin with exponent $\frac{1}{p-1}$ and no larger exponent. Hence the regularity
$$
C^{p'} = C^{1,\frac{1}{p-1}}
$$
is the best that can hold for all solutions with a bounded right-hand side. The $C^{p'}$-regularity conjecture, a well known open problem in the regularity theory of degenerate elliptic equations \cite{ATU17,ATU18}, states that this regularity holds: every weak solution $u\in W^{1,p}_{\loc}(\Omega)$ of \eqref{eq: p-Poisson} with $f\in L^\infty_{\loc}(\Omega)$ belongs to $C^{1,\frac{1}{p-1}}_{\loc}(\Omega)$.

The conjecture is known to hold in the plane. Lindgren and Lindqvist \cite{LL17} proved that planar solutions are of class $C^{1,\frac{1}{p-1}-\delta}$ for every $\delta>0$; see also \cite{KM12}. Ara\'ujo, Teixeira and Urbano \cite{ATU17} then established the conjecture for $n = 2$ and all $p>2$, and another proof was given by da Silva \cite{dS26}. The planar theory relies on the work of Iwaniec and Manfredi \cite{IM89}, who determined the optimal H\"older exponent for the gradients of planar $p$-harmonic functions, namely solutions of \eqref{eq: p-Poisson} with $f\equiv0$. This exponent is explicit and strictly larger than $\frac{1}{p-1}$, and a quantitative estimate above $\frac{1}{p-1}$ follows from the results of Baernstein and Kovalev \cite{BK05}. These tools are complex-analytic and have no counterpart in higher dimensions.

In every dimension, the conjecture reduces to a statement for $p$-harmonic functions. Using an idea of Teixeira \cite{Tei14}, Ara\'ujo, Teixeira and Urbano \cite{ATU17} showed that the optimal estimate for bounded right-hand sides follows once $p$-harmonic functions satisfy uniform interior $C^{1,\alpha}$ estimates for some exponent $\alpha$ strictly larger than $\frac{1}{p-1}$; see also \cite[Theorem 2]{ATU18}, \cite[Theorem A]{LL26} and \cite[Proposition 3.2]{MWZ26b}. The question is therefore whether the gradients of $p$-harmonic functions in $\mathbb{R} ^{n}$ are more regular than the gradient of $|x|^{p'}$, and as stated in \cite{ATU17}, very little is known about the optimal exponent for $n\geq3$. A positive answer was known only in special cases. The conjecture holds for radially symmetric solutions \cite{ATU18} and for axis-symmetric solutions \cite{Oh26}. Pimentel, Rampasso and Santos \cite{PRS20} established $C^{1,\gamma}$ estimates for any given $\gamma\in(0,1)$ when $p$ is sufficiently close to $2$, depending on $n$ and $\gamma$. Lee and Lee \cite{LL26} proved the conjecture in all dimensions for $2<p<2  +  \varepsilon_n$ with some $\varepsilon_n>0$ and determined the first order asymptotic behavior of the optimal exponent as $p\searrow2$. Ma, Wang and Zhu \cite{MWZ26} proved it for $n\geq3$ and $p\geq p_0(n)$ for a threshold that is not explicit. We also mention the recent work of Sobral, Teixeira and Urbano \cite{STU26}, showing that the qualitative and quantitative optimal exponents coincide. For $n\geq3$ and exponents between the two regimes of \cite{LL26} and \cite{MWZ26}, the conjecture has been open.

In this paper we give a positive answer to the $C^{p'}$-regularity conjecture in every dimension and for every $p>2$.

\begin{theorem}\label{thm: conjecture}
Let $n\geq2$ and $p>2$. If $u\in W^{1,p}(B_1)$ is a weak solution of \eqref{eq: p-Poisson} in $B_1$ with $f\in L^\infty(B_1)$, then
$$
u\in C^{1,\frac{1}{p-1}}_{\loc}(B_1)
$$
and
$$
\|u\|_{C^{1,\frac{1}{p-1}}(\overline{B}_{1/2})}\leq C\left(\|u\|_{L^{p}(B_1)}+\|f\|_{L^\infty(B_1)}^{\frac{1}{p-1}}\right),
$$
where $C>0$ depends only on $n$ and $p$.
\end{theorem}

The exponent in Theorem \ref{thm: conjecture} is optimal, as seen from the example $u(x) = |x|^{p'}$. The key to the proof is the following regularity result for $p$-harmonic functions, which is of independent interest.

\begin{theorem}\label{thm: main A}
There exists an absolute constant $c_0\in(0,1)$ with the following property. Let $n\geq2$ and $p>2$, and set
\begin{equation}\label{eq: alpha star}
\alpha_*(p): = \frac{1+c_0\min\{p-2,1\}}{p-1}.
\end{equation}
Then there exist an exponent $\alpha\in(\alpha_*(p),1)$ depending only on $p$ and a constant $C>0$ depending only on $n$ and $p$ such that
\begin{equation}\label{eq: main estimate}
[Du]_{C^{0,\alpha}(B_{1/2})}\leq C\,\|u\|_{L^\infty(B_1)}
\end{equation}
for every bounded $p$-harmonic function $u$ in $B_1$.
\end{theorem}

The content of Theorem \ref{thm: main A} is that the exponent in \eqref{eq: main estimate} is strictly larger than $\frac{1}{p-1}$ by the definite amount $\alpha_*(p)-\frac{1}{p-1} = \frac{c_0\min\{p-2,1\}}{p-1}$, where $c_0$ depends neither on $n$ nor on $p$. The constant $C$ is obtained by compactness, and its dependence on the dimension is not explicit. For $p$ near $2$ the improvement is proportional to $p-2$. This has the correct order, since by \cite{LL26} the optimal exponent is larger than $\frac{1}{p-1}$ by $(\frac12  +  o(1))(p-2)$ as $p\searrow2$. For large $p$ the theorem yields exponents of order $\frac1p$. The optimal exponent is expected to be much larger in this regime. It is conjectured to be at least $\frac13$ for all $p$, see \cite{KM14}, and for fixed $n\geq3$ it is known to be larger than every multiple of $\frac1p$ as $p\to\infty$ by \cite[Corollary 8.2]{MWZ26}. We do not study the optimal exponent in this paper. The value of $c_0$ is not explicit, since it comes from the stability of finitely many strict inequalities. For $n = 2$, an estimate of the form \eqref{eq: main estimate} with an explicit exponent larger than $\frac{1}{p-1}$ was proved in \cite[Proposition 2]{ATU17} using the results of \cite{BK05}, and our proof is independent of those works.

We also establish optimal gradient H\"older estimates for right-hand sides in $L^{q}$ for every $q>n$.

\begin{theorem}\label{thm: main B}
Let $n\geq2$, $p>2$ and $n<q\leq\infty$, let $\Omega\subset\mathbb{R}^{n}$ be open, let $f\in L^{q}_{\loc}(\Omega)$, and let $u\in W^{1,p}_{\loc}(\Omega)$ be a weak solution of \eqref{eq: p-Poisson}. Then $u\in C^{1,\alpha_q}_{\loc}(\Omega)$ with
$$
\alpha_q: = \frac{1}{p-1}\Bigl(1-\frac nq\Bigr).
$$
Moreover, there exists a constant $C>0$ depending only on $n$, $p$ and $q$ such that
\begin{equation}\label{eq: main estimate B}
[Du]_{C^{0,\alpha_q}(B_R(x_0))}\leq C\left(R^{-1-\alpha_q}\osc_{B_{4R}(x_0)}u+\|f\|_{L^{q}(B_{4R}(x_0))}^{\frac{1}{p-1}}\right)
\end{equation}
for every ball $B_{4R}(x_0)\subset\subset\Omega$.
\end{theorem}

For $n<q<\infty$ the exponent $\alpha_q$ is also optimal. Indeed, for $\alpha\in(\alpha_q,1)$ the $p$-Laplacian of $|x|^{1+\alpha}$ is a multiple of $|x|^{\alpha(p-1)-1}$, which lies in $L^{q}_{\loc}$, whereas the gradient of this function is not H\"older continuous with any exponent larger than $\alpha$. In the plane, the corresponding result for $q<\infty$ is due to Lindgren and Lindqvist \cite{LL17}. Both sides of \eqref{eq: main estimate B} scale in the same way.

Finally, Theorem \ref{thm: main A} implies a Liouville theorem for entire $p$-harmonic functions whose growth is allowed to be slightly larger than that of $|x|^{p'}$.

\begin{corollary}\label{cor: Liouville}
Let $n\geq2$ and $p>2$, and let $\alpha_*(p)$ be given by \eqref{eq: alpha star}. If $u$ is an entire $p$-harmonic function in $\mathbb{R} ^{n}$ and $|u(x)|\leq C_0(1  +  |x|^{1+\alpha_*(p)})$ for some constant $C_0$ and all $x\in\mathbb{R}^{n}$, then $u$ is affine.
\end{corollary}

Liouville theorems of this type are known for growth exponents below the exponent of the interior $C^{1,\beta}$ estimate \cite[Theorem 2.1]{KSZ07}, in the plane with the sharp growth order \cite[Theorem 2.5]{KSZ07}, and for $n\geq3$ with growth order $1+\frac{B}{p-1}$ for any fixed $B$ when $p$ is sufficiently large depending on $n$ and $B$ \cite[Theorem 1.1]{MWZ26}.

We briefly outline the main ideas of the proofs. A blow-up argument at carefully chosen scales, in the spirit of \cite{ATU18,LL26} and \cite[Proposition 8.1]{MWZ26}, shows that if a gradient H\"older estimate with exponent $\gamma$ fails, either for $p$-harmonic functions or for the equation with right-hand side in $L^{q}$ and $\gamma\leq\frac{1}{p-1}(1-\frac nq)$, then there exists a non-affine entire $p$-harmonic function $u$ satisfying
\begin{equation}\label{eq: intro Holder}
[Du]_{C^{0,\beta}(\mathbb{R} ^{n})}\leq1\quad\text{for some }\beta\in(0,\gamma].
\end{equation}
All these results therefore follow from the statement that no such functions exist when $\gamma$ is slightly larger than $\frac{1}{p-1}$, which we call the Liouville property. The main difficulty is that a function satisfying \eqref{eq: intro Holder} has no additional structure. It need not be homogeneous or symmetric, its critical set may be large, and the exponent $\beta$ is unknown. We prove the Liouville property by three different arguments, for $2<p\leq\frac{113}{50}$, for $\frac{113}{50}\leq p\leq14$, and for $p\geq14$. In each case the dimension enters only through compactness arguments, and the key inequalities are independent of it.

For $p$ near $2$, the normalized equation $\Delta u  +  (p-2)|Du|^{-2}\,Du\cdot D^{2}u\,Du = 0$ is a perturbation of the Laplace equation, and the classical approach to such equations uses Cordes conditions and estimates of Miranda--Talenti type for the full Hessian \cite{Cor56,Tal65}. We prove a weighted estimate of this kind, where the weight is a power of $|x|$ suitable for the growth order $1+\sigma$ of the solution, and which yields the Liouville property via a logarithmic cutoff. The key point is that the estimate is needed up to $\sigma = \frac{1}{p-1}$ and slightly above, where the perturbation is no longer small compared to the distance from $1+\sigma$ to the degree of quadratic harmonic polynomials. We analyze this regime in Gaussian variables, where scaling acts by translations and the Hermite decomposition separates each polynomial degree. The estimate then reduces to an inequality for a single symmetric matrix with zero trace, which represents the quadratic part, and an arbitrary field of unit vectors, which represents the direction of the gradient. This inequality is proved by testing against explicit Hermite polynomials of degree at most four constructed from the eigenvalues of the matrix.

For the remaining exponents we use a maximum principle for a function of two points. For an entire solution with \eqref{eq: intro Holder}, we maximize an expression of the form
$$
\frac{\sqrt{|Du(x_0)||Du(x_1)|}\;s^\kappa\,\mc{B}}{|x_1-x_0|^\beta}
$$
over all pairs of points, where $s$ is half the distance between the directions of the two gradients, $\kappa$ is a positive exponent, and $\mc{B}$ is a positive weight depending on these directions and on the direction of $x_1-x_0$. At a maximizing pair, the second derivatives in the $2n$ variables $(x_0,x_1)$ form a non-positive matrix, and we contract this matrix with the covariance matrix of a pair of random directions. If each of the two directions has the covariance of the linearized equation at the corresponding point, then the third derivatives of $u$ are removed by differentiating the equation. The correlation between the two directions is not prescribed by this requirement, and it can be chosen depending on the geometry of the pair. Two-point arguments of this type go back to the doubling of variables for viscosity solutions \cite{IL90} and to couplings of diffusions \cite{LR86}, and they have led to sharp results for moduli of continuity \cite{AC11,And15} and to regularity results for equations of $p$-Laplacian type \cite{LP18,APR17}. The new features here are the weight $\mc{B}$, whose logarithm is a polynomial in the scalar products of the three directions, and the systematic optimization of the correlation. With these ingredients, the second order condition fails for every possible value of the Hessians of $u$ at the two points, which is a matrix inequality of fixed size, independent of the dimension.

For large $p$ this scheme must be modified. The second order condition contains a term arising from the dependence of the coefficients on the gradient, which is proportional to $p-2$. We replace $|x_1-x_0|$ by a modified distance in which displacements along the two gradients are discounted, and for which this term cancels. After this cancellation, the whole range $p\geq14$ is described by a compact set of parameters with $(p-2)^{-\frac12}$ as one of the coordinates, and the endpoint $p = \infty$ is included as a limit.

The matrix inequalities to which the two-point argument is reduced depend on four real parameters, and we verify them with computer assistance. This concerns Lemmas \ref{lem: verification intermediate} and \ref{lem: verification large}, and only these two statements of Sections \ref{sec: two-point}--\ref{sec: large}. We cover the parameter set with about $4.5$ million boxes. On each box we use interval arithmetic with integers to certify the positivity of matrices of order at most seven. Appendix \ref{app: verification} gives the details. See \cite{GS19,Tuc11} for background on proofs of this kind. The polynomials in the weights and the correlations were found by numerical optimization, which plays no role in the proof. The argument for $p\leq\frac{113}{50}$ is of a different nature. It involves no covering, but it requires the numerical values of $105$ explicit integrals to four decimal places and the signs of the Bernstein coefficients of finitely many polynomials in one variable. All other steps of the paper are carried out by hand.

The paper is organized as follows. In Section \ref{sec: reduction} we collect the classical estimates and prove the reduction to entire solutions. Section \ref{sec: gaussian} treats the exponents $p\leq\frac{113}{50}$. In Section \ref{sec: two-point} we establish the existence of maximizing pairs and the second order condition, which are applied to $\frac{113}{50}\leq p\leq14$ in Section \ref{sec: intermediate} and to $p\geq14$ in Section \ref{sec: large}. The main results are proved in Section \ref{sec: proofs}.

\section{\bf Reduction to the Liouville property}\label{sec: reduction}
We fix our notation and recall the classical estimates. We then show that the failure of a gradient H\"older estimate yields a non-affine entire $p$-harmonic function whose gradient is globally H\"older continuous. The remainder of the paper rules out such functions.

Throughout the paper $n\geq2$ and $p>2$. Let $B_r(x_0)$ denote the open ball of radius $r>0$ centered at $x_0$, and set $B_r: = B_r(0)$. Let $\mathbb{S}^{n-1}$ be the unit sphere in $\mathbb{R}^{n}$ and $e_1,\dots,e_n$ the standard basis vectors. For a set $U$, a function $g$ on $U$ valued in a Euclidean space, and $\gamma\in(0,1]$, we define
$$
\osc_U g: = \sup_U g-\inf_U g\qquad\text{and}\qquad [g]_{C^{0,\gamma}(U)}: = \sup_{x,y\in U,\,x\neq y}\frac{|g(x)-g(y)|}{|x-y|^\gamma},
$$
where the oscillation is used only for real-valued functions. For matrices $M$ and $N$ of the same size we write $M:N: = \tr(M^\top N)$ and $|M|: = (M:M)^{\frac12}$. For a square matrix $M$ and vectors $\xi,\zeta$ we write $M[\xi,\zeta]: = \xi\cdot M\zeta$ and $M[\xi]: = M[\xi,\xi]$. For symmetric matrices, $M>0$ and $M\geq0$ mean that $M$ is positive definite and positive semi-definite, respectively. The identity matrix is denoted by $I$, and $\E $ denotes expectation. Throughout, $C$ denotes a positive constant that may change from line to line and whose dependence is specified when needed.

For $\xi\in\mathbb{R} ^{n}$ we set $\mc{A}(\xi): = |\xi|^{p-2}\xi$, and for a unit vector $\nu\in\mathbb{R}^{n}$ we define
$$
A_\nu: = I  +  (p-2)\nu\otimes\nu\qquad\text{and}\qquad \Pi_\nu: = I-\nu\otimes\nu.
$$
Then $D\mc{A}(\xi) = |\xi|^{p-2}A_\nu$ with $\nu = \frac{\xi}{|\xi|}$ for every $\xi\neq0$, and $|\zeta|^{2}\leq A_\nu[\zeta]\leq(p-1)|\zeta|^{2}$ for every $\zeta\in\mathbb{R} ^{n}$. Let $\Omega\subset\mathbb{R}^{n}$ be open and let $f\in L^{q}_{\loc}(\Omega)$ with $n<q\leq\infty$. A function $u\in W^{1,p}_{\loc}(\Omega)$ is a weak solution of \eqref{eq: p-Poisson} if
$$
\int_\Omega\mc{A}(Du)\cdot D\varphi\,dx = \int_\Omega f\varphi\,dx
$$
for every $\varphi\in C_c^\infty(\Omega)$, and $u$ is called $p$-harmonic in $\Omega$ if it is a weak solution with $f\equiv0$. A $p$-harmonic function in $\mathbb{R} ^{n}$ is called entire. If $u$ is a weak solution of \eqref{eq: p-Poisson}, $Q$ is an orthogonal matrix, $x_0\in\mathbb{R}^{n}$, and $r,\lambda>0$, then $x\mapsto\lambda^{-1}(u(x_0+rQx)-u(x_0))$ is a weak solution, in the corresponding domain, of the equation with right-hand side
\begin{equation}\label{eq: scaling}
x\longmapsto\frac{r^{p}}{\lambda^{p-1}}f(x_0+rQx).
\end{equation}

The next lemma states the classical interior estimates in a scale-invariant form. In view of this lemma, we always identify a weak solution with its continuously differentiable representative.

\begin{lemma}\label{lem: classical estimate}
Let $n<q\leq\infty$. There exist constants $\eta\in(0,1)$ and $C>0$ depending only on $n$, $p$ and $q$ such that the following holds. Let $u\in W^{1,p}_{\loc}(B_R(x_0))$ be a weak solution of $-\Delta_pu = f$ in $B_R(x_0)$ with $f\in L^{q}(B_R(x_0))$. Then $u\in C^{1,\eta}_{\loc}(B_R(x_0))$ and
\begin{equation}\label{eq: classical estimate}
\sup_{B_{R/2}(x_0)}|Du|  +  R^\eta[Du]_{C^{0,\eta}(B_{R/2}(x_0))}\leq C\Bigl(R^{-1}\osc_{B_R(x_0)}u+\bigl(R^{1-\frac nq}\|f\|_{L^{q}(B_R(x_0))}\bigr)^{\frac{1}{p-1}}\Bigr).
\end{equation}
\end{lemma}
\begin{proof}
Weak solutions are locally bounded by \cite[Theorems 1 and 2]{Ser64} when $p\leq n$ and by the Morrey embedding when $p>n$, and bounded weak solutions are of class $C^{1,\eta}_{\loc}$ by \cite{DiB83,Tol84} for $q = \infty$ and by \cite[Theorem 1.1]{AZ20} for $n<q<\infty$. These results yield an exponent $\eta\in(0,1)$ depending only on $n$, $p$ and $q$, and bound the H\"older semi-norm of the gradient on compact subsets in terms of the $W^{1,p}$ norm of the solution and the $L^{q}$ norm of the right-hand side on a larger set. Let $\widetilde{u}$ be a weak solution of $-\Delta_p\widetilde{u} = \widetilde{f}$ in $B_1$ with $0\leq\widetilde{u}\leq1$ and $\|\widetilde{f}\|_{L^{q}(B_1)}\leq1$. Then the norm of $D\widetilde{u}$ in $L^{p}(B_{3/4})$ is bounded by the Caccioppoli inequality, and the supremum of $|D\widetilde{u}|$ over $B_{1/2}$ is bounded by its average and its oscillation. Hence there exists a constant $C>0$ depending only on $n$, $p$ and $q$ such that
$$
\sup_{B_{1/2}}|D\widetilde{u}|+[D\widetilde{u}]_{C^{0,\eta}(B_{1/2})}\leq C
$$
for all such functions $\widetilde{u}$. To prove \eqref{eq: classical estimate}, we may assume that its right-hand side is finite, so that
$$
\lambda: = \osc_{B_R(x_0)}u  +  \Bigl(R^{p-\frac nq}\|f\|_{L^{q}(B_R(x_0))}\Bigr)^{\frac{1}{p-1}}
$$
is finite, and that $\lambda>0$, since otherwise $u$ is constant. By \eqref{eq: scaling}, the function $\widetilde{u}(x): = \lambda^{-1}\bigl(u(x_0+Rx)-\inf_{B_R(x_0)}u\bigr)$ solves $-\Delta_p\widetilde{u} = \widetilde{f}$ in $B_1$ with $\widetilde{f}(x) = R^{p}\lambda^{1-p}f(x_0+Rx)$, and
$$
\|\widetilde{f}\|_{L^{q}(B_1)} = R^{p-\frac nq}\lambda^{1-p}\|f\|_{L^{q}(B_R(x_0))}\leq1.
$$
Combining the estimate for $\widetilde{u}$ with the identity $D\widetilde{u}(x) = R\lambda^{-1}Du(x_0  +  Rx)$ yields \eqref{eq: classical estimate}.
\end{proof}

A $p$-harmonic function is smooth away from its critical points, where it satisfies the equation in non-divergence form, and its second derivatives are controlled by the H\"older semi-norm of its gradient.

\begin{lemma}\label{lem: smoothness}
Let $v$ be a $p$-harmonic function in an open set $\Omega\subset\mathbb{R} ^{n}$. Then $v$ is of class $C^\infty$ in the open set $\{x\in\Omega \;:\; Dv(x)\neq0\}$, where it satisfies
\begin{equation}\label{eq: nondivergence form}
A_\nu:D^{2}v = \Delta v+(p-2)\,D^{2}v[\nu] = 0\quad\text{with }\nu = \frac{Dv}{|Dv|}.
\end{equation}
Moreover, for every $\beta\in(0,1)$ there exists a constant $C>0$ depending only on $n$, $p$ and $\beta$ such that
\begin{equation}\label{eq: Hessian bound}
\sup_{B_{1/2}}|D^{2}v|\leq C
\end{equation}
whenever $v$ is $p$-harmonic in $B_1$ with $\frac12\leq|Dv|\leq\frac32$ in $B_1$ and $[Dv]_{C^{0,\beta}(B_1)}\leq1$.
\end{lemma}
\begin{proof}
This is standard, and we only recall the argument. Let $B\subset\subset\Omega$ be a ball such that the values of $Dv$ on $B$ lie in a closed ball not containing the origin. For $i\in\{1,\dots,n\}$ and small $t\neq0$, the difference quotient $x\mapsto t^{-1}(v(x+te_i)-v(x))$ is a weak solution, in a smaller ball, of a linear equation in divergence form with coefficient matrix
$$
\int_0^{1}D\mc{A}\bigl(Dv(x)  +  \theta(Dv(x+te_i)-Dv(x))\bigr)\,d\theta.
$$
This matrix is uniformly elliptic, and it is H\"older continuous uniformly in $t$ because $D\mc{A}$ is smooth away from the origin and $Dv$ is H\"older continuous. The difference quotients are bounded by the supremum of $|Dv|$ on $B$. Hence the Schauder estimates for divergence form equations \cite[Theorem 8.32]{GT01} bound them in $C^{1,\beta}$ uniformly in $t$, where $\beta$ is a H\"older exponent for $Dv$ on $B$, and $v$ is of class $C^{2,\beta}$ in the interior of $B$. Under the hypotheses of the final statement we argue in the same way on $B_1$ with $|t|\leq4^{-\frac1\beta}$. Then $|Dv(x+te_i)-Dv(x)|\leq\frac14$, so the argument of $D\mc{A}$ in the coefficient matrix has modulus between $\frac14$ and $\frac74$. Thus the ellipticity constants and the H\"older norm of the coefficients are bounded in terms of $n$, $p$ and $\beta$, and the same estimate yields \eqref{eq: Hessian bound}. Writing out the divergence in $\Delta_pv = 0$ and dividing by $|Dv|^{p-2}$ gives \eqref{eq: nondivergence form}. This equation is uniformly elliptic near each non-critical point with coefficients smooth in $Dv$, so the smoothness of $v$ follows from \cite[Theorem 6.17]{GT01} by induction.
\end{proof}

The blow-up arguments in this paper are carried out along scales at which a given quantity has almost exact power behavior. Such scales are provided by the following elementary lemma.

\begin{lemma}\label{lem: scales}
Let $F$ be a continuous function on $[t_0,\infty)$ such that
$$
\mu: = \limsup_{t\to\infty}\frac{F(t)}{t}
$$
is finite. Then there exists a sequence $t_j\to\infty$ such that
\begin{equation}\label{eq: scales}
F(t_j  +  \tau)-F(t_j)\leq\mu\tau+\frac{|\tau|}{j}\quad\text{whenever }t_j+\tau\geq t_0,
\end{equation}
and such that $F(t_j)-\delta t_j\to\infty$ for every $\delta<\mu$. If the function $t\mapsto F(t)-\mu t$ is unbounded from above, then the sequence can be chosen so that also $F(t_j)-\mu t_j\to\infty$.
\end{lemma}
\begin{proof}
For each $j\in\mathbb{N}$ we choose $s_j\geq j^{3}$ with $F(s_j)\geq(\mu-\frac{1}{2j})s_j$, and when $F(t)-\mu t$ is unbounded from above we also require that $F(s_j)-\mu s_j\geq j$. We consider
$$
\Phi_j(t): = F(t)-\mu t-\frac{|t-s_j|}{j},\quad t\geq t_0.
$$
Since $F(t)\leq(\mu  +  \frac{1}{2j})t$ for large $t$, we have $\Phi_j(t)\to-\infty$ as $t\to\infty$, so $\Phi_j$ attains its maximum at some $t_j$. The maximum property of $t_j$ and the triangle inequality give \eqref{eq: scales}. To show that $t_j\to\infty$, let $K>t_0$ and let $C_K$ be the maximum of $F(t)-\mu t$ on $[t_0,K]$. Then $\Phi_j\leq C_K-\frac{s_j-K}{j}$ on $[t_0,K]$, whereas $\Phi_j(s_j)\geq-\frac{s_j}{2j}$. Since $\frac{s_j}{j}\geq j^{2}$, the second bound is larger than the first for large $j$, and hence $t_j>K$. Finally, $\Phi_j(t_j)\geq\Phi_j(s_j)$ implies that
$$
F(t_j)-\mu t_j\geq\frac{|t_j-s_j|}{j}+F(s_j)-\mu s_j\geq\frac{|t_j-s_j|}{j}-\frac{s_j}{2j}\geq-\frac{t_j}{2j},
$$
where the last inequality is checked separately for $t_j\geq s_j$ and $t_j<s_j$. Thus $F(t_j)-\delta t_j\geq(\mu-\delta-\frac{1}{2j})t_j\to\infty$ for $\delta<\mu$, and in the unbounded case the first inequality in the display yields $F(t_j)-\mu t_j\geq j$.
\end{proof}

We now set up the reduction. Let $n<q\leq\infty$. We denote by $\mc{S}_0$ the class of all $p$-harmonic functions $h$ in $B_1$ satisfying
\begin{equation}\label{eq: normalization}
h(0) = 0\qquad\text{and}\qquad\sup_{B_1}|Dh|\leq1,
\end{equation}
and by $\mc{S}_q$ the class of all weak solutions $h$ of $-\Delta_ph = f$ in $B_1$ with $\|f\|_{L^{q}(B_1)}\leq1$ that satisfy \eqref{eq: normalization}. Hence $\mc{S}_0\subset\mc{S}_q$. For a class $\mc{S}\in\{\mc{S}_0,\mc{S}_q\}$ we define the modulus
$$
\omega_{\mc{S}}(r): = \sup_{h\in\mc{S}}|Dh(re_1)-Dh(0)|,\quad 0<r\leq\tfrac12.
$$
We collect the properties of these classes that will be used. If $h\in\mc{S}$, $x_0\in B_1$, $0<b\leq1-|x_0|$, and $Q$ is an orthogonal matrix, then the function
\begin{equation}\label{eq: invariance}
x\longmapsto\frac{h(x_0+bQx)-h(x_0)}{b}
\end{equation}
belongs to $\mc{S}$. Its gradient at $x$ is $Q^\top Dh(x_0  +  bQx)$, and by \eqref{eq: scaling} its right-hand side is $bf(x_0+bQ\,\cdot)$, whose $L^{q}(B_1)$ norm is at most $b^{1-\frac nq}\|f\|_{L^{q}(B_1)}\leq1$. Applying Lemma \ref{lem: classical estimate} in the balls $B_{1-\rho}(x)$ with $|x|\leq\rho<1$, we see that the gradients of functions in $\mc{S}$ are bounded in $C^{0,\eta}(B_\rho)$ for every $\rho<1$. Thus every sequence in $\mc{S}$ has a subsequence converging in $C^{1}_{\loc}(B_1)$. The limit belongs to $\mc{S}$, because along a further subsequence the right-hand sides converge weakly in $L^{q}(B_1)$, or weakly$^*$ if $q = \infty$, and the weak formulation passes to the limit. Consequently, the supremum defining $\omega_{\mc{S}}(r)$ is attained, $\omega_{\mc{S}}$ is continuous, and
\begin{equation}\label{eq: modulus bound}
\omega_{\mc{S}}(r)\leq Cr^\eta\quad\text{for }0<r\leq\tfrac12
\end{equation}
with $\eta$ and $C$ depending only on $n$, $p$ and $q$. Furthermore, $\omega_{\mc{S}}(r)>0$ for every $r$. Indeed, let $\phi$ be a primitive of $\rho\mapsto\rho^{-\frac{n-1}{p-1}}$ on $(0,\infty)$. The function $x\mapsto\phi(|x+2e_1|)$ is $p$-harmonic in $\mathbb{R}^{n}\setminus\{-2e_1\}$, which contains $B_1$, its gradient at $re_1$ is $\phi'(2  +  r)e_1$, and $\phi'$ is strictly decreasing. A suitable multiple of this function, after subtracting its value at the origin, lies in $\mc{S}_0$.

The next proposition gives the reduction to entire solutions. We will apply it to $\mc{S}_0$ for the gradient estimate of $p$-harmonic functions and to $\mc{S}_q$ for the equation with a right-hand side.

\begin{proposition}\label{prop: reduction}
Let $n<q\leq\infty$, let $\mc{S}\in\{\mc{S}_0,\mc{S}_q\}$, and let $\gamma\in(0,1)$. In the case $\mc{S} = \mc{S}_q$, assume that
\begin{equation}\label{eq: gamma q}
\gamma\leq\frac{1}{p-1}\Bigl(1-\frac nq\Bigr).
\end{equation}
If
\begin{equation}\label{eq: modulus fails}
\sup_{0<r\leq1/2}\frac{\omega_{\mc{S}}(r)}{r^\gamma} = \infty,
\end{equation}
then there exist $\beta\in(0,\gamma]$ and a non-affine entire $p$-harmonic function $u$ such that
\begin{equation}\label{eq: Holder}
[Du]_{C^{0,\beta}(\mathbb{R} ^{n})}\leq1.
\end{equation}
\end{proposition}
\begin{proof}
We write $\omega: = \omega_{\mc{S}}$ and consider the continuous function $F(t): = \log\omega(e^{-t})$ on $[\log2,\infty)$. By \eqref{eq: modulus bound} we have $F(t)\leq\log C-\eta t$, and \eqref{eq: modulus fails} implies that $F(t)+\gamma t$ is unbounded from above. Since this function is bounded on bounded intervals, it is unbounded along a sequence tending to infinity, and hence
$$
\beta: = -\limsup_{t\to\infty}\frac{F(t)}{t}
$$
satisfies $\eta\leq\beta\leq\gamma$. We apply Lemma \ref{lem: scales} with $\mu = -\beta$ and $\delta = -\gamma$, using its final statement when $\beta = \gamma$. Setting $r_j: = e^{-t_j}$, we obtain $r_j\to0$,
\begin{equation}\label{eq: selection}
\omega(r_j\rho)\leq\omega(r_j)\,\rho^\beta\max\bigl\{\rho^{\frac1j},\rho^{-\frac1j}\bigr\}\quad\text{whenever }0<r_j\rho\leq\tfrac12,
\end{equation}
and
\begin{equation}\label{eq: ratio diverges}
\frac{\omega(r_j)}{r_j^\gamma}\longrightarrow\infty.
\end{equation}
Scaling the gradient difference does not bound the gradient at the origin. We subtract the linear part to obtain compactness and keep track of its slope in the equation, since subtracting a linear function need not preserve $p$-harmonicity. Choose $h_j\in\mc{S}$ with $|Dh_j(r_je_1)-Dh_j(0)| = \omega(r_j)$, and define
$$
u_j(x): = \frac{h_j(r_jx)}{r_j\,\omega(r_j)},\qquad\xi_j: = Du_j(0)\qquad\text{and}\qquad w_j(x): = u_j(x)-\xi_j\cdot x
$$
for $x\in B_{1/r_j}$. Then $w_j(0) = 0$, $Dw_j(0) = 0$, and $|Dw_j(e_1)| = 1$.

We first bound the oscillation of $Dw_j$. Let $K>0$ and let $x,y\in B_K$ with $x\neq y$. For large $j$, $b_j: = 1-r_j|x|$ is positive, and we apply \eqref{eq: invariance} to $h_j$ at $r_jx$ with $b = b_j$ and a rotation sending $e_1$ to the direction of $y-x$. With $\rho_j: = \frac{|x-y|}{b_j}$, the definition of $\omega$ and \eqref{eq: selection} yield
$$
|Dw_j(x)-Dw_j(y)| = \frac{|Dh_j(r_jx)-Dh_j(r_jy)|}{\omega(r_j)}\leq\frac{\omega(r_j\rho_j)}{\omega(r_j)}\leq\rho_j^\beta\max\bigl\{\rho_j^{\frac1j},\rho_j^{-\frac1j}\bigr\},
$$
provided $j$ is large enough so that $r_j\rho_j\leq\frac12$. Since $b_j\to1$ uniformly on $B_K$, the gradients $Dw_j$ are locally uniformly bounded and equicontinuous. Passing to a subsequence, $w_j$ converges in $C^{1}_{\loc}(\mathbb{R}^{n})$ to a function $w$ satisfying
$$
w(0) = 0,\qquad Dw(0) = 0,\qquad|Dw(e_1)| = 1\qquad\text{and}\qquad[Dw]_{C^{0,\beta}(\mathbb{R} ^{n})}\leq1.
$$
In particular, $w$ is not affine and $|w(x)|\leq|x|^{1+\beta}$.

By \eqref{eq: scaling}, $u_j$ is a weak solution of $-\Delta_pu_j = f_j$ in $B_{1/r_j}$, where $f_j$ vanishes if $\mc{S} = \mc{S}_0$ and otherwise satisfies, for every $K>0$ and large $j$,
$$
\|f_j\|_{L^{q}(B_K)}\leq r_j^{1-\frac nq}\omega(r_j)^{1-p}\leq\Bigl(\frac{r_j^{\gamma}}{\omega(r_j)}\Bigr)^{p-1}\longrightarrow0
$$
by \eqref{eq: gamma q} and \eqref{eq: ratio diverges}. We consider two cases. Assume first that $|\xi_j|$ is bounded. Passing to a subsequence, we have $\xi_j\to\xi$, the functions $u_j$ converge in $C^{1}_{\loc}(\mathbb{R}^{n})$ to $u(x): = w(x)  +  \xi\cdot x$, and the weak formulation passes to the limit. Hence $u$ is an entire $p$-harmonic function that is not affine and satisfies \eqref{eq: Holder}.

It remains to rule out the case where $|\xi_j|\to\infty$ along a subsequence. In this case the equation becomes linear near the large vector $\xi_j$. Passing to a further subsequence, the unit vectors $\frac{\xi_j}{|\xi_j|}$ converge to a unit vector $\nu$. For $\varphi\in C_c^\infty(\mathbb{R} ^{n})$ and large $j$, subtracting the constant vector $\mc{A}(\xi_j)$ in the weak formulation and dividing by $|\xi_j|^{p-2}$ yields
$$
\int_{\mathbb{R}^{n}}\frac{\mc{A}(\xi_j+Dw_j)-\mc{A}(\xi_j)}{|\xi_j|^{p-2}}\cdot D\varphi\,dx = \frac{1}{|\xi_j|^{p-2}}\int_{\mathbb{R} ^{n}}f_j\varphi\,dx.
$$
Since $Dw_j$ is bounded on the support of $\varphi$, the formula for $D\mc{A}$ implies that the integrand on the left-hand side converges uniformly to $A_\nu Dw\cdot D\varphi$, while the right-hand side tends to zero. Thus $w$ is a weak solution of the linear equation $\div(A_\nu Dw) = 0$ in $\mathbb{R}^{n}$ with constant coefficients. Standard interior derivative estimates for such equations give
$$
|D^{2}w(x)|\leq\frac{C}{R^{2}}\sup_{B_R(x)}\bigl|w-w(x)-Dw(x)\cdot(\cdot-x)\bigr|\leq CR^{\beta-1}
$$
for every $x\in\mathbb{R} ^{n}$ and $R>0$. Letting $R\to\infty$, we deduce that $w$ is affine, a contradiction.
\end{proof}

In view of Proposition \ref{prop: reduction}, we introduce the following property.

\begin{definition}\label{def: Liouville property}
Let $n\geq2$, $p>2$, and $\gamma\in(0,1)$. We say that the Liouville property $\mathrm{(L}_\gamma\mathrm{)}$ holds in $\mathbb{R}^{n}$ for the exponent $p$ if every entire $p$-harmonic function $u$ in $\mathbb{R} ^{n}$ satisfying \eqref{eq: Holder} for some $\beta\in(0,\gamma]$ is affine.
\end{definition}

It suffices to prove this property in dimensions $n\geq3$. If $u$ is an entire $p$-harmonic function in $\mathbb{R}^{2}$ satisfying \eqref{eq: Holder}, then $(x_1,x_2,x_3)\mapsto u(x_1,x_2)$ is an entire $p$-harmonic function in $\mathbb{R} ^{3}$ with the same properties, and it is affine if and only if $u$ is affine. Thus $\mathrm{(L}_\gamma\mathrm{)}$ in $\mathbb{R}^{3}$ implies $\mathrm{(L}_\gamma\mathrm{)}$ in $\mathbb{R} ^{2}$. The following corollary gives the consequences of the Liouville property for the estimates.

\begin{corollary}\label{cor: estimates}
Let $n\geq2$, $p>2$, and $\gamma\in(0,1)$, and assume that $\mathrm{(L}_\gamma\mathrm{)}$ holds in $\mathbb{R}^{n}$ for the exponent $p$. Then the following statements hold.
\begin{enumerate}[label=\textup{(\roman*)}]
\item\label{item: homogeneous estimate} There exists a constant $C>0$ depending only on $n$, $p$ and $\gamma$ such that
$$
[Du]_{C^{0,\gamma}(B_{1/2})}\leq C\|u\|_{L^\infty(B_1)}
$$
for every bounded $p$-harmonic function $u$ in $B_1$.
\item\label{item: growth} Every entire $p$-harmonic function $u$ in $\mathbb{R} ^{n}$ satisfying $|u(x)|\leq C_0(1+|x|^{1  +  \sigma})$ for some $C_0>0$ and $\sigma\in(0,\gamma)$ is affine.
\item\label{item: inhomogeneous estimate} Let $n<q\leq\infty$ be such that \eqref{eq: gamma q} holds. Then there exists a constant $C>0$ depending only on $n$, $p$, $q$ and $\gamma$ such that
\begin{equation}\label{eq: inhomogeneous estimate}
[Du]_{C^{0,\gamma}(B_R(x_0))}\leq C\left(R^{-1-\gamma}\osc_{B_{4R}(x_0)}u+R^{-\gamma}\Bigl(R^{1-\frac nq}\|f\|_{L^{q}(B_{4R}(x_0))}\Bigr)^{\frac{1}{p-1}}\right)
\end{equation}
for every weak solution $u\in W^{1,p}_{\loc}(B_{4R}(x_0))$ of $-\Delta_pu = f$ in $B_{4R}(x_0)$ with $f\in L^{q}(B_{4R}(x_0))$.
\end{enumerate}
\end{corollary}
\begin{proof}
By Proposition \ref{prop: reduction} and our assumption, for $\mc{S}\in\{\mc{S}_0,\mc{S}_q\}$ there exists a constant $C$ such that
\begin{equation}\label{eq: modulus gamma}
\omega_{\mc{S}}(r)\leq Cr^\gamma\quad\text{for }0<r\leq\tfrac12,
\end{equation}
where \eqref{eq: gamma q} is assumed when $\mc{S} = \mc{S}_q$. We first prove \ref{item: inhomogeneous estimate}. Applying Lemma \ref{lem: classical estimate} in the balls $B_{2R}(x)$ with $x\in B_{2R}(x_0)$, we see that $M: = \sup_{B_{2R}(x_0)}|Du|$ satisfies
\begin{equation}\label{eq: M bound}
M\leq C\left(\frac1R\osc_{B_{4R}(x_0)}u+\Bigl(R^{1-\frac nq}\|f\|_{L^{q}(B_{4R}(x_0))}\Bigr)^{\frac{1}{p-1}}\right).
\end{equation}
Set $\lambda: = RM  +  \bigl(R^{p-\frac nq}\|f\|_{L^{q}(B_{4R}(x_0))}\bigr)^{\frac{1}{p-1}}$. If $\lambda = 0$, then $u$ is constant in $B_{2R}(x_0)$. Otherwise, for $x\in B_R(x_0)$ the function $h(z): = \lambda^{-1}(u(x+Rz)-u(x))$ belongs to $\mc{S}_q$, by \eqref{eq: scaling} and our choice of $\lambda$. By \eqref{eq: modulus gamma} and the invariance of $\mc{S}_q$ under rotation,
$$
|Du(y)-Du(x)| = \frac{\lambda}{R}\Bigl|Dh\Bigl(\frac{y-x}{R}\Bigr)-Dh(0)\Bigr|\leq\frac{C\lambda}{R^{1+\gamma}}|y-x|^\gamma\quad\text{whenever }|y-x|\leq\frac R2,
$$
while $|Du(y)-Du(x)|\leq2M\leq2^{1  +  \gamma}MR^{-\gamma}|y-x|^\gamma$ for $x,y\in B_R(x_0)$ with $|y-x|>\frac R2$. Combining this with \eqref{eq: M bound} proves \eqref{eq: inhomogeneous estimate}. The same argument with $f\equiv0$ and $\mc{S}_0$ in place of $\mc{S}_q$ yields \eqref{eq: inhomogeneous estimate} for $p$-harmonic functions without the restriction \eqref{eq: gamma q}. Statement \ref{item: homogeneous estimate} follows by applying this estimate in the balls $B_{1/8}(x_0)$ with $x_0\in B_{1/2}$. Any two points in $B_{1/2}$ at distance less than $\frac18$ lie in such a ball, the oscillation of $u$ is at most $2\|u\|_{L^\infty(B_1)}$, and for points at distance at least $\frac18$ we use the bound on $\sup_{B_{1/2}}|Du|$ from Lemma \ref{lem: classical estimate}. To prove \ref{item: growth}, we apply \ref{item: homogeneous estimate} to the functions $x\mapsto u(Rx)$ with $R\geq1$ and obtain
$$
[Du]_{C^{0,\gamma}(B_{R/2})}\leq CR^{-1-\gamma}\sup_{B_R}|u|\leq CC_0R^{\sigma-\gamma}.
$$
Letting $R\to\infty$, we conclude that $Du$ is constant.
\end{proof}

\section{\bf Exponents near two}\label{sec: gaussian}
In this section we prove the Liouville property for $2<p\leq\frac{113}{50}$. Throughout this section we write
$$
\varepsilon: = p-2\qquad\text{and}\qquad\varepsilon_*: = \tfrac{13}{50}.
$$
The result is the following theorem. The improvement over the exponent $\frac{1}{p-1}$ is proportional to $p-2$.

\begin{theorem}\label{thm: gaussian}
There exists an absolute constant $c_1\in(0,1)$ with the following property. For every $n\geq2$ and every $p\in(2,\frac{113}{50}]$, the Liouville property $\mathrm{(L}_\gamma\mathrm{)}$ for the exponent $p$ holds in $\mathbb{R}^{n}$ with $\gamma = \frac{1+c_1(p-2)}{p-1}$.
\end{theorem}

Where the gradient is nonzero, a $p$-harmonic function satisfies $\Delta_p^{N}u = 0$ by \eqref{eq: nondivergence form}, where
\begin{equation}\label{eq: normalized operator}
\Delta_p^{N}u: = \Delta u+\varepsilon\,D^{2}u[\nu]\quad\text{with }\nu = \frac{Du}{|Du|}
\end{equation}
is the normalized $p$-Laplacian. At points where $Du = 0$, we set $\Delta_p^{N}u: = \Delta u$. When $\varepsilon$ is small, this operator is a perturbation of the Laplacian. We will deduce Theorem \ref{thm: gaussian} from the following weighted estimate for the full Hessian. The weight is chosen so that both sides are invariant under the scaling $u\mapsto r^{-1-\sigma}u(r\,\cdot\,)$ of functions of growth order $1  +  \sigma$.

\begin{proposition}\label{prop: weighted}
There exists an absolute constant $c_1\in(0,1)$ with the following property. Suppose that $n\geq3$, $0<\varepsilon\leq\varepsilon_*$, and
\begin{equation}\label{eq: sigma range}
0<\sigma\leq\frac{1+c_1\varepsilon}{1+\varepsilon}.
\end{equation}
Then there exists a constant $C$ depending only on $n$, $\varepsilon$, and $\sigma$ such that
\begin{equation}\label{eq: weighted}
\int_{\mathbb{R} ^{n}}|x|^{2-2\sigma-n}|D^{2}u|^{2}\,dx\leq C\int_{\mathbb{R}^{n}}|x|^{2-2\sigma-n}\bigl|\Delta_p^{N}u\bigr|^{2}\,dx
\end{equation}
holds for every $u\in C_c^\infty(\mathbb{R} ^{n}\setminus\{0\})$, where $p = 2  +  \varepsilon$.
\end{proposition}

For the Laplacian, an estimate of the form \eqref{eq: weighted} holds for every $\sigma\in(0,1)$, with a constant that blows up like $(1-\sigma)^{-2}$ as $\sigma\to1$ because of the harmonic polynomials of degree two. The second term in \eqref{eq: normalized operator} is of relative size $\varepsilon$, and a perturbation argument therefore covers only the exponents with $1-\sigma\geq c\,\varepsilon$ for a constant $c>\sqrt2$. The exponent required by the conjecture is $\sigma = \frac{1}{p-1} = \frac{1}{1+\varepsilon}$, for which $1-\sigma$ is smaller than $\varepsilon$. In this regime the quadratic part of $u$ and the nonlinear term interact at leading order. When $u$ is close to a quadratic harmonic polynomial, the nonlinear term $D^{2}u[\nu]$ has a favorable sign in the direction of that polynomial since $\nu$ is then close to the direction of its gradient.

It is convenient to pass to Gaussian variables, where dilation acts as translation and the Hermite decomposition separates polynomials by degree. Let $n\geq3$, let $\varepsilon$ and $\sigma$ be as in Proposition \ref{prop: weighted}, and let $u\in C_c^\infty(\mathbb{R}^{n}\setminus\{0\})$. For $t\in\mathbb{R} $ and $g\in\mathbb{R}^{n}$, we set
$$
U(t,g): = e^{-(1+\sigma)t}u(e^{t}g),\qquad Z: = D_gU,\qquad H: = D_g^{2}U.
$$
Let $\nu = \nu(t,g)$ be a measurable field of unit vectors satisfying $Z = |Z|\nu$, and set
\begin{equation}\label{eq: zeta F}
\zeta: = H[\nu]\qquad\text{and}\qquad F: = \tr H  +  \varepsilon\zeta.
\end{equation}
Since $H$ vanishes almost everywhere on the set $\{Z = 0\}$, we have $F(t,g) = e^{(1-\sigma)t}(\Delta_p^{N}u)(e^{t}g)$ almost everywhere. The space $\mathbb{R} \times\mathbb{R}^{n}$ is equipped with the product of Lebesgue measure in $t$ and the standard Gaussian measure in $g$. We denote the norm and inner product of the corresponding $L^{2}$ space by $\|\cdot\|$ and $\langle\cdot,\cdot\rangle$, using the same notation for vector-valued and matrix-valued functions. The expectation $\E  $ is always taken with respect to the variable $g$ alone, so that
$$
\|f\|^{2} = \int_{\mathbb{R} }\E |f|^{2}\,dt.
$$
Computing in polar coordinates $r = e^{t}|g|$ gives
$$
\begin{aligned}
\|H\|^{2}& = c_{n,\sigma}\int_{\mathbb{R}^{n}}|x|^{2-2\sigma-n}|D^{2}u|^{2}\,dx,\\
\|F\|^{2}& = c_{n,\sigma}\int_{\mathbb{R} ^{n}}|x|^{2-2\sigma-n}\bigl|\Delta_p^{N}u\bigr|^{2}\,dx
\end{aligned}
$$
with the finite constant $c_{n,\sigma}: = \E  |g|^{2\sigma-2}/|\Sp ^{n-1}|$. Thus \eqref{eq: weighted} is equivalent to $\|H\|\leq C\|F\|$.

We recall the properties of the Hermite decomposition that we will use; see for example \cite{Bog98}. The space $L^{2}$ with respect to the Gaussian measure is the orthogonal sum of the spaces $\mc{H}_j$, $j\geq0$, spanned by Hermite polynomials of degree $j$. We denote the $\mc{H}_j$ component of a function $f$ by $f_j$. We apply the same notation to functions of $(t,g)$ and to each entry of a vector or matrix. Thus $f_0 = \E  f$. For a smooth function $f$ and a vector field $W$ whose derivatives have polynomial growth, we have
\begin{equation}\label{eq: Hermite facts}
\begin{aligned}
&\E  \bigl[D_gf\cdot W\bigr] = \E \bigl[f\,D_g^*W\bigr]\quad\text{with }D_g^*W: = g\cdot W-\div_gW,\\
&(D_gf)_{j-1} = D_g(f_j)\qquad\text{and}\qquad\bigl(g\cdot D_gf-\Delta_gf\bigr)_j = jf_j,
\end{aligned}
\end{equation}
and hence
\begin{equation}\label{eq: Hermite norms}
\E  |D_gf_j|^{2} = j\,\E  f_j^{2}\qquad\text{and}\qquad\E  |D_g^{2}f_j|^{2} = j(j-1)\,\E  f_j^{2}.
\end{equation}
The operator $D_g^*$ maps vector fields whose entries belong to $\mc{H}_j$ into $\mc{H}_{j+1}$. For a symmetric matrix field $B$, we write $(D_g^*)^{2}B: = \sum_{i,k}(g_i-\partial_i)(g_k-\partial_k)B_{ik}$, so that $\E  [D_g^{2}f:B] = \E [f\,(D_g^*)^{2}B]$.

Since $g\cdot Z = (\partial_t+1  +  \sigma)U$ and $\Delta_gU = \tr H = F-\varepsilon\zeta$, the last identity in \eqref{eq: Hermite facts} yields
\begin{equation}\label{eq: Hermite equation}
(j-1-\sigma-\partial_t)U_j = (\varepsilon\zeta-F)_j\quad\text{for every }j\geq0.
\end{equation}
The function $t\mapsto\E   U_j^{2}$ is integrable and tends to zero at infinity, so $\langle U_j,\partial_tU_j\rangle = 0$. Taking norms gives
\begin{equation}\label{eq: Hermite energy}
(j-1-\sigma)^{2}\|U_j\|^{2}+\|\partial_tU_j\|^{2} = \|(\varepsilon\zeta-F)_j\|^{2}.
\end{equation}
By \eqref{eq: Hermite norms},
$$
\|H\|^{2} = \sum_{j\geq2}j(j-1)\|U_j\|^{2}.
$$
The ratio $\frac{j(j-1)}{(j-1-\sigma)^{2}}$ is decreasing in $j\geq2$, and $|\zeta|\leq|H|$. Hence \eqref{eq: Hermite energy} gives
\begin{equation}\label{eq: easy range}
\|H\|\leq\frac{\sqrt2}{1-\sigma}\,\|\varepsilon\zeta-F\|\leq\frac{\sqrt2}{1-\sigma}\bigl(\varepsilon\|H\|+\|F\|\bigr).
\end{equation}
If $\sigma\leq\frac35$, the coefficient of $\|H\|$ on the right hand side is at most $\frac{5}{\sqrt2}\varepsilon_*<1$, which yields \eqref{eq: weighted}. This is the perturbation argument mentioned above.

From now on we assume $\sigma>\frac35$ and argue by contradiction. Suppose that \eqref{eq: weighted} fails for some $n$, $\varepsilon$, and $\sigma$. Then there exists a sequence of functions in $C_c^\infty(\mathbb{R}^{n}\setminus\{0\})$ with $\|H\| = 1$ and $\|F\|\to0$. We omit the index of the sequence, and $o(1)$ denotes a quantity tending to zero along the sequence. The average Hessian $\E  H = D_g^{2}U_2$ is a function of $t$ alone. We split it as
\begin{equation}\label{eq: A J}
H = A  +  \frac1n(\tr\E   H)\,I+J,\qquad\text{where }A: = \E  H-\frac1n(\tr\E   H)\,I\quad\text{and}\quad J: = H-\E  H,
\end{equation}
and set
$$
G: = Ag\qquad\text{and}\qquad Q: = A[g].
$$
Thus $A = A(t)$ is a symmetric matrix with trace zero, the three terms in \eqref{eq: A J} are orthogonal to each other, and
$$
J = \sum_{j\geq3}D_g^{2}U_j.
$$
By \eqref{eq: zeta F}, $\tr\E   H = F_0-\varepsilon\zeta_0$. For $j\geq3$ the ratio $\frac{j(j-1)}{(j-1-\sigma)^{2}}$ is at most $6$, so \eqref{eq: Hermite energy} yields $\|J\|^{2}\leq6\varepsilon^{2}+o(1)$. Hence
$$
\|A\|^{2}\geq1-\Bigl(6  +  \frac1n\Bigr)\varepsilon_*^{2}-o(1)>\frac12
$$
holds when the index is sufficiently large. Dividing each function by $\|A\|$, we may assume that
\begin{equation}\label{eq: normalization A}
\|A\| = 1,\qquad\|H\|\leq\sqrt2\qquad\text{and}\qquad\|F\|\to0.
\end{equation}
For a matrix with trace zero we have $\E  Q^{2} = 2|A|^{2}$, and therefore $\|Q\|^{2} = 2$. The condition arising when \eqref{eq: weighted} fails is contained in the following identity. We take the Hessian of \eqref{eq: Hermite equation} for $j = 2$, take the inner product with $A$, and integrate in $t$. Since
$$
A:\E   H = |A|^{2},\qquad\int_{\mathbb{R} }A:\partial_tA\,dt = 0\qquad\text{and}\qquad A:D_g^{2}\zeta_2 = \E [Q\zeta]
$$
hold by \eqref{eq: Hermite facts}, we obtain
\begin{equation}\label{eq: obstruction}
\langle Q,\zeta\rangle = \vartheta+o(1)\qquad\text{with}\qquad\vartheta: = \frac{1-\sigma}{\varepsilon}.
\end{equation}
For $\sigma = \frac{1}{1+\varepsilon}$ we have $\vartheta = \frac{1}{1  +  \varepsilon}$, which is less than one. On the other hand, if $H$ were equal to $A$, then $\nu$ would be the direction of $G$, and for instance for matrices $A(t)$ whose only nonzero eigenvalues are $\pm\frac{1}{\sqrt2}|A(t)|$ one would find $\langle Q,\zeta\rangle = \frac12$. To contradict \eqref{eq: obstruction}, we need an upper bound for $\langle Q,\zeta\rangle$ that takes into account how far $H$ is from $A$.

We fix the constants
\begin{equation}\label{eq: kappa constants}
\kappa_1: = \tfrac{63}{50},\qquad\kappa_2: = \tfrac{23}{25},\qquad\kappa_3: = \tfrac45\qquad\text{and}\qquad\vartheta_*: = \frac{1}{1+\varepsilon_*} = \tfrac{50}{63},
\end{equation}
and define
\begin{equation}\label{eq: tau constants}
\begin{aligned}
\tau_{\mathrm e}&: = \frac{(12+4\kappa_3)\,\varepsilon_*^{2}}{(3-\vartheta_*)^{2}},&\qquad\tau_{\mathrm o}&: = \frac{(6  +  3\kappa_3)\,\varepsilon_*^{2}}{(2-\vartheta_*)^{2}},&\qquad\tau_0&: = \frac{\kappa_3\varepsilon_*^{2}}{3},\\
\theta_{\mathrm e}&: = \frac{\tau_{\mathrm e}}{1-\tau_{\mathrm e}},&\qquad\theta_{\mathrm o}&: = \frac{\tau_{\mathrm o}}{1-\tau_{\mathrm o}},&\qquad\theta_0&: = \frac{\tau_0}{1-\tau_0},
\end{aligned}
\end{equation}
together with the constants
\begin{equation}\label{eq: mu constants}
\begin{aligned}
&\mu_1: = \frac{\theta_{\mathrm e}}{\kappa_2},\qquad\mu_2: = \frac{\theta_{\mathrm o}-\theta_{\mathrm e}}{\kappa_2},\qquad\mu_3: = \frac{\theta_{\mathrm e}\theta_0}{\kappa_2(\theta_{\mathrm e}-\theta_0)},\\
&\mu_4: = \frac{\kappa_3\kappa_1^{2}}{\kappa_2},\qquad\mu_5: = \frac{4(1+\theta_{\mathrm e})}{\kappa_2}
\end{aligned}
\end{equation}
and the function
\begin{equation}\label{eq: Lambda function}
\Lambda(\vartheta): = \frac{1}{\kappa_2}\Bigl(\kappa_1^{2}\vartheta^{2}-2(\kappa_1-1)^{2}-\frac{(\kappa_1\vartheta-\frac12\kappa_2)^{2}}{1+\theta_{\mathrm e}}\Bigr).
\end{equation}
All of these numbers are rational, and written to four decimal places they are
\begin{equation}\label{eq: decimals}
\begin{aligned}
&\tau_{\mathrm e} = 0.2111,\quad\tau_{\mathrm o} = 0.3902,\quad\tau_0 = 0.0180,\quad\theta_{\mathrm e} = 0.2676,\quad\theta_{\mathrm o} = 0.6399,\\
&\theta_0 = 0.0184,\quad\mu_1 = 0.2908,\quad\mu_2 = 0.4047,\quad\mu_3 = 0.0214,\quad\mu_4 = 1.3805,\\
&\mu_5 = 5.5111,\quad\Lambda(\vartheta_*) = 0.6899.
\end{aligned}
\end{equation}
In particular $0<\tau_0<\tau_{\mathrm e}<\tau_{\mathrm o}<1$. The constants $\tau_{\mathrm e}$, $\tau_{\mathrm o}$ and $\tau_0$ bound the effect of the Hermite components of even degree at least four, of odd degree, and of degree zero, respectively. The numbers $\kappa_1$, $\kappa_2$ and $\kappa_3$ are free parameters of the argument, and the values in \eqref{eq: kappa constants} were chosen numerically. We also write
$$
\varepsilon_j: = \frac{\varepsilon}{j-1-\sigma}\quad\text{for }j\geq3,\qquad\varepsilon_4^*: = \frac{\varepsilon_*}{3-\vartheta_*}.
$$
If $\sigma\leq\frac{1}{1  +  \varepsilon}$, then $\varepsilon_j\leq\varepsilon(j-1-\frac{1}{1+\varepsilon})^{-1}$, and this upper bound is increasing in $\varepsilon$. Therefore
\begin{equation}\label{eq: epsilon j bound}
\varepsilon_j\leq\frac{\varepsilon_*}{j-1-\vartheta_*}\quad\text{for }j\geq3,\qquad\text{in particular}\quad\varepsilon_4\leq\varepsilon_4^*.
\end{equation}

Since $\zeta = H[\nu]$ also depends on the direction of the gradient, we modify both $A$ and $G$ when estimating $\langle Q,\zeta\rangle$. We choose the Hermite degree of each correction so that the two inner products with $J$ and $Z-G$ combine into a single inner product with $U_4$. An admissible test pair consists of a measurable field of symmetric matrices $B = B(t,g)$ and a measurable vector field $W = W(t,g)$ such that, for each $t$, the entries of $B(t,\cdot)$ belong to $\mc{H}_2$ and $W(t,\cdot) = W_1+W_3$, where the entries of $W_1$ and $W_3$ belong to $\mc{H}_1$ and $\mc{H}_3$, respectively, and $\E  [g\cdot W_1] = 0$. To such a test pair we associate the quantities
\begin{equation}\label{eq: test quantities}
\begin{aligned}
&\widehat G: = G  +  W,\qquad k: = (A+B)[\nu],\\
&\psi: = (D_g^*)^{2}B+\kappa_1\kappa_3\,D_g^*W_3\qquad\text{and}\qquad\Psi: = Q-\mu_5\varepsilon_4\psi.
\end{aligned}
\end{equation}
The function $\psi$ belongs to $\mc{H}_4$ for each $t$ and satisfies $\|\psi\|\leq\sqrt{12}\,\|B\|  +  3\|W\|$. Here $k^{\mathrm{odd}}$ denotes the odd part of $k$ in $g$, and $\bar\lambda = \bar\lambda(t)$ denotes the average of the largest and smallest eigenvalues of $A(t)$. The matrix $B$ gives a correction to the Hessian in the degree-four part, and $W$ gives a correction to the vector $G$ to be compared with the direction $\nu$.

\begin{lemma}\label{lem: master}
Let $n\geq3$, $0<\varepsilon\leq\varepsilon_*$, and $\frac35<\sigma\leq\frac{1}{1+\varepsilon}$. Take a sequence of functions satisfying \eqref{eq: normalization A} as above, and for each function choose an admissible test pair such that $\|B\|+\|W\|$ is bounded along the sequence. Then
\begin{equation}\label{eq: master}
\Lambda(\vartheta)\leq\langle\Psi,k\rangle  +  2\mu_2\|k^{\mathrm{odd}}\|^{2}-2\mu_4\|\Pi_\nu\widehat G\|^{2}+2\mu_1\|k-\bar\lambda\|^{2}+2\mu_3\|\bar\lambda\|^{2}  +  \mc{C}+o(1),
\end{equation}
where
\begin{equation}\label{eq: cost}
\mc{C}: = \frac{2}{\kappa_2}\Bigl(\|B\|^{2}+\frac{1  +  \theta_{\mathrm e}}{12+4\kappa_3}\|\psi\|^{2}\Bigr)+2\mu_4\|W\|^{2}.
\end{equation}
\end{lemma}
\begin{proof}
Set $\zeta': = \zeta  +  \frac{\varepsilon}{n}\zeta_0$ and compare $\zeta'$ with $\kappa_1^{-1}k$. By \eqref{eq: A J} and $\tr\E  H = F_0-\varepsilon\zeta_0$,
$$
\zeta'-\kappa_1^{-1}k = \bigl((1-\kappa_1^{-1})A+J-\kappa_1^{-1}B\bigr)[\nu]+\frac{F_0}{n}.
$$
The matrices $A$, $J$, and $B$ are orthogonal to each other except for the pair $J$ and $B$, because $A$ does not depend on $g$ whereas $J$ and $B$ have mean zero. Since $\|F\|\to0$, we obtain
\begin{equation}\label{eq: master 1}
\|\zeta'-\kappa_1^{-1}k\|^{2}\leq(1-\kappa_1^{-1})^{2}  +  \|J\|^{2}+\kappa_1^{-2}\|B\|^{2}-2\kappa_1^{-1}\langle J,B\rangle+o(1).
\end{equation}
The vector $Z$ is a multiple of $\nu$. Hence $|\Pi_\nu\widehat G|\leq|\widehat G-Z|$, and
\begin{equation}\label{eq: master 2}
\kappa_3\|\Pi_\nu\widehat G\|^{2}\leq\kappa_3\|Z-G\|^{2}  +  \kappa_3\|W\|^{2}-2\kappa_3\langle Z-G,W\rangle.
\end{equation}
The two pairings combine to a pairing with $U_4$. We have $\langle J,B\rangle = \langle D_g^{2}U_4,B\rangle = \langle U_4,(D_g^*)^{2}B\rangle$ because $B$ has degree two. The component of $Z-G$ of degree one is $\frac1n(\tr\E   H)g$, which is orthogonal to $W_1$ by the condition $\E [g\cdot W_1] = 0$, and its component of degree three is $D_gU_4$. Thus $\langle Z-G,W\rangle = \langle U_4,D_g^*W_3\rangle$, and
\begin{equation}\label{eq: master 3}
\langle J,B\rangle+\kappa_1\kappa_3\langle Z-G,W\rangle = \langle U_4,\psi\rangle.
\end{equation}
Moreover, by \eqref{eq: Hermite norms},
\begin{equation}\label{eq: master 4}
\|J\|^{2}+\kappa_3\|Z-G\|^{2} = \kappa_3\|U_1\|^{2}  +  \frac{\kappa_3}{n}\|\tr\E   H\|^{2}+\sum_{j\geq3}j(j-1+\kappa_3)\|U_j\|^{2}.
\end{equation}
Adding \eqref{eq: master 1} and \eqref{eq: master 2} and substituting \eqref{eq: master 3} and \eqref{eq: master 4}, we obtain
\begin{equation}\label{eq: master 5}
\begin{aligned}
&\|\zeta'-\kappa_1^{-1}k\|^{2}  +  \kappa_3\|\Pi_\nu\widehat G\|^{2}\\
&\qquad\leq(1-\kappa_1^{-1})^{2}+\kappa_1^{-2}\|B\|^{2}+\kappa_3\|W\|^{2}-2\kappa_1^{-1}\langle U_4,\psi\rangle\\
&\qquad\quad  +  \kappa_3\|U_1\|^{2}+\frac{\kappa_3}{n}\|\tr\E  H\|^{2}+\sum_{j\geq3}j(j-1  +  \kappa_3)\|U_j\|^{2}+o(1).
\end{aligned}
\end{equation}

We estimate the terms in the last line using \eqref{eq: Hermite energy}. In all estimates below we may replace $\|(\varepsilon\zeta-F)_j\|^{2}$ by $\varepsilon^{2}\|\zeta_j\|^{2}$ up to an error $o(1)$, even after summing with bounded coefficients. For $j\geq3$, we multiply \eqref{eq: Hermite energy} by $j(j-1+\kappa_3)(j-1-\sigma)^{-2}$. The coefficient of $\|\zeta_j\|^{2}$ then becomes $j(j-1  +  \kappa_3)\varepsilon_j^{2}$. By \eqref{eq: epsilon j bound}, this is at most $j(j-1+\kappa_3)\varepsilon_*^{2}(j-1-\vartheta_*)^{-2}$, which is decreasing in $j$ and equals $\tau_{\mathrm o}$ for $j = 3$ and $\tau_{\mathrm e}$ for $j = 4$. For $j = 4$, we keep the term containing $\partial_tU_4$, whose coefficient is $-(12+4\kappa_3)(3-\sigma)^{-2}$. For $j = 1$, using \eqref{eq: Hermite energy} and $\sigma>\frac35$, we obtain
$$
\kappa_3\|U_1\|^{2}\leq\frac{25}{9}\kappa_3\varepsilon_*^{2}\|\zeta_1\|^{2}  +  o(1)\leq\tau_{\mathrm o}\|\zeta_1\|^{2}+o(1).
$$
Finally, since $n\geq3$ and $\zeta'_0 = (1+\frac{\varepsilon}{n})\zeta_0$, we have $\frac{\kappa_3}{n}\|\tr\E   H\|^{2}\leq\tau_0\|\zeta'_0\|^{2}  +  o(1)$. Combining these estimates, the last line of \eqref{eq: master 5} is bounded above by
\begin{equation}\label{eq: master 6}
\tau_0\|\zeta'_0\|^{2}+\tau_{\mathrm o}\sum_{j\text{ odd}}\|\zeta_j\|^{2}+\tau_{\mathrm e}\sum_{j\geq4\text{ even}}\|\zeta_j\|^{2}-\frac{12  +  4\kappa_3}{(3-\sigma)^{2}}\|\partial_tU_4\|^{2}+o(1).
\end{equation}
For the inner product with $\psi$, we apply \eqref{eq: Hermite equation} for $j = 4$, obtaining
$$
\langle U_4,\psi\rangle = \varepsilon_4\langle\zeta_4,\psi\rangle+\frac{1}{3-\sigma}\langle\partial_tU_4,\psi\rangle  +  o(1).
$$
The term involving $\partial_tU_4$ is absorbed into the negative term of \eqref{eq: master 6} at the cost of $\kappa_1^{-2}(12+4\kappa_3)^{-1}\|\psi\|^{2}$. No $t$-derivative of the test functions appears.

We have now obtained an inequality between the Hermite components. For $j\geq1$ we have $\zeta'_j = \zeta_j$, and we estimate the contribution of each degree from below. For $\tau\in[0,1)$ and functions $\phi_1$, $\phi_2$, $\phi_3$,
$$
\|\phi_1-\kappa_1^{-1}\phi_2\|^{2}-\tau\|\phi_1\|^{2}+2\kappa_1^{-1}\langle\phi_1,\phi_3\rangle\geq\frac{-\tau\|\phi_2\|^{2}  +  2\langle\phi_2,\phi_3\rangle-\|\phi_3\|^{2}}{\kappa_1^{2}(1-\tau)},
$$
as can be seen by minimizing over $\phi_1$. We apply this to $\phi_1 = \zeta'_j$ and $\phi_2 = k_j$, using $\tau = \tau_0$ and $\phi_3 = 0$ for $j = 0$, $\tau = \tau_{\mathrm o}$ and $\phi_3 = 0$ for odd $j$, $\tau = \tau_{\mathrm e}$ and $\phi_3 = 0$ for even $j\geq6$, and $\tau = \tau_{\mathrm e}$ and $\phi_3 = \varepsilon_4\psi$ for $j = 4$. The sum of the two terms obtained containing $\|\psi\|^{2}$ is at most $\kappa_1^{-2}\frac{1+\theta_{\mathrm e}}{12+4\kappa_3}\|\psi\|^{2}$, since $(12  +  4\kappa_3)\varepsilon_4^{2}\leq\tau_{\mathrm e}$ by \eqref{eq: epsilon j bound}. For $j = 2$, there is no term containing $\tau$, and we take the projection onto $Q$. Setting
$$
y: = \langle Q,k\rangle
$$
and using \eqref{eq: obstruction}, we obtain
$$
\|\zeta_2-\kappa_1^{-1}k_2\|^{2}\geq\frac12\langle\zeta-\kappa_1^{-1}k,Q\rangle^{2} = \frac12(\vartheta-\kappa_1^{-1}y)^{2}+o(1).
$$
In the same way $\|k_2\|^{2}\geq\frac12y^{2}$, so that the components of $k$ of even degree at least four satisfy
$$
\sum_{j\geq4\text{ even}}\|k_j\|^{2}\leq\|k-\E  k\|^{2}-\|k^{\mathrm{odd}}\|^{2}-\tfrac12y^{2}.
$$
Summing the above estimates and multiplying by $\kappa_1^{2}$, we obtain
\begin{equation}\label{eq: master 7}
\begin{aligned}
&\tfrac12(\kappa_1\vartheta-y)^{2}+\tfrac12\theta_{\mathrm e}y^{2}-(\theta_{\mathrm o}-\theta_{\mathrm e})\|k^{\mathrm{odd}}\|^{2}-\theta_{\mathrm e}\|k-\E   k\|^{2}-\theta_0\|\E  k\|^{2}\\
&\qquad\quad  +  2(1+\theta_{\mathrm e})\varepsilon_4\langle k,\psi\rangle+\kappa_1^{2}\kappa_3\|\Pi_\nu\widehat G\|^{2}\\
&\qquad\leq(\kappa_1-1)^{2}  +  \|B\|^{2}+\frac{1+\theta_{\mathrm e}}{12  +  4\kappa_3}\|\psi\|^{2}+\kappa_1^{2}\kappa_3\|W\|^{2}+o(1).
\end{aligned}
\end{equation}
We eliminate the mean of $k$ by the inequality
$$
\theta_{\mathrm e}\|k-\E   k\|^{2}  +  \theta_0\|\E  k\|^{2}\leq\theta_{\mathrm e}\|k-\bar\lambda\|^{2}+\frac{\theta_{\mathrm e}\theta_0}{\theta_{\mathrm e}-\theta_0}\|\bar\lambda\|^{2},
$$
which holds for every function $\bar\lambda$ of $t$, because the inequality
$$
\theta_0\mu^{2}\leq\theta_{\mathrm e}(\mu-\bar\lambda)^{2}+\frac{\theta_{\mathrm e}\theta_0}{\theta_{\mathrm e}-\theta_0}\bar\lambda^{2}
$$
holds for all real numbers $\mu$ and $\bar\lambda$. Finally, minimizing over $y$ gives
$$
(\kappa_1\vartheta-y)^{2}  +  \theta_{\mathrm e}y^{2}\geq\kappa_1^{2}\vartheta^{2}-\frac{(\kappa_1\vartheta-\frac12\kappa_2)^{2}}{1+\theta_{\mathrm e}}-\kappa_2y.
$$
Multiplying \eqref{eq: master 7} by $\frac{2}{\kappa_2}$, substituting the last two inequalities, and recalling the definitions \eqref{eq: mu constants}, \eqref{eq: Lambda function}, and \eqref{eq: test quantities}, we obtain \eqref{eq: master}.
\end{proof}

The right hand side of \eqref{eq: master} is integrated over $t$. At each $t$, it involves only the matrix $A(t)$, the test functions, and the unit vector field $\nu$ at that $t$. We therefore fix a single symmetric matrix $A$ with trace zero, a test pair $(B,W)$ depending only on $g$, and a measurable unit vector field $\nu$ on $\mathbb{R}^{n}$, and define
\begin{equation}\label{eq: slice expression}
\mc{A}: = \E  [\Psi k]+2\mu_2\,\E \bigl[(k^{\mathrm{odd}})^{2}\bigr]-2\mu_4\,\E  |\Pi_\nu\widehat G|^{2}  +  2\mu_1\,\E \bigl[(k-\bar\lambda)^{2}\bigr]+2\mu_3\bar\lambda^{2}+\mc{C}_A,
\end{equation}
where $\mc{C}_A$ is obtained from \eqref{eq: cost} by replacing the squares of the norms with expectations. This expression depends on $\varepsilon$ and $\sigma$ only through the number $\varepsilon_4$ in $\Psi$. The key step in the proof of Proposition \ref{prop: weighted} is the following inequality, in which $\nu$ is arbitrary.

\begin{proposition}\label{prop: slice}
Let $n\geq3$. For every symmetric $n\times n$ matrix $A\neq0$ with trace zero and every orthonormal basis of eigenvectors of $A$ in which vectors corresponding to the largest and smallest eigenvalues are in the first two places, respectively, there exists a test pair $(B,W)$ with the following properties. This pair depends only on $A$ and the basis, and is Borel measurable as a function of $A$, the basis, and $g$.
\begin{enumerate}[label=\textup{(\roman*)}]
\item\label{item: slice bounds} There exists an absolute constant $C$ such that $\E  |B|^{2}  +  \E |W|^{2}\leq C|A|^{2}$.
\item\label{item: slice inequality} If $\varepsilon_4 = \varepsilon_4^*$ and $\nu$ is any measurable unit vector field, then
$$
\mc{A}\leq\bigl(\Lambda(\vartheta_*)-10^{-5}\bigr)|A|^{2}.
$$
\item\label{item: slice psi} For every measurable unit vector field $\nu$, we have $\mu_5\,\bigl|\E  [\psi k]\bigr|\leq\frac{23}{10}|A|^{2}$.
\end{enumerate}
\end{proposition}

In the remainder of this section we prove Proposition \ref{prop: slice} by dividing into two cases according to the shape of the spectrum of $A$. First, we deduce Proposition \ref{prop: weighted} for exponents $\sigma\leq\frac{1}{1+\varepsilon}$ from this proposition. The larger exponents in the range \eqref{eq: sigma range} are treated at the end of the section.

\begin{proof}[Proof of Proposition \ref{prop: weighted} for $\sigma\leq\frac{1}{1+\varepsilon}$]
By \eqref{eq: easy range} we may assume $\sigma>\frac35$, and we take a sequence satisfying \eqref{eq: normalization A} as above. When the eigenvalues of a symmetric matrix are arranged in order, each eigenvalue is a continuous function of the matrix. Hence the orthogonal matrices that diagonalize a given symmetric matrix and place the largest and smallest eigenvalues in the first two entries and the remaining eigenvalues in nonincreasing order form a nonempty compact set, and the graph of this set-valued map is closed. By the selection theorem of Kuratowski and Ryll-Nardzewski \cite{KRN65}, this map admits a Borel selection; see also \cite{Azo74}. For each $t$ with $A(t)\neq0$, we apply Proposition \ref{prop: slice} to $A(t)$ and the basis given by this selection to choose the test functions. If $A(t) = 0$, we set $B = W = 0$. Then $B$ and $W$ are measurable functions of $(t,g)$. By \ref{item: slice bounds} and \eqref{eq: normalization A}, this gives an admissible test pair with $\|B\|^{2}  +  \|W\|^{2}\leq C$, so we can apply Lemma \ref{lem: master}. Up to an error $o(1)$, the right hand side of \eqref{eq: master} is the integral in $t$ of the expression \eqref{eq: slice expression} for $A(t)$. This expression is an affine function of $\varepsilon_4$ with slope $-\mu_5\E [\psi k]$. Therefore, by \ref{item: slice inequality} and \ref{item: slice psi}, for each $t$, every measurable unit vector field $\nu$, and every value $\varepsilon_4\in(0,\varepsilon_4^*]$ appearing in $\Psi$,
\begin{equation}\label{eq: slice affine}
\mc{A}\leq\Bigl(\Lambda(\vartheta_*)-10^{-5}+\tfrac{23}{10}(\varepsilon_4^*-\varepsilon_4)\Bigr)|A(t)|^{2}.
\end{equation}
If $A(t) = 0$, both sides vanish. In the present case, $\varepsilon_4\leq\varepsilon_4^*$ by \eqref{eq: epsilon j bound}. Integrating \eqref{eq: slice affine} in $t$ and using $\|A\| = 1$, we obtain from \eqref{eq: master} that
\begin{equation}\label{eq: contradiction 1}
\Lambda(\vartheta)\leq\Lambda(\vartheta_*)-10^{-5}+\tfrac{23}{10}(\varepsilon_4^*-\varepsilon_4)  +  o(1).
\end{equation}
We claim that
\begin{equation}\label{eq: Lambda monotone}
\Lambda(\vartheta)\geq\Lambda(\vartheta_*)+\tfrac{47}{20}(\varepsilon_4^*-\varepsilon_4)
\end{equation}
holds whenever $0<\varepsilon\leq\varepsilon_*$ and $0<\sigma\leq\frac{1}{1+\varepsilon}$, which contradicts \eqref{eq: contradiction 1} when the index is sufficiently large. To prove this, we first note that $\sigma = 1-\varepsilon\vartheta$, and hence $\varepsilon = \frac{2\varepsilon_4}{1-\varepsilon_4\vartheta}$. Substituting this into the assumption $\sigma\leq\frac{1}{1  +  \varepsilon}$, that is, $\vartheta(1+\varepsilon)\geq1$, gives
$$
\varepsilon_4\geq\phi(\vartheta): = \frac{1-\vartheta}{\vartheta(3-\vartheta)}\quad\text{if }\vartheta\leq1.
$$
The function $\phi$ is decreasing on $(0,1]$ with $\phi(\vartheta_*) = \varepsilon_4^*$ and $\phi(1) = 0$, and
$$
\frac{1}{|\phi'(\vartheta)|} = \frac{\vartheta^{2}(3-\vartheta)^{2}}{3-2\vartheta+\vartheta^{2}}\geq\frac32\quad\text{on }[\vartheta_*,1].
$$
If $\vartheta\leq1$, then $\phi(\vartheta)\leq\varepsilon_4\leq\varepsilon_4^* = \phi(\vartheta_*)$, so $\vartheta\geq\vartheta_*$ and $\vartheta-\vartheta_*\geq\frac32(\phi(\vartheta_*)-\phi(\vartheta))\geq\frac32(\varepsilon_4^*-\varepsilon_4)$. If $\vartheta>1$, the same lower bound holds since $\vartheta_*  +  \frac32\varepsilon_4^*<1$. The function $\Lambda$ is convex and satisfies
$$
\Lambda'(\vartheta_*) = \frac{2\kappa_1^{2}\theta_{\mathrm e}}{\kappa_2(1+\theta_{\mathrm e})}\vartheta_*+\frac{\kappa_1}{1  +  \theta_{\mathrm e}}>\frac{157}{100}.
$$
Since $\frac32\cdot\frac{157}{100}>\frac{47}{20}$, this proves \eqref{eq: Lambda monotone}.
\end{proof}

We now prove Proposition \ref{prop: slice}. Let $A\neq0$ be a symmetric matrix with trace zero. Its largest eigenvalue is positive and its smallest eigenvalue is negative. The expression \eqref{eq: slice expression} is homogeneous of degree two under scaling $A$, $B$, $W$ by the same factor, and it is invariant under replacing all three by their negatives. It is also invariant under orthogonal changes of coordinates in $g$. We may therefore assume that $A$ is a diagonal matrix with eigenvalues $\lambda_1,\dots,\lambda_n$, where $\lambda_1$ is the largest eigenvalue and $\lambda_2$ is the smallest eigenvalue, satisfying
\begin{equation}\label{eq: normalized spectrum}
\lambda_1 = \frac{1+q}{\sqrt2}\qquad\text{and}\qquad\lambda_2 = \frac{q-1}{\sqrt2}\qquad\text{with }0\leq q<1,
\end{equation}
and define the test functions for such matrices. In the general case, we reverse these three steps of normalization. Since the test functions are given by explicit formulas on finitely many Borel sets of normalized matrices, the measurability required in Proposition \ref{prop: slice} holds. Under this normalization, $\bar\lambda = \frac{q}{\sqrt2}$. We set
\begin{equation}\label{eq: spectrum notation}
y_i: = \sqrt2\,\lambda_i\in[q-1,q+1],\qquad h: = \sum_{i\geq3}\lambda_i^{2}\qquad\text{and}\qquad\varrho: = |A|^{2} = 1  +  q^{2}+h,
\end{equation}
so that
$$
\sum_{i = 1}^{n}y_i = 0\qquad\text{and}\qquad\sum_{i\geq3}y_i^{2} = 2h.
$$

We first obtain an upper bound in which the unit vector field $\nu$ does not appear. Choose even measurable functions $\Delta>0$ and $\upsilon$ of $g$ such that the symmetric matrix
\begin{equation}\label{eq: S}
S: = \frac{1}{\Delta}\Bigl(\sqrt2\,\bigl(A+B-\bar\lambda I\bigr)  +  \upsilon I\Bigr)\quad\text{has its spectrum in }[-1,1]
\end{equation}
for all $g$, and set
\begin{equation}\label{eq: angular quantities}
\Psi_*: = \frac{\Psi}{\sqrt2},\qquad Y: = |\widehat G|^{2},\qquad Y_S: = S[\widehat G],\qquad V: = \Delta(\Psi_*-2\mu_1\upsilon)
\end{equation}
and
\begin{equation}\label{eq: P N}
P: = V^{2}+2\mu_4VY_S+\mu_4^{2}Y^{2},\qquad N: = \mu_4^{2}\bigl(Y^{2}-Y_S^{2}\bigr).
\end{equation}
Here $|Y_S|\leq Y$ and $P-N = (V  +  \mu_4Y_S)^{2}$. The next lemma bounds the expression \eqref{eq: slice expression} from above by an integral in which the field $\nu$ does not appear.

\begin{lemma}\label{lem: angular}
Assume that $A$ is normalized as in \eqref{eq: normalized spectrum}, $(B,W)$ is a test pair, and $\Delta$ and $\upsilon$ are as in \eqref{eq: S}. Then for any even measurable function $T\geq\mu_2\Delta^{2}$, which we call a height, and any measurable unit vector field $\nu$,
\begin{equation}\label{eq: angular}
\mc{A}\leq\mu_3q^{2}+\mc{C}_A+\E  \Bigl[T  +  \mu_1\Delta^{2}-\Psi_*\upsilon+\mu_1\upsilon^{2}-\mu_4Y+\frac{P}{4T}-\frac{\mu_1\Delta^{2}N}{4T(T  +  \mu_1\Delta^{2})}\Bigr].
\end{equation}
\end{lemma}
\begin{proof}
Set $z: = S[\nu]$, so that $|z|\leq1$ and $k-\bar\lambda = \frac{1}{\sqrt2}(\Delta z-\upsilon)$. Since $\E \Psi = 0$, the first, second, and fourth terms of \eqref{eq: slice expression} are
$$
\E  \bigl[\Psi_*(\Delta z-\upsilon)\bigr]+\mu_2\,\E \bigl[\Delta^{2}(z^{\mathrm{odd}})^{2}\bigr]+\mu_1\,\E  \bigl[(\Delta z-\upsilon)^{2}\bigr].
$$
For the third term, we use the fact that $I  +  S$ and $I-S$ are positive semidefinite. By the Cauchy--Schwarz inequality for both matrices,
$$
\begin{aligned}
|\nu\cdot\widehat G|&\leq\tfrac12\bigl|(I+S)[\nu,\widehat G]\bigr|+\tfrac12\bigl|(I-S)[\nu,\widehat G]\bigr|\\\\
&\leq\tfrac12\sqrt{(1  +  z)(Y+Y_S)}+\tfrac12\sqrt{(1-z)(Y-Y_S)},
\end{aligned}
$$
and taking the square gives $2(\nu\cdot\widehat G)^{2}\leq Y  +  zY_S+\sqrt{(1-z^{2})(Y^{2}-Y_S^{2})}$. Since $|\Pi_\nu\widehat G|^{2} = Y-(\nu\cdot\widehat G)^{2}$, we obtain
$$
\begin{aligned}
\mc{A}\leq\mu_3q^{2}+\mc{C}_A  +  \E \Bigl[&-\Psi_*\upsilon+\mu_1\upsilon^{2}-\mu_4Y+(V  +  \mu_4Y_S)z+\sqrt N\sqrt{1-z^{2}}\\
&+\mu_1\Delta^{2}z^{2}  +  \mu_2\Delta^{2}(z^{\mathrm{odd}})^{2}\Bigr].
\end{aligned}
$$
The functions $\Psi_*$, $Y$, $Y_S$, $V$, $N$ are even functions of $g$, because $Q$ and $\psi$ are even, $\widehat G$ is odd, and $S$ is even. We average the values of the integrand at the two points $g$ and $-g$. Let $z_1$ and $z_2$ be the average of $z$ and the average of $\sqrt{1-z^{2}}$ at these two points, respectively. Then the average of $z^{2}$ is at most $1-z_2^{2}$. Moreover, $(z^{\mathrm{odd}})^{2}$, which is obtained by subtracting $z_1^{2}$ from the average of $z^{2}$, is at most $1-z_1^{2}-z_2^{2}$. Since $T\geq\mu_2\Delta^{2}$, the average of the integrand is bounded above by
$$
-\Psi_*\upsilon+\mu_1\upsilon^{2}-\mu_4Y+T  +  \mu_1\Delta^{2}+\bigl((V+\mu_4Y_S)z_1-Tz_1^{2}\bigr)  +  \bigl(\sqrt N\,z_2-(T+\mu_1\Delta^{2})z_2^{2}\bigr).
$$
Taking the maximum over all real numbers $z_1$ and $z_2$ yields the upper bound $\frac{P-N}{4T}+\frac{N}{4(T  +  \mu_1\Delta^{2})}$ for the last two bracketed terms, which gives \eqref{eq: angular}.
\end{proof}

The first case of Proposition \ref{prop: slice} concerns matrices whose spectrum is spread out, in the sense that $\varrho\geq\frac{13}{8}$. For these no correction is needed.

\begin{lemma}\label{lem: spread}
Let $A$ be normalized by \eqref{eq: normalized spectrum} and assume that $\varrho\geq\frac{13}{8}$. Then, with $B=0$ and $W=0$,
$$
\mc{A}\leq\tfrac{6899}{10000}\,\varrho-\tfrac{1}{1000}
$$
for every measurable field $\nu$ of unit vectors.
\end{lemma}

Since $\Lambda(\vartheta_*)>\frac{6899}{10000}+4\cdot10^{-5}$ by a direct computation with the rational numbers \eqref{eq: tau constants}, Lemma \ref{lem: spread} proves Proposition \ref{prop: slice} in the case $\varrho\geq\frac{13}{8}$. Here $\psi=0$, so that \ref{item: slice psi} is trivial.

\begin{proof}[Proof of Lemma \ref{lem: spread}]
We apply Lemma \ref{lem: angular} with $\Delta=1$ and $\upsilon=0$, which is admissible because the eigenvalues of $\sqrt2(A-\bar\lambda I)$ are the numbers $y_i-q\in[-1,1]$. It is convenient to replace the constants by rounded values. Let
$$
\bar\mu_1:=\tfrac{291}{1000},\qquad\bar\mu_2:=\tfrac{405}{1000},\qquad\bar\mu_3:=\tfrac{22}{1000},\qquad\bar\mu_4:=\tfrac{138}{100}\qquad\text{and}\qquad\Lambda_0:=\tfrac{6899}{10000}.
$$
By \eqref{eq: decimals} we have $\mu_i\leq\bar\mu_i$ for $i\in\{1,2,3\}$ and $\mu_4\geq\bar\mu_4$. All terms of \eqref{eq: slice expression} with the factors $\mu_1$, $\mu_2$ and $\mu_3$ are nonnegative, and $\E|\Pi_\nu G|^2\geq0$. Hence $\mc{A}$ does not decrease if $\mu_i$ is replaced by $\bar\mu_i$ for $i\in\{1,2,3,4\}$, and Lemma \ref{lem: angular} holds for the modified expression with the same proof. We choose
$$
T:=\bar\mu_2+\tfrac12\bar\mu_4Y\qquad\text{and set}\qquad\xi:=\frac{\bar\mu_4Y}{2T}\in[0,1),
$$
so that $1-\xi=\frac{\bar\mu_2}{T}$. Since $B=W=0$, we have $\psi=0$ and hence
$$
\Psi_*=\frac{Q}{\sqrt2}=\frac12\sum_i y_i(g_i^2-1).
$$
It follows that
\begin{equation}\label{eq: spread 1}
\mc{A}\leq\bar\mu_3q^2+\E\Bigl[\bar\mu_1+\bar\mu_2(1-\xi)+\frac{\Psi_*^2+2\bar\mu_4\Psi_*Y_S}{4T}-\frac{\bar\mu_1\,\xi^2}{\Phi_0}\Bigl(1-\frac{Y_S^2}{Y^2}\Bigr)\Bigr]
\end{equation}
with $\Phi_0:=1+\frac{\bar\mu_1}{\bar\mu_2}(1-\xi)$, where we used the identities $T-\bar\mu_4Y+\frac{\bar\mu_4^2Y^2}{4T}=\bar\mu_2(1-\xi)$ and $\frac{\bar\mu_4^2Y^2}{4T(T+\bar\mu_1)}=\frac{\xi^2}{\Phi_0}$.

The terms with $\Psi_*$ are evaluated by Gaussian integration by parts. In the present case $Y=\sum_i\lambda_i^2g_i^2$ and $Y_S=\sum_i\lambda_i^2g_i^2(y_i-q)$. We introduce the weights $w_i:=\frac{\lambda_i^2g_i^2}{Y}$, which sum to one, and their moments
$$
m_1:=\sum_iw_i(y_i-q)=\frac{Y_S}{Y}\in[-1,1]\qquad\text{and}\qquad m_2:=\sum_iw_i(y_i-q)^2\in[0,1].
$$
For a smooth function $f$ of three variables whose derivatives have polynomial growth, the identities $\E[(g_i^2-1)\phi]=\E[g_i\partial_i\phi]$ and $2\lambda_i^2=y_i^2$ give
$$
\E\bigl[\Psi_*f(\Psi_*,Y,Y_S)\bigr]=\E\bigl[Y\partial_1f+(q+m_1)Y\,\partial_2f+(qm_1+m_2)Y\,\partial_3f\bigr].
$$
Applying this identity twice, and once more in the form $\E[(Y-\varrho)\phi]=\E[\sum_i\lambda_i^2g_i\partial_i\phi]$, we obtain for smooth functions $f$ and $\phi$ of $Y\geq0$ with bounded derivatives
\begin{equation}\label{eq: spread 2}
\begin{aligned}
\E\bigl[\Psi_*^2f\bigr]&=\E\bigl[Yf+(q^2+2qm_1+m_2)Yf'+(q+m_1)^2Y^2f''\bigr],\\
\E\bigl[\Psi_*Y_Sf\bigr]&=\E\bigl[(qm_1+m_2)Yf+m_1(q+m_1)Y^2f'\bigr],\\
0&=\E\bigl[(\varrho-Y)\phi+(q^2+2qm_1+m_2)Y\phi'\bigr].
\end{aligned}
\end{equation}
We use the first two identities with $f=\frac{1}{4T}$, for which $Yf=\frac{\xi}{2\bar\mu_4}$, $Yf'=-\frac{\xi(1-\xi)}{4\bar\mu_2}$, $Y^2f'=-\frac{\xi^2}{2\bar\mu_4}$ and $Y^2f''=\frac{\xi^2(1-\xi)}{2\bar\mu_2}$. The third identity is added as a multiplier, with the function
$$
\phi:=(1-\xi)\bigl(\tfrac{439}{1000}-\tfrac{187}{1000}(1-\xi)\bigr),\qquad\text{for which}\qquad Y\phi'=-\xi\phi_1
$$
with $\phi_1:=(1-\xi)\bigl(\tfrac{439}{1000}-\tfrac{374}{1000}(1-\xi)\bigr)$.
From \eqref{eq: spread 1} and \eqref{eq: spread 2} we get $\mc{A}-\Lambda_0\varrho\leq\E\,\Gamma$, where
\begin{equation}\label{eq: G integrand}
\begin{aligned}
\Gamma:={}&\bar\mu_1+\bar\mu_2(1-\xi)+(\phi-\Lambda_0)\varrho+\bar\mu_3q^2+\frac{\xi}{2\bar\mu_4}\\
&-\frac{2\bar\mu_2}{\bar\mu_4}\,\xi\bigl(\tfrac{439}{1000}-\tfrac{187}{1000}(1-\xi)\bigr)+m_2\,\xi\Bigl(1-\frac{1-\xi}{4\bar\mu_2}-\phi_1\Bigr)\\
&+q^2\,\xi\Bigl(\frac{(1-\xi)(2\xi-1)}{4\bar\mu_2}-\phi_1\Bigr)+2qm_1\,\xi\Bigl(\frac{(1-\xi)(2\xi-1)}{4\bar\mu_2}+\frac{1-\xi}{2}-\phi_1\Bigr)\\
&+m_1^2\,\xi^2\Bigl(\frac{1-\xi}{2\bar\mu_2}-1\Bigr)-\frac{\bar\mu_1\,\xi^2(1-m_1^2)}{\Phi_0}.
\end{aligned}
\end{equation}
The coefficient of $m_2$ equals $\frac{\xi}{81000}(30294\,\xi^2+24971\,\xi+25735)$ and is therefore nonnegative. Hence $\Gamma$ does not decrease if $m_2$ is replaced by $1$. After this replacement, $\Phi_0\Gamma$ is of the form
\begin{equation}\label{eq: quartic}
\gamma_0(\xi)+\gamma_1(\xi)\,q^2+2\gamma_2(\xi)\,qm_1+\gamma_3(\xi)\,m_1^2-\gamma_4(\xi)\bigl(\varrho-\tfrac{13}{8}\bigr),
\end{equation}
where $\gamma_0,\dots,\gamma_4$ are polynomials of degree at most four with rational coefficients, which are read off from \eqref{eq: G integrand}. For instance $\gamma_4=\Phi_0(\Lambda_0-\phi)$.

It remains to show that \eqref{eq: quartic} is negative for $\xi\in[0,1]$, $|m_1|\leq1$, $\varrho\geq\frac{13}{8}$ and $0\leq q^2\leq\varrho-1$. For this we use Bernstein coefficients. If $R$ is a polynomial of degree at most $r$ and $R(a+(b-a)x)=\sum_iR_ix^i$, then
\begin{equation}\label{eq: Bernstein}
R\bigl(a+(b-a)x\bigr)=\sum_{j=0}^r\beta_j\binom rjx^j(1-x)^{r-j}\qquad\text{with}\qquad\beta_j:=\sum_{i\leq j}R_i\binom ji\binom ri^{-1},
\end{equation}
so that every common upper or lower bound for the numbers $\beta_0,\dots,\beta_r$, which are the Bernstein coefficients of $R$ of order $r$ on $[a,b]$, is a bound for $R$ on $[a,b]$. We take $r=4$ and each of the intervals $[0,\frac12]$, $[\frac12,\frac34]$ and $[\frac34,1]$. For a fixed interval and a fixed index $j$, let $\beta^{(0)},\dots,\beta^{(4)}$ be the Bernstein coefficients with index $j$ of $\gamma_0,\dots,\gamma_4$. We have to bound $\beta^{(0)}+\beta^{(1)}q^2+2\beta^{(2)}qm_1+\beta^{(3)}m_1^2-\beta^{(4)}(\varrho-\frac{13}{8})$ from above. If $\beta^{(3)}<0$, we complete the square in $m_1$ and use $q^2\leq\frac58+(\varrho-\frac{13}{8})$. This gives the upper bound
\begin{equation}\label{eq: Bernstein bound}
\beta^{(0)}+\tfrac58\,b+b'-\bigl(\beta^{(4)}-b\bigr)\bigl(\varrho-\tfrac{13}{8}\bigr)
\end{equation}
with $b:=\max\bigl\{\beta^{(1)}-\frac{(\beta^{(2)})^2}{\beta^{(3)}},0\bigr\}$ and $b':=0$. If $\beta^{(3)}\geq0$ and $\beta^{(1)}<0$, we complete the square in $q$ and use $m_1^2\leq1$, which gives \eqref{eq: Bernstein bound} with $b:=0$ and $b':=\max\bigl\{\beta^{(3)}-\frac{(\beta^{(2)})^2}{\beta^{(1)}},0\bigr\}$. In the single remaining instance, which is the index $j=0$ on the first interval, we have $\beta^{(2)}=\beta^{(3)}=0$, and \eqref{eq: Bernstein bound} holds with $b:=\max\{\beta^{(1)},0\}$ and $b':=0$. The numbers $-10^4(\beta^{(0)}+\frac58b+b')$, rounded downward to integers, are given in Table \ref{table: spread}, and in all fifteen instances $\beta^{(4)}-b>\frac{62}{100}$. Since $1\leq\Phi_0<2$, we conclude that
$$
\Gamma\leq\tfrac12\,\Phi_0\Gamma\leq-\tfrac{12}{10000}-\tfrac{31}{100}\bigl(\varrho-\tfrac{13}{8}\bigr),
$$
which proves the lemma.
\end{proof}

\begin{table}[ht]
\centering
\caption{Lower bounds for $-10^4(\beta^{(0)}+\frac58b+b')$ in the proof of Lemma \ref{lem: spread}.}\label{table: spread}
\footnotesize
\begin{tabular}{crrrrr}
\toprule
interval&$j=0$&$j=1$&$j=2$&$j=3$&$j=4$\\
\midrule
$[0,\frac12]$&$31$&$69$&$61$&$24$&$89$\\[0.5mm]
$[\frac12,\frac34]$&$89$&$95$&$99$&$116$&$134$\\[0.5mm]
$[\frac34,1]$&$134$&$87$&$49$&$27$&$26$\\
\bottomrule
\end{tabular}
\end{table}

It now remains to prove Proposition \ref{prop: slice} for normalized matrices satisfying $\varrho\leq\frac{13}{8}$, that is, $q^{2}  +  h\leq\frac58$. Such matrices are close to a multiple of a matrix with eigenvalues $1$, $-1$, and $0$. In this case the bound of Lemma \ref{lem: angular} without correction is not sufficient, and both test functions are needed. We construct these test functions from the directions of the largest and smallest eigenvalues. Write
$$
g_1^{2} = \rho(1+c)\qquad\text{and}\qquad g_2^{2} = \rho(1-c).
$$
Then $\rho$ has density $e^{-\rho}$ on $(0,\infty)$, and $c = \cos\varphi$ for an angle $\varphi$ uniformly distributed on $[0,\pi]$. The variables $\rho$, $\varphi$, and $(g_3,\dots,g_n)$ are independent. Both $\rho$ and $c$ are even functions of $g$. Denoting by $\He_j$ the monic Hermite polynomial of degree j, so that $\He_2(x) = x^{2}-1$, $\He_3(x) = x^{3}-3x$, and $\He_4(x) = x^{4}-6x^{2}+3$, we fix the constants
$$
(\omega_1,\omega_2,\omega_3,\omega_4,\omega_5): = \bigl(\tfrac{105}{100},\tfrac{91}{100},-\tfrac{7}{100},-\tfrac{22}{1000},\tfrac{4}{100}\bigr).
$$
The remaining parameters depend on the position of $(q,\sqrt{2h})$ and are given by the five rows of Table \ref{table: rows}. The rectangles in the second and third column cover the set $\{q^{2}  +  h\leq\frac58\}$, because there $q\leq0.8$, $\sqrt{2h}\leq1.12$, and $\sqrt{2h}\leq0.88$ if $q\geq0.5$. If several rows apply, we take the first one. In every row $q\leq1-\delta$.

\begin{table}[ht]
\centering
\caption{The parameters of the tests for $\varrho\leq\frac{13}{8}$.}\label{table: rows}
\footnotesize
\begin{tabular}{cccccccccc}
\toprule
row&$q$&$\sqrt{2h}$&$\theta$&$\delta$&$t_0$&$b_0$&$a_0$&$b_1$&$a_1$\\
\midrule
1 & $[0,0.2]$ & $[0,0.7]$ & $0.09$ & $0.8$ & $0.405$ & $-0.04$ & $0.96$ & $0$ & $0$\\
2 & $[0,0.2]$ & $[0.7,1.12]$ & $0.07$ & $0.8$ & $0.75$ & $0.26$ & $1$ & $0.04$ & $0.06$\\
3 & $[0.2,0.5]$ & $[0,0.7]$ & $0.08$ & $0.5$ & $0.405$ & $0$ & $1.05$ & $-0.1$ & $0.33$\\
4 & $[0.2,0.5]$ & $[0.7,1.12]$ & $0.062$ & $0.5$ & $0.75$ & $0.21$ & $1$ & $-0.09$ & $0.29$\\
5 & $[0.5,0.8]$ & $[0,0.88]$ & $0.04$ & $0.18$ & $0.48$ & $0.07$ & $1.15$ & $-0.095$ & $0.66$\\
\bottomrule
\end{tabular}
\end{table}

For $i\geq3$, set
$$
\chi_i: = \frac{1}{q+\sgn y_i},
$$
with the convention $\sgn0: = 1$, so that $0\leq\chi_iy_i\leq1$. Writing $\upsilon_\rho: = 2\theta\rho c = \theta(g_1^{2}-g_2^{2})$, we define the test functions by
\begin{equation}\label{eq: tests}
\begin{aligned}
B&: = -\frac{\upsilon_\rho}{\sqrt2}\diag\bigl(1,1,\chi_3y_3,\dots,\chi_ny_n\bigr),\\
\widehat G_1&: = \frac{g_1}{\sqrt2}\bigl(\omega_1+\omega_2q  +  \omega_4(g_1^{2}-3)+\omega_5(g_2^{2}-1)\bigr),\\
\widehat G_2&: = -\frac{g_2}{\sqrt2}\bigl(\omega_1-\omega_2q+\omega_4(g_2^{2}-3)  +  \omega_5(g_1^{2}-1)\bigr),\\
\widehat G_i&: = \lambda_i\bigl(\omega_2g_i+\omega_3\He_3(g_i)\bigr)\quad\text{for }i\geq3,
\end{aligned}
\end{equation}
and $W: = \widehat G-G$. Each entry of $B$ is a multiple of $\He_2(g_1)-\He_2(g_2)$ and belongs to $\mc{H}_2$. Each entry of $W$ is a sum of degree-one and degree-three terms, and its linear part is given by the diagonal matrix with entries $\frac{1}{\sqrt2}(\omega_1-1+(\omega_2-1)q)$, $-\frac{1}{\sqrt2}(\omega_1-1-(\omega_2-1)q)$, and $(\omega_2-1)\lambda_i$. Since the sum of the eigenvalues $\lambda_3,\dots,\lambda_n$ is $-\sqrt2\,q$, its trace is zero. Hence $(B,W)$ is an admissible test pair on this slice. Computing with the rule $(x-\frac{d}{dx})\He_j = \He_{j  +  1}$ gives
\begin{equation}\label{eq: psi explicit}
\psi = -\frac{\theta'}{\sqrt2}\bigl(\He_4(g_1)-\He_4(g_2)\bigr)+\sum_{i\geq3}\lambda_i\bigl(-\upsilon_\rho\chi_i\He_2(g_i)+\kappa_1\kappa_3\omega_3\He_4(g_i)\bigr)
\end{equation}
where $\theta': = \theta-\kappa_1\kappa_3\omega_4$.
In this computation, the mixed term $\He_2(g_1)\He_2(g_2)$ vanishes in $(D_g^*)^{2}B$, and the terms containing $\omega_5$ vanish in $D_g^*W_3$. For a function $\phi$ on $[q-1,q  +  1]$, we write
$$
\langle\phi\rangle: = \frac1h\sum_{i\geq3}\lambda_i^{2}\,\phi(y_i)
$$
for the average with respect to the weights $\frac{\lambda_i^{2}}{h}$, and we use the same notation for expressions in $y_i$ and $\chi_i$. When $h = 0$, every term below containing such an average has a factor of $h$ and therefore vanishes. By orthogonality,
\begin{equation}\label{eq: test norms}
\begin{aligned}
\E |B|^{2}& = 4\theta^{2}\bigl(1+h\langle\chi^{2}\rangle\bigr),\\
\E  \psi^{2}& = 24\theta'^{2}+h\bigl(8\theta^{2}\langle\chi^{2}\rangle  +  24(\kappa_1\kappa_3\omega_3)^{2}\bigr),\\
\E |W|^{2}& = (\omega_1-1)^{2}+(\omega_2-1)^{2}(q^{2}+h)  +  6\omega_4^{2}+2\omega_5^{2}+6\omega_3^{2}h.
\end{aligned}
\end{equation}
Since $\chi_i^{2}\leq(1-q)^{-2}\leq25$, statement \ref{item: slice bounds} of Proposition \ref{prop: slice} holds.

To apply Lemma \ref{lem: angular}, we choose the functions $\Delta$ and $\upsilon$ as follows. Set
\begin{equation}\label{eq: recentering}
\varsigma: = \sgn c,\qquad m: = \varsigma\bigl(\theta\rho-\tfrac\delta2\bigr)_  +  ,\qquad\Delta: = 1+|m|\qquad\text{and}\qquad\upsilon: = \upsilon_\rho-m.
\end{equation}
These are even functions of $g$. The matrix $\Delta S$ in \eqref{eq: S} is diagonal. Its first two entries are $1-m$ and $-1-m$, and the entries for $i\geq3$ are
$$
\iota(y_i): = y_i-q+\upsilon-\upsilon_\rho\chi_iy_i = \chi_iy_i\bigl(\sgn y_i-m\bigr)  +  (1-\chi_iy_i)(\upsilon-q).
$$
Considering the cases $\theta\rho\leq\frac\delta2$ and $\theta\rho>\frac\delta2$ separately, we check that $|\upsilon|\leq\delta+|m|$. Since $q\leq1-\delta$, each number $\iota(y_i)$ is a convex combination of two numbers whose absolute values are at most $\Delta$. Hence \eqref{eq: S} holds.

\begin{proof}[Proof of \ref{item: slice psi} of Proposition \ref{prop: slice} for $\varrho\leq\frac{13}{8}$]
The function $\psi$ is orthogonal to constant functions and to the quadratic function $\upsilon_\rho$. Writing $z = S[\nu]$ as in the proof of Lemma \ref{lem: angular}, we have $k-\bar\lambda+\frac{1}{\sqrt2}\upsilon_\rho = \frac{1}{\sqrt2}(\Delta z  +  m)$, whose absolute value is at most $\frac{1}{\sqrt2}(1+2|m|)$. Hence
$$
\bigl|\E  [\psi k]\bigr|\leq\frac{1}{\sqrt2}\bigl(\E \psi^{2}\bigr)^{\frac12}\bigl(\E  (1+2|m|)^{2}\bigr)^{\frac12}.
$$
By \eqref{eq: recentering}, in every row $\E (1  +  2|m|)^{2} = 1+(4\theta+8\theta^{2})e^{-\frac{\delta}{2\theta}}<\frac{102}{100}$. By \eqref{eq: test norms}, the value of $\theta'$, and the bound $\langle\chi^{2}\rangle\leq(1-q)^{-2}$ on the rectangle of the corresponding row, we obtain $\E  \psi^{2}\leq\frac{325}{1000}(1  +  h)$ in the first four rows and $\E \psi^{2}\leq\frac{93}{1000}+\frac{44}{100}h$ in the fifth row, where $q\geq\frac12$. In both cases $\E  \psi^{2}\leq\frac{325}{1000}\varrho$. Since $\varrho\geq1$ and $\mu_5<\frac{552}{100}$, the claim follows.
\end{proof}

From now on $\varepsilon_4 = \varepsilon_4^*$, and we abbreviate
$$
\Lambda_*: = \Lambda(\vartheta_*),\qquad\mu_6: = \mu_5\varepsilon_4^*\qquad\text{and}\qquad z_0: = -\mu_6\kappa_1\kappa_3\omega_3.
$$
We compute the right hand side of \eqref{eq: angular} by conditioning on $(\rho,c)$, that is, by integrating first in $g_3,\dots,g_n$. Set
$$
\begin{aligned}
U&: = q(\rho-1)+\rho c  +  2\mu_6\theta'\rho c(\rho-3),&\qquad V_0&: = U-2\mu_1\upsilon,\\
Y_0&: = \widehat G_1^{2}+\widehat G_2^{2},&\qquad J_0&: = \widehat G_1^{2}-\widehat G_2^{2}-m Y_0,
\end{aligned}
$$
which are functions of $(\rho,c)$ and $q$. By \eqref{eq: psi explicit} and $\He_4(g_1)-\He_4(g_2) = 4\rho c(\rho-3)$,
\begin{equation}\label{eq: Psi star explicit}
\Psi_* = U+\sum_{i\geq3}\frac{y_i}{2}\bigl(w_i\He_2(g_i)  +  z_0\He_4(g_i)\bigr)\quad\text{with }w_i: = 1+\mu_6\upsilon_\rho\chi_i,
\end{equation}
whereas
$$
Y = Y_0+\sum_{i\geq3}\lambda_i^{2}X_i^{2}\qquad\text{and}\qquad\Delta Y_S = J_0  +  \sum_{i\geq3}\lambda_i^{2}\,\iota(y_i)X_i^{2}
$$
with $X_i: = \omega_2g_i+\omega_3\He_3(g_i)$. The required moments are those of $X: = \omega_2x+\omega_3\He_3(x)$ with respect to the standard Gaussian measure on $\mathbb{R}$, given by
$$
\begin{aligned}
\varkappa_0&: = \E  X^{2} = \omega_2^{2}  +  6\omega_3^{2},\\
\varkappa_2&: = \tfrac12\E  [X^{2}\He_2] = \omega_2^{2}+6\omega_2\omega_3+18\omega_3^{2},\\
\varkappa_4&: = \tfrac12\E [X^{2}\He_4] = 24\omega_2\omega_3  +  108\omega_3^{2},\\
\varkappa_{\mathrm v}&: = \E   X^{4}-(\E  X^{2})^{2},
\end{aligned}
$$
where
$$
\varkappa_{\mathrm v} = 2\omega_2^{4}+24\omega_2^{3}\omega_3+240\omega_2^{2}\omega_3^{2}  +  1296\omega_2\omega_3^{3}+3312\omega_3^{4}.
$$
For $y\in[q-1,q+1]$, set $\chi: = (q  +  \sgn y)^{-1}$, $w: = 1+\mu_6\upsilon_\rho\chi$, and $\iota: = y-q+\upsilon-\upsilon_\rho\chi y$, and define
$$
\begin{aligned}
P_c: = {}&\Delta^{2}\bigl(V_0^{2}  +  h(w^{2}+12z_0^{2})\bigr)+\mu_4^{2}\bigl((Y_0  +  h\varkappa_0)^{2}+\tfrac12h\varkappa_{\mathrm v}y^{2}\bigr)\\
&+2\mu_4\bigl(V_0(J_0  +  h\varkappa_0\iota)+hy\iota(w\varkappa_2+z_0\varkappa_4)\bigr),\\
Z_c: = {}&\mu_4^{2}\bigl(\Delta^{2}Y_0^{2}-J_0^{2}  +  2h\varkappa_0(\Delta^{2}Y_0-\iota J_0)\bigr).
\end{aligned}
$$
For each sign of $c$, the function $T$ defined below is piecewise affine in $\rho$ and is smaller than $\mu_2\Delta^{2}$ when $\rho$ is sufficiently large. We apply Lemma \ref{lem: angular} with the height $\max\{T,\mu_2\Delta^{2}\}$ and use the exponential tail of $\rho$ to control the error made when replacing this maximum by $T$ in the integral. Set
\begin{equation}\label{eq: height}
T: = \max\bigl\{t_0,\ b_0+\varsigma b_1+(a_0  +  \varsigma a_1)\rho\bigr\}.
\end{equation}
Here the parameters are as in Table \ref{table: rows}. Finally, let $\mc{C}_\chi$ be the number obtained from $\mc{C}_A$ by replacing $\langle\chi^{2}\rangle$ with $\chi^{2}$ in \eqref{eq: test norms}, and define
\begin{equation}\label{eq: L scalar}
\begin{aligned}
\mc{L}(q,h,y): = \Lambda_*\varrho-\mu_3q^{2}-\mc{C}_\chi-\E  \Bigl[&T+\mu_1\Delta^{2}-U\upsilon+\mu_1\upsilon^{2}-\mu_4(Y_0  +  h\varkappa_0)\\
&+\frac{P_c}{4T}-\frac{\mu_1(1-2|m|)\,Z_c}{4T(T+\mu_1)}\Bigr],
\end{aligned}
\end{equation}
where the expectation is taken over $(\rho,c)$. The next lemma reduces \ref{item: slice inequality} of Proposition \ref{prop: slice} for $\varrho\leq\frac{13}{8}$ to a lower bound for this function.

\begin{lemma}\label{lem: conditional}
Assume that $A$ is normalized as in \eqref{eq: normalized spectrum} with $\varrho\leq\frac{13}{8}$, the test functions are given by \eqref{eq: tests}, and $\varepsilon_4 = \varepsilon_4^*$. Then for every measurable unit vector field $\nu$,
$$
\Lambda_*\varrho-\mc{A}\geq\bigl\langle\mc{L}(q,h,\cdot)\bigr\rangle-10^{-9},
$$
where the average is replaced by $\mc{L}(q,0,0)$ when $h = 0$.
\end{lemma}
\begin{proof}
We first verify that $T\geq\mu_2\Delta^{2}$ for $\rho\leq32$. Since $\mu_2<t_0\leq T$, this inequality holds wherever $\theta\rho\leq\frac\delta2$, as $\Delta = 1$ there. For each row and each sign $\varsigma$, we have $a_0  +  \varsigma a_1>0$, and the two expressions in \eqref{eq: height} coincide at some value of $\rho$ smaller than $\frac{\delta}{2\theta}$. Hence for $\theta\rho>\frac\delta2$, the height $T$ is an affine function of $\rho$, and the difference $T-\mu_2\Delta^{2}$ is a concave function of $\rho$ that is positive at both endpoints $\rho = \frac{\delta}{2\theta}$ and $\rho = 32$. We apply Lemma \ref{lem: angular} with the height $T': = \max\{T,\mu_2\Delta^{2}\}$. In \eqref{eq: angular}, after subtracting $T$ from the integrand, the result is a nonincreasing function of the height, because the height enters only through $\frac{P-N}{4T}+\frac{N}{4(T+\mu_1\Delta^{2})}$ and $P\geq N\geq0$. Replacing $T'$ by $T$ therefore changes the right hand side of \eqref{eq: angular} by at most
$$
\E \bigl[(\mu_2\Delta^{2}-T)_  +  \bigr]\leq\mu_2\int_{32}^\infty(1+\theta\rho)^{2}e^{-\rho}\,d\rho<10^{-9}.
$$
We now fix $(\rho,c)$ and take the conditional expectation of the integrand with respect to $(g_3,\dots,g_n)$. The functions $T$, $\Delta$, $\upsilon$, and $m$ depend only on $(\rho,c)$. By \eqref{eq: Psi star explicit}, the conditional expectations of $\Psi_*$ and $Y$ are $U$ and $Y_0+h\varkappa_0$, respectively. Since the variables $g_i$ are independent, satisfy $\E  \He_2^{2} = 2$ and $\E \He_4^{2} = 24$, and $\frac14y_i^{2} = \frac12\lambda_i^{2}$, definitions \eqref{eq: angular quantities} and \eqref{eq: P N} give
$$
\E  \bigl[P\,\big|\,\rho,c\bigr] = \langle P_c\rangle.
$$
Moreover, $\Delta^{2}N = \mu_4^{2}(\Delta^{2}Y^{2}-(\Delta Y_S)^{2})$, and in the expansion of this expression around $Y_0$ and $J_0$, the term $\Delta^{2}(Y-Y_0)^{2}-(\Delta Y_S-J_0)^{2}$ is nonnegative because $|\iota(y_i)|\leq\Delta$. Thus
$$
\E \bigl[\Delta^{2}N\,\big|\,\rho,c\bigr]\geq\langle Z_c\rangle\geq0,
$$
where the last inequality follows from $|J_0|\leq\Delta Y_0$ and $|\iota|\leq\Delta$. Finally, since $\Delta = 1  +  |m|$ and $(1-2x)(1+x)^{2}\leq1$ for $x\geq0$, we have $\frac{1}{T+\mu_1\Delta^{2}}\geq\frac{1-2|m|}{T  +  \mu_1}$. The conditional expectation of the last term in \eqref{eq: angular} is therefore at most $-\frac{\mu_1(1-2|m|)_+\langle Z_c\rangle}{4T(T+\mu_1)}$, and since $\langle Z_c\rangle\geq0$ we may drop the positive part. Substituting this into \eqref{eq: angular} and using that $\mc{C}_A = \langle\mc{C}_\chi\rangle$ because $\mc{C}_A$ is an affine function of $\langle\chi^{2}\rangle$, we obtain the claim.
\end{proof}

The function $\mc{L}$ is explicit. For fixed $(\rho,c)$ the integrand in \eqref{eq: L scalar} is a polynomial in $q$, $h$, $y$ and $\chi$, whose coefficients are rational functions of $\rho$ and polynomials in $c$ on each of the regions determined by the signs of $c$, of $\theta\rho-\frac\delta2$ and of the difference of the two numbers in \eqref{eq: height}. Collecting the monomials one finds that
\begin{equation}\label{eq: L polynomial}
\mc{L}=\ell_0(q)+h\bigl(\ell_1+\ell_2\,y+\ell_3\,y^2\bigr)+\ell_4h^2\qquad\text{with}\qquad\begin{cases}\ell_1=\ell_{10}(q)+\ell_{11}\chi+\ell_{12}\chi^2,\\ \ell_2=\ell_{20}(q)+\ell_{21}(q)\chi,\\ \ell_3=\ell_{30}+\ell_{31}\chi+\ell_{32}\chi^2,\end{cases}
\end{equation}
where $\ell_0$, $\ell_{10}$, $\ell_{20}$ and $\ell_{21}$ are polynomials in $q$ of degrees at most $4$, $3$, $2$ and $2$, and the remaining coefficients are constants. All coefficients are finite sums of integrals of the form
$$
\int_a^b\rho^je^{-\rho}\,d\rho\qquad\text{and}\qquad\int_a^b\frac{\rho^j}{\alpha\rho+\beta}\,e^{-\rho}\,d\rho
$$
over intervals with rational or infinite endpoints, with rational $\alpha$ and $\beta$, multiplied by rational numbers and by the moments of $c$ over the sets where $c$ has a fixed sign, which are rational multiples of $1$ and $\frac1\pi$. Their evaluation is described in Subsection \ref{subsec: gaussian tables}. Table \ref{table: coefficients} gives the values of the coefficients in units of $10^{-4}$, rounded to the nearest integer. A polynomial in $q$ is represented by the list of its coefficients in increasing order of the powers.

\begin{table}[ht]
\centering
\caption{The coefficients of $\mc{L}$ in \eqref{eq: L polynomial}, in units of $10^{-4}$.}\label{table: coefficients}
\footnotesize
\begin{tabular}{clll}
\toprule
row&$\ell_0$&$\ell_{10}$&$\ell_{11},\ell_{12}$\\
\midrule
1 & $483,0,-6666,0,-3103$ & $6963,0,-4899,0$ & $0,-840$\\
2 & $-1398,1159,-2021,585,-2508$ & $10089,112,-3668,-50$ & $11,-506$\\
3 & $-358,4791,-5564,2410,-2953$ & $7549,382,-4904,-213$ & $49,-663$\\
4 & $-1679,3698,-3436,1835,-2659$ & $9833,299,-3610,-113$ & $24,-397$\\
5 & $-3261,10838,-8285,5270,-3150$ & $8192,507,-4028,-480$ & $54,-166$\\
\bottomrule
\end{tabular}

\medskip
\begin{tabular}{cllll}
\toprule
row&$\ell_{20}$&$\ell_{21}$&$\ell_{30},\ell_{31},\ell_{32}$&$\ell_4$\\
\midrule
1 & $0,5764,0$ & $524,0,116$ & $-8177,0,41$ & $-5544$\\
2 & $182,3450,50$ & $325,-37,53$ & $-4951,-3,19$ & $-3357$\\
3 & $714,5760,213$ & $456,-186,93$ & $-7786,-14,30$ & $-5279$\\
4 & $450,3340,113$ & $319,-103,53$ & $-5095,-7,16$ & $-3454$\\
5 & $1680,4392,480$ & $284,-208,54$ & $-6946,-16,8$ & $-4709$\\
\bottomrule
\end{tabular}
\end{table}

The following lemma is the required lower bound for $\mc{L}$ on the five rectangles.

\begin{lemma}\label{lem: L positive}
For each row of Table \ref{table: rows} and for all $(q,h,y)$ such that $(q,\sqrt{2h})$ lies in the rectangle of the row, $y\in[q-1,q+1]$ and $y^2\leq2h$, we have
$$
\mc{L}(q,h,y)\geq2\cdot10^{-4}.
$$
\end{lemma}
\begin{proof}
We first argue with the polynomial $\mc{L}^\circ$ which is obtained from \eqref{eq: L polynomial} by taking the entries of Table \ref{table: coefficients} as exact, and we denote its coefficients by the same letters. We fix the sign of $y$. Then $\chi^{-1}=q+\sgn y$, and $y$ ranges over the interval between $0$ and $\sgn y\cdot\min\{\sqrt{2h},|\chi|^{-1}\}$, where $|\chi|^{-1}=1+q\,\sgn y$. We claim that on the rectangle of the row
\begin{equation}\label{eq: sign conditions}
\ell_1>0,\qquad\ell_3<0\qquad\text{and}\qquad\ell_4<0.
\end{equation}
The last inequality is read off from the table, and the first two are part of the computation below. By \eqref{eq: sign conditions}, $\mc{L}^\circ$ is concave in $y$, so that for fixed $q$ and $h$ its minimum is attained at $y=0$ or at $y=\sgn y\cdot\min\{\sqrt{2h},|\chi|^{-1}\}$. For $y=0$ and for $y=\chi^{-1}$ the function $\mc{L}^\circ$ is concave in $h$. For $y=\sgn y\cdot\sqrt{2h}$ its derivative with respect to $h$ is
$$
\ell_1+\tfrac{3}{2}\,\sgn y\;\ell_2\sqrt{2h}+2(\ell_4+2\ell_3)h,
$$
which is a quadratic polynomial in $\sqrt h$ with a positive value at zero and a negative leading coefficient. Hence this derivative changes its sign at most once, from positive to negative, and the minimum over an interval of $h$ is attained at an endpoint. Let $[l,u]$ be the interval of $\sqrt{2h}$ in the row. It follows that the minimum of $\mc{L}^\circ$ over the set in the statement is attained on one of the following curves, on each of which $q$ ranges over the part of the interval of the row described by the stated condition.
\begin{enumerate}[label=\textup{(\alph*)}]
\item $h=\frac12v^2$ and $y=0$, for $v\in\{l,u\}$.
\item $h=\frac12v^2$ and $y=\sgn y\cdot v$, where $1+q\,\sgn y\geq v$, for $v\in\{l,u\}$.
\item $h=\frac12v^2$ and $y=\chi^{-1}$, where $1+q\,\sgn y\leq v$, for $v\in\{l,u\}$.
\item $h=\frac12\chi^{-2}$ and $y=\chi^{-1}$, where $l\leq1+q\,\sgn y\leq u$.
\end{enumerate}
On each curve $\chi^{-2}\mc{L}^\circ$ is a polynomial in $q$ of degree at most seven on an interval, possibly empty, and the same is true for $\chi^{-2}\ell_1$ and $-\chi^{-2}\ell_3$ on the whole interval of $q$. We compute their Bernstein coefficients of order seven by \eqref{eq: Bernstein}, in exact rational arithmetic. Table \ref{table: Bernstein} gives, for each row and each sign of $y$, lower bounds in units of $10^{-4}$ for the least Bernstein coefficient of $\chi^{-2}\ell_1$, of $-\chi^{-2}\ell_3$, and of $\chi^{-2}\mc{L}^\circ$ over all curves. In particular \eqref{eq: sign conditions} holds, and $\chi^{-2}\mc{L}^\circ\geq34\cdot10^{-4}$.

It remains to account for the rounding of the coefficients. The true coefficients differ from the entries of the table by less than one unit. Let $q_+$ be the upper endpoint of the interval of $q$, and let
$$
M:=1+q_+,\qquad S_j:=\sum_{i=0}^jq_+^i\qquad\text{and}\qquad H_0:=\frac12u^2.
$$
Since $|\chi|^{-1}\leq M$, $|y|\leq u$ and $h\leq H_0$, the triangle inequality bounds the difference between $\chi^{-2}\mc{L}$ and $\chi^{-2}\mc{L}^\circ$, in units of $10^{-4}$, by
$$
M^2S_4+H_0\Bigl(M^2S_3+M+1+u(M^2+M)S_2+u^2(M^2+M+1)+M^2H_0\Bigr)<26
$$
in every row. Since $\chi^{-2}\leq(\frac{18}{10})^2$, we conclude that $\mc{L}\geq(34-26)\cdot10^{-4}\cdot(\frac{10}{18})^2>2\cdot10^{-4}$.
\end{proof}

\begin{table}[ht]
\centering
\caption{Lower bounds, in units of $10^{-4}$, for the least Bernstein coefficients in the proof of Lemma \ref{lem: L positive}.}\label{table: Bernstein}
\footnotesize
\begin{tabular}{crrrrrr}
\toprule
&\multicolumn{3}{c}{$\sgn y=1$}&\multicolumn{3}{c}{$\sgn y=-1$}\\
row&$\chi^{-2}\ell_1$&$-\chi^{-2}\ell_3$&$\chi^{-2}\mc{L}^\circ$&$\chi^{-2}\ell_1$&$-\chi^{-2}\ell_3$&$\chi^{-2}\mc{L}^\circ$\\
\midrule
1 & $6123$ & $8136$ & $304$ & $3490$ & $5192$ & $100$\\
2 & $9594$ & $4935$ & $230$ & $5862$ & $3147$ & $79$\\
3 & $10091$ & $11198$ & $564$ & $934$ & $1909$ & $135$\\
4 & $13668$ & $7329$ & $702$ & $1857$ & $1254$ & $121$\\
5 & $16516$ & $15644$ & $1234$ & $54$ & $266$ & $34$\\
\bottomrule
\end{tabular}
\end{table}

\begin{proof}[Proof of Proposition \ref{prop: slice} \ref{item: slice inequality} for $\varrho\leq\frac{13}{8}$]
The numbers $y_i$ with $i\geq3$ satisfy $y_i\in[q-1,q+1]$ and $y_i^2\leq2h$ by \eqref{eq: spectrum notation}. Hence Lemmas \ref{lem: conditional} and \ref{lem: L positive} give $\Lambda_*\varrho-\mc{A}\geq2\cdot10^{-4}-10^{-9}$, which is larger than $10^{-5}\varrho$ because $\varrho\leq\frac{13}{8}$.
\end{proof}

This proves Proposition \ref{prop: slice} in both cases. Neither case requires the box coverings used in Sections \ref{sec: intermediate} and \ref{sec: large}. The proof requires the values of the $105$ coefficients in Table \ref{table: coefficients}, which are explicit integrals, with an error of less than $10^{-4}$, and the signs of the Bernstein coefficients of finitely many univariate polynomials with rational coefficients, which are summarized in Tables \ref{table: spread} and \ref{table: Bernstein}. The margin of Lemma \ref{lem: L positive} is not sharp. A numerical evaluation of $\mc{L}$ shows that its minimum over the five rectangles is about $1.2\cdot10^{-2}$.

We now complete the proof of Proposition \ref{prop: weighted}. Thanks to the strict inequality in Proposition \ref{prop: slice}, exponents slightly larger than $\frac{1}{1  +  \varepsilon}$ are also allowed. This is the source of the exponent improvement in Theorem \ref{thm: gaussian}.

\begin{proof}[Proof of Proposition \ref{prop: weighted} for $\sigma>\frac{1}{1+\varepsilon}$]
Let $\delta\in(0,\frac12]$ and assume that
$$
\frac{1}{1+\varepsilon}<\sigma\leq\frac{1  +  \delta\varepsilon}{1+\varepsilon}.
$$
Then $\frac35<\sigma<1$, and the argument leading to \eqref{eq: normalization A} and \eqref{eq: obstruction} still applies. Estimate \eqref{eq: epsilon j bound} is now replaced by
$$
\varepsilon_j\leq\frac{\varepsilon_*}{j-1-\sigma_\delta}\quad\text{for }j\geq3,\qquad\text{where }\sigma_\delta: = \frac{1+\delta\varepsilon_*}{1  +  \varepsilon_*},
$$
because $\varepsilon\,(j-1-\frac{1+\delta\varepsilon}{1+\varepsilon})^{-1}$ is increasing in $\varepsilon$. Define $\tilde\tau_{\mathrm e}$ and $\tilde\tau_{\mathrm o}$ by replacing $\vartheta_*$ with $\sigma_\delta$ in the two denominators of \eqref{eq: tau constants}, and let $\tilde\theta_{\mathrm e}$, $\tilde\theta_{\mathrm o}$, $\tilde\mu_1$, $\tilde\mu_2$, $\tilde\mu_3$, $\tilde\mu_5$, and $\tilde\Lambda$ be the corresponding quantities in \eqref{eq: tau constants}, \eqref{eq: mu constants}, and \eqref{eq: Lambda function}. The constants $\tau_0$, $\theta_0$, and $\mu_4$ stay the same. Both $\tilde\tau_{\mathrm e}$ and $\tilde\tau_{\mathrm o}$ are increasing in $\delta$, and at $\delta = \frac12$ they are smaller than $\frac14$ and $\frac12$, respectively. Moreover,
$$
\frac{(3-\sigma_\delta)^{2}}{(2-\sigma_\delta)^{2}}\geq\frac94>\frac{12  +  4\kappa_3}{6+3\kappa_3}.
$$
Hence $\tau_0<\tau_{\mathrm e}\leq\tilde\tau_{\mathrm e}<\tilde\tau_{\mathrm o}<\frac12$ and $\frac{25}{9}\kappa_3\varepsilon_*^{2}\leq\tau_{\mathrm o}\leq\tilde\tau_{\mathrm o}$. The denominators appearing in the definitions of the new constants are therefore bounded away from zero. These constants are Lipschitz continuous functions of $\delta\in[0,\frac12]$ and coincide with the original values at $\delta = 0$. Thus there exists an absolute constant $C_1$ such that
\begin{equation}\label{eq: perturbed constants}
\sum_{i\in\{1,2,3,5\}}\bigl|\tilde\mu_i-\mu_i\bigr|+\bigl|\tilde\theta_{\mathrm e}-\theta_{\mathrm e}\bigr|  +  \sup_{0\leq\vartheta\leq1}\bigl|\tilde\Lambda(\vartheta)-\Lambda(\vartheta)\bigr|\leq C_1\delta.
\end{equation}
The proof of Lemma \ref{lem: master} uses the upper bound on $\sigma$ only through \eqref{eq: epsilon j bound}, and the quantity $j(j-1+\kappa_3)(j-1-\sigma_\delta)^{-2}$ is still decreasing in $j$. Hence \eqref{eq: master} also holds for the present $\sigma$ with the new constants and the function $\tilde\Lambda$.

We use the same test functions as in the first part of the proof and set
$$
\sigma': = \frac{1}{1+\varepsilon}\qquad\text{and}\qquad\varepsilon_4': = \frac{\varepsilon}{3-\sigma'}.
$$
Since $(1-\sigma')/\varepsilon = \sigma'$, we have $0\leq\sigma'-\vartheta\leq\delta$ and $0\leq\varepsilon_4-\varepsilon_4'\leq\delta$. Fix $t$. Let $\widetilde{\mc{A}}$ denote the expression \eqref{eq: slice expression} defined with the new constants and $\varepsilon_4$, and let $\mc{A}'$ denote the expression defined with the original constants and $\varepsilon_4'$. By \eqref{eq: slice expression}, \eqref{eq: cost}, and \eqref{eq: test quantities},
$$
\begin{aligned}
\widetilde{\mc{A}}-\mc{A}' = {}&-\bigl(\tilde\mu_5\varepsilon_4-\mu_5\varepsilon_4'\bigr)\,\E [\psi k]  +  2(\tilde\mu_2-\mu_2)\,\E  \bigl[(k^{\mathrm{odd}})^{2}\bigr]+2(\tilde\mu_1-\mu_1)\,\E \bigl[(k-\bar\lambda)^{2}\bigr]\\
&+2(\tilde\mu_3-\mu_3)\,\bar\lambda^{2}  +  \frac{\tilde\theta_{\mathrm e}-\theta_{\mathrm e}}{\kappa_2(6+2\kappa_3)}\,\E  \psi^{2}.
\end{aligned}
$$
Since $\varepsilon_4<1$, we have $|\tilde\mu_5\varepsilon_4-\mu_5\varepsilon_4'|\leq(C_1+\mu_5)\delta$. By \ref{item: slice bounds} of Proposition \ref{prop: slice} and the inequalities $|k|\leq|A  +  B|$, $|\bar\lambda|\leq|A|$, and $\E \psi^{2}\leq24\,\E  |B|^{2}+18\,\E |W|^{2}$, each of the quantities $\E  |\psi k|$, $\E [(k^{\mathrm{odd}})^{2}]$, $\E  [(k-\bar\lambda)^{2}]$, $\bar\lambda^{2}$, and $\E \psi^{2}$ is bounded above by an absolute constant times $|A|^{2}$, uniformly in the field $\nu$. Combining this with \eqref{eq: perturbed constants}, we obtain $\widetilde{\mc{A}}\leq\mc{A}'+C_2\delta|A|^{2}$ for an absolute constant $C_2$.

The pair $(\varepsilon,\sigma')$ lies in the range treated in the first part of the proof. We can therefore apply \eqref{eq: slice affine} with $\varepsilon_4'$, as well as \eqref{eq: Lambda monotone} with $\vartheta$ and $\varepsilon_4$ replaced by $\sigma'$ and $\varepsilon_4'$, respectively. Thus $\mc{A}'\leq(\Lambda(\sigma')-10^{-5})|A|^{2}$. The function $\Lambda$ is convex, with $\Lambda'(0)>0$ and $\Lambda'(1)<\frac{173}{100}$. By \eqref{eq: perturbed constants}, it follows that $\Lambda(\sigma')\leq\Lambda(\vartheta)  +  \frac{173}{100}\delta\leq\tilde\Lambda(\vartheta)+C_3\delta$, where $C_3: = C_1+\frac{173}{100}$. Integrating in $t$ and using $\|A\| = 1$, we deduce from \eqref{eq: master} for the new constants that
$$
\tilde\Lambda(\vartheta)\leq\tilde\Lambda(\vartheta)-10^{-5}  +  (C_2+C_3)\delta+o(1).
$$
If $(C_2  +  C_3)\delta<10^{-5}$, this is a contradiction when the index is sufficiently large. We choose $c_1\in(0,\frac12]$ so that this condition holds for $\delta = c_1$. Since $C_1$, $C_2$, and $C_3$ do not depend on $n$, $\varepsilon$, or $\sigma$, this is an absolute constant.
\end{proof}

It remains to deduce Theorem \ref{thm: gaussian} from Proposition \ref{prop: weighted}. The idea is to apply \eqref{eq: weighted} to an entire solution cut off at a very small radius and a very large radius. Two preliminary steps are needed. First, we replace the solution by a blowdown with growth precisely like $|x|^{1+\sigma}$ for an appropriate $\sigma$. Second, we extend \eqref{eq: weighted} to functions with square-integrable second derivatives. The next lemma provides the second derivatives of a solution.

\begin{lemma}\label{lem: W22}
Let $0<\varepsilon<1$ and let $w$ be a $p$-harmonic function in $\mathbb{R}^{n}$ for $p = 2+\varepsilon$. Then $w\in W^{2,2}_{\loc}(\mathbb{R} ^{n})$, $\Delta_p^{N}w = 0$ almost everywhere, and
\begin{equation}\label{eq: Caccioppoli}
\int_{\mathbb{R}^{n}}\phi^{2}|D^{2}w|^{2}\,dx\leq C\int_{\mathbb{R} ^{n}}|D\phi|^{2}|Dw|^{2}\,dx
\end{equation}
holds for every $\phi\in C_c^\infty(\mathbb{R}^{n})$, with a constant $C$ depending only on $\varepsilon$.
\end{lemma}
\begin{proof}
By Lemma \ref{lem: smoothness}, $w$ is smooth on the open set $\{Dw\neq0\}$, where $\Delta w = -\varepsilon D^{2}w[\nu]$ with $\nu = \frac{Dw}{|Dw|}$. There the vector field $K: = D^{2}w\,Dw-\Delta w\,Dw$ satisfies
$$
\begin{aligned}
\div K& = |D^{2}w|^{2}-(\Delta w)^{2}\geq(1-\varepsilon^{2})|D^{2}w|^{2},\\
K\cdot D|Dw|& = |Dw|\bigl(|D^{2}w\,\nu|^{2}  +  \varepsilon(D^{2}w[\nu])^{2}\bigr)\geq0.
\end{aligned}
$$
Let $\Theta$ be a smooth nondecreasing function on $\mathbb{R} $ such that $\Theta = 0$ on $(-\infty,1]$ and $\Theta = 1$ on $[2,\infty)$. For $m\in\mathbb{N}$, set $\Theta_m: = \Theta(m|Dw|)$. We multiply the first inequality by $\phi^{2}\Theta_m$ and integrate by parts; this function is Lipschitz continuous and compactly supported in $\{Dw\neq0\}$. By the second inequality, the term involving the derivative of $\Theta$ has the right sign, and $|K|\leq(1+\varepsilon)|Dw||D^{2}w|$. Hence
$$
(1-\varepsilon^{2})\int_{\mathbb{R}^{n}}\phi^{2}\Theta_m|D^{2}w|^{2}\,dx\leq2(1+\varepsilon)\int_{\mathbb{R} ^{n}}|\phi|\,\Theta_m|D\phi||Dw||D^{2}w|\,dx,
$$
and by Young's inequality and monotone convergence we obtain \eqref{eq: Caccioppoli} with the integral on the left-hand side restricted to $\{Dw\neq0\}$. The fields $\Theta_mDw$ are Lipschitz continuous and converge to $Dw$ locally uniformly. Their derivatives are bounded in absolute value by $(1  +  2\sup\Theta')|D^{2}w|$ on $\{Dw\neq0\}$ and vanish elsewhere, and they converge pointwise to $D^{2}w$ on $\{Dw\neq0\}$ and to zero on $\{Dw = 0\}$. By the dominated convergence theorem they converge in $L^{2}_{\loc}$. Hence $Dw\in W^{1,2}_{\loc}$, and the weak derivative of $Dw$ is $D^{2}w$ on $\{Dw\neq0\}$ and vanishes almost everywhere on $\{Dw = 0\}$. With the convention made after \eqref{eq: normalized operator} this proves the lemma.
\end{proof}

\begin{proof}[Proof of Theorem \ref{thm: gaussian}]
Let $c_1$ be the constant from Proposition \ref{prop: weighted}. By the remark after Definition \ref{def: Liouville property}, it suffices to consider $n\geq3$. Let $0<\varepsilon\leq\varepsilon_*$, $p = 2+\varepsilon$, and $\gamma = \frac{1+c_1\varepsilon}{1  +  \varepsilon}$. Suppose that there exists an entire $p$-harmonic function $u$ in $\mathbb{R}^{n}$ that is not affine and satisfies \eqref{eq: Holder} for some $\beta\in(0,\gamma]$.

We first construct a blowdown with pure power growth. Since $u$ is not affine, $Du$ is not constant. After a translation, we may assume that $Du(0)\neq0$, and we fix points $x_1$ and $x_2$ such that $Du(x_1)\neq Du(x_2)$. Setting $M(r): = \sup_{B_r}|Du|$ for $r>0$, we have $0<M(r)\leq|Du(0)|+r^\beta$. For each radius $r$ larger than $|x_1|$ and $|x_2|$, applying Lemma \ref{lem: classical estimate} with zero right hand side on the ball $B_{2r}$ and using the bound $\osc_{B_{2r}}u\leq4rM(2r)$, we obtain
$$
|Du(x_1)-Du(x_2)|\leq Cr^{-\eta}M(2r)|x_1-x_2|^\eta,
$$
and hence $M(2r)\geq c\,r^\eta$ for $r$ sufficiently large, where $c>0$ does not depend on $r$. Therefore
$$
\sigma: = \limsup_{t\to\infty}\frac{\log M(e^{t})}{t}\in[\eta,\beta].
$$
We apply Lemma \ref{lem: scales} to the continuous function $t\mapsto\log M(e^{t})$ on $[0,\infty)$. Here $\mu = \sigma$, and we obtain a sequence $R_j = e^{t_j}\to\infty$ such that
$$
M(R_jr)\leq M(R_j)\,r^\sigma\max\bigl\{r^{\frac1j},r^{-\frac1j}\bigr\}
$$
holds for each fixed $r>0$ and all sufficiently large $j$. The functions
$$
w_j(x): = \frac{u(R_jx)-u(0)}{R_jM(R_j)}
$$
are entire $p$-harmonic functions satisfying
$$
\sup_{B_r}|Dw_j| = \frac{M(R_jr)}{M(R_j)}\quad\text{for every }r>0,
$$
and this supremum equals one for $r = 1$. By Lemma \ref{lem: classical estimate} a subsequence converges in $C^{1}_{\loc}(\mathbb{R} ^{n})$ to an entire $p$-harmonic function $w$ with
\begin{equation}\label{eq: profile}
w(0) = 0,\qquad\sup_{B_1}|Dw| = 1\qquad\text{and}\qquad|Dw(x)|\leq|x|^\sigma\quad\text{for all }x\in\mathbb{R}^{n}.
\end{equation}
Since $0<\sigma\leq\gamma$, the exponent $\sigma$ satisfies \eqref{eq: sigma range}.

Next, we extend \eqref{eq: weighted} to every function $v\in W^{2,2}(\mathbb{R} ^{n})$ compactly supported in $\mathbb{R}^{n}\setminus\{0\}$. Let $v_m$ be a sequence of regularized functions for $v$. They converge to $v$ in $W^{2,2}$ and their supports lie in a fixed compact subset of $\mathbb{R} ^{n}\setminus\{0\}$. Moreover, along a subsequence, $Dv_m\to Dv$ and $D^{2}v_m\to D^{2}v$ almost everywhere. On $\{Dv\neq0\}$ the direction of $Dv_m$ converges to that of $Dv$, while on $\{Dv = 0\}$ we have $D^{2}v = 0$ almost everywhere. Hence $\Delta_p^{N}v_m\to\Delta_p^{N}v$ almost everywhere. Since $|\Delta_p^{N}v_m|\leq(\sqrt n+\varepsilon)|D^{2}v_m|$ and $D^{2}v_m\to D^{2}v$ in $L^{2}$, the generalized dominated convergence theorem implies that $\Delta_p^{N}v_m\to\Delta_p^{N}v$ in $L^{2}$, and \eqref{eq: weighted} is preserved in the limit.

We now use logarithmic polar coordinates $x = e^{t}\omega$ with $t\in\mathbb{R}$ and $\omega\in\mathbb{S}^{n-1}$. For a function $v$ on $\mathbb{R} ^{n}\setminus\{0\}$, set
$$
\begin{aligned}
&v^{(0)}: = e^{-(1  +  \sigma)t}v,\qquad v^{(1)}: = e^{-\sigma t}Dv,\qquad v^{(2)}: = e^{(1-\sigma)t}D^{2}v\\
&\text{and}\qquad f_v(t): = \int_{\Sp ^{n-1}}\bigl(|v^{(0)}|^{2}+|v^{(1)}|^{2}+|v^{(2)}|^{2}\bigr)\,d\omega,
\end{aligned}
$$
where the function and its derivatives are all evaluated at $e^{t}\omega$. Then
$$
\int_{\mathbb{R}^{n}}|x|^{2-2\sigma-n}|D^{2}v|^{2}\,dx = \int_{\mathbb{R} }\int_{\mathbb{S}^{n-1}}|v^{(2)}|^{2}\,d\omega\,dt,
$$
and $(\partial_t  +  \sigma)v^{(1)} = v^{(2)}\omega$ and $(\partial_t+1+\sigma)v^{(0)} = v^{(1)}\cdot\omega$. If $v\in W^{2,2}(\mathbb{R}^{n})$ is compactly supported in $\mathbb{R} ^{n}\setminus\{0\}$, we square both sides of the two identities and integrate; the cross terms vanish, and we obtain
\begin{equation}\label{eq: lower order}
\begin{aligned}
\sigma^{2}\int_{\mathbb{R}}\int_{\Sp ^{n-1}}|v^{(1)}|^{2}\,d\omega\,dt&\leq\int_{\mathbb{R} }\int_{\mathbb{S}^{n-1}}|v^{(2)}|^{2}\,d\omega\,dt,\\
(1  +  \sigma)^{2}\int_{\mathbb{R}}\int_{\Sp ^{n-1}}|v^{(0)}|^{2}\,d\omega\,dt&\leq\int_{\mathbb{R} }\int_{\mathbb{S}^{n-1}}|v^{(1)}|^{2}\,d\omega\,dt.
\end{aligned}
\end{equation}
For the function $w$ the bounds \eqref{eq: profile} give $|w^{(1)}|\leq1$ and $|w^{(0)}|\leq1$. For the second derivatives we use \eqref{eq: Caccioppoli} with a cutoff function which equals one on $B_{e^{s+1}}$, vanishes outside $B_{e^{s+2}}$ and has a gradient bounded by $e^{-s}$, and we obtain, for every $s\in\mathbb{R}$,
$$
\begin{aligned}
\int_s^{s  +  1}\int_{\Sp ^{n-1}}|w^{(2)}|^{2}\,d\omega\,dt&\leq Ce^{(2-n-2\sigma)s}\int_{B_{e^{s+1}}}|D^{2}w|^{2}\,dx\\
&\leq Ce^{-(n+2\sigma)s}\int_{B_{e^{s  +  2}}}|Dw|^{2}\,dx\leq C.
\end{aligned}
$$
Hence
\begin{equation}\label{eq: unit intervals}
\int_s^{s+1}f_w(t)\,dt\leq C_0\quad\text{for every }s\in\mathbb{R} ,
\end{equation}
where the constant $C_0$ does not depend on $s$.

Let $S\geq1$, and let $\phi_S$ be a smooth function on $\mathbb{R}$ which equals one on $[-S,S]$, vanishes outside $(-S-1,S+1)$, and whose first two derivatives are bounded independently of $S$. By Lemma \ref{lem: W22} the function $v(x): = \phi_S(\log|x|)\,w(x)$ belongs to $W^{2,2}(\mathbb{R} ^{n})$ and has compact support in $\mathbb{R}^{n}\setminus\{0\}$. We apply \eqref{eq: weighted} to $v$. By Lemma \ref{lem: W22} we have $\Delta_p^{N}v = 0$ almost everywhere where $\phi_S(\log|x|) = 1$, and elsewhere $|\Delta_p^{N}v|\leq(\sqrt n  +  \varepsilon)|D^{2}v|$, where $e^{(1-\sigma)t}|D^{2}v|$ is bounded by a constant times $|w^{(0)}|+|w^{(1)}|+|w^{(2)}|$. Together with \eqref{eq: lower order} for $v$ this yields
$$
\int_{-S}^{S}f_w(t)\,dt\leq\int_{\mathbb{R} }f_v(t)\,dt\leq C\int_{\{S<|t|<S  +  1\}}f_w(t)\,dt
$$
where the constant $C$ depends on $n$, $\varepsilon$, and $\sigma$, but not on $S$. By \eqref{eq: unit intervals}, the right hand side is at most $2CC_0$. Thus $f_w$ is integrable on $\mathbb{R}$, and letting $S\to\infty$ the right hand side tends to zero, so $f_w = 0$. Hence $Dw = 0$ in $\mathbb{R} ^{n}$, contradicting \eqref{eq: profile}.
\end{proof}

\section{\bf The two-point maximum principle}\label{sec: two-point}
For exponents $p\geq\frac{113}{50}$, we rule out the entire solutions of Proposition \ref{prop: reduction} via a maximum principle for a function of two points. This section establishes the two general facts on which Sections \ref{sec: intermediate} and \ref{sec: large} rely, namely the existence of a maximizing pair and the second order condition at such a pair. Throughout Sections \ref{sec: two-point}--\ref{sec: large} we set
$$
a: = p-1,
$$
so that $A_\nu = I+(a-1)\nu\otimes\nu$. For $\beta\in(0,1)$ we denote by $\mc{C}_\beta$ the class of all entire $p$-harmonic functions $u$ in $\mathbb{R}^{n}$ satisfying $[Du]_{C^{0,\beta}(\mathbb{R} ^{n})}\leq1$. This class is invariant under translations and under the dilations
\begin{equation}\label{eq: dilation}
u\longmapsto\frac{u(x_0+r\,\cdot\,)-u(x_0)}{r^{1  +  \beta}},\quad x_0\in\mathbb{R}^{n},\ r>0.
\end{equation}

Let $u\in\mc{C}_\beta$ and let $x_0,x_1\in\mathbb{R} ^{n}$ be distinct points. We always write
\begin{equation}\label{eq: pair notation}
P_i: = Du(x_i),\qquad y: = x_1-x_0,\qquad\theta: = \frac{y}{|y|}\qquad\text{and}\qquad\epsilon_i: = (-1)^{i}
\end{equation}
for $i\in\{0,1\}$. When $P_0\neq0$ and $P_1\neq0$, we also write
\begin{equation}\label{eq: direction notation}
v_i: = \frac{P_i}{|P_i|},\qquad\Pi_i: = \Pi_{v_i},\qquad s: = \tfrac12|v_1-v_0|\qquad\text{and}\qquad h: = \tfrac12|v_1+v_0|,
\end{equation}
so that $s^{2}+h^{2} = 1$. The quantity $\sqrt{|P_0||P_1|}\,s$ measures the difference in direction of the two gradients, since
$$
4|P_0||P_1|s^{2} = |P_0-P_1|^{2}-\bigl(|P_0|-|P_1|\bigr)^{2}.
$$
The functions we maximize are products of $\sqrt{|P_0||P_1|}$, a power of $s$, the factor $|y|^{-\beta}$ given by \eqref{eq: Holder}, and a positive weight depending on the three directions $v_0$, $v_1$ and $\theta$. We choose this weight so that the second order condition cannot hold at a maximum. The following lemma establishes the existence of a maximum.

\begin{lemma}\label{lem: maximizing pair}
Let $n\geq2$, $p>2$, and $\beta\in(0,1)$. Let $\kappa>\beta$ and let $\mc{B}$ be a positive bounded function on $\mathbb{S}^{n-1}\times\Sp ^{n-1}\times\mathbb{S}^{n-1}$ that is continuous on the set of all triples $(v_0,v_1,\theta)$ with $v_0\neq v_1$. For $u\in\mc{C}_\beta$ and distinct points $x_0,x_1\in\mathbb{R}^{n}$, using the notation \eqref{eq: pair notation} and \eqref{eq: direction notation}, we set
\begin{equation}\label{eq: objective}
\mc{F}_u(x_0,x_1): = \frac{\sqrt{|P_0||P_1|}\;s^\kappa\,\mc{B}(v_0,v_1,\theta)}{|y|^\beta}
\end{equation}
if $P_0\neq0$ and $P_1\neq0$, and $\mc{F}_u(x_0,x_1): = 0$ otherwise. If $\mc{C}_\beta$ contains a function that is not affine, then there exist $u\in\mc{C}_\beta$ and $x_1\in\mathbb{R} ^{n}$ with $|x_1| = 1$ such that
$$
\mc{F}_u(0,x_1) = \sup\bigl\{\mc{F}_w(z_0,z_1) \;:\; w\in\mc{C}_\beta,\ z_0,z_1\in\mathbb{R}^{n},\ z_0\neq z_1\bigr\}\in(0,\infty).
$$
In particular, $Du(0)\neq0$, $Du(x_1)\neq0$, and $s>0$ at this pair.
\end{lemma}
\begin{proof}
We denote the supremum by $m_0$ and first prove that it is positive. Let $w\in\mc{C}_\beta$ be non-affine and suppose that $\mc{F}_w$ vanishes identically. Then $s = 0$ for every pair of non-critical points, so $Dw = |Dw|\nu$ in $\mathbb{R} ^{n}$ for a fixed unit vector $\nu$. Thus $w(x) = g(x\cdot\nu)$ for a function $g$ of one variable, the equation reduces to $(|g'|^{p-2}g')' = 0$, and $w$ is affine, a contradiction.

The dilations \eqref{eq: dilation} multiply gradients by $r^{-\beta}$ and distances by $r^{-1}$, without changing directions. Therefore they preserve $\mc{F}$, and $m_0$ is the supremum of $\mc{F}_w(0,z_1)$ over all $w\in\mc{C}_\beta$ and all $z_1$ with $|z_1| = 1$. Let $w$ and $z_1$ be of this form and set $K: = |Dw(0)|$. Since $|Dw(z_1)|\leq K  +  1$, we obtain
\begin{equation}\label{eq: F bound small}
\mc{F}_w(0,z_1)\leq(K+1)\sup\mc{B}.
\end{equation}
For large $K$ we need a sharper bound. Let $K\geq2^{1+\beta}$ and $R: = \bigl(\frac K2\bigr)^{\frac1\beta}\geq2$. By \eqref{eq: Holder}, $\frac{K}{2}\leq|Dw|\leq\frac{3K}{2}$ in $B_R$, and the function $x\mapsto\frac{w(Rx)-w(0)}{RK}$ satisfies the hypotheses of the final statement of Lemma \ref{lem: smoothness}. Hence $|D^{2}w|\leq\frac{CK}{R}$ in $B_{R/2}$, and therefore
$$
s\leq\frac{|Dw(z_1)-Dw(0)|}{|Dw(0)|}\leq\frac CR.
$$
This yields
\begin{equation}\label{eq: F bound large}
\mc{F}_w(0,z_1)\leq\frac{3K}{2}\Bigl(\frac CR\Bigr)^\kappa\sup\mc{B}\leq CK^{1-\frac\kappa\beta},
\end{equation}
which tends to zero as $K\to\infty$ since $\kappa>\beta$. Here $C$ depends only on $n$, $p$, $\beta$, $\kappa$ and $\sup\mc{B}$. By \eqref{eq: F bound small} and \eqref{eq: F bound large}, $m_0$ is finite, and there exists a constant $K_1$ such that $|Dw(0)|\leq K_1$ whenever $\mc{F}_w(0,z_1)\geq\frac{m_0}{2}$.

Now let $w_j\in\mc{C}_\beta$ and $z_j$ with $|z_j| = 1$ be such that $w_j(0) = 0$ and $\mc{F}_{w_j}(0,z_j)\to m_0$. Then $|Dw_j(0)|\leq K_1$ for large $j$, and by \eqref{eq: Holder} the sequence $w_j$ is bounded in $C^{1,\beta}$ on every ball. Passing to a subsequence, $w_j\to u$ in $C^{1}_{\loc}(\mathbb{R}^{n})$ and $z_j\to x_1$. The limit $u$ is an entire $p$-harmonic function satisfying \eqref{eq: Holder}. The right-hand side of \eqref{eq: objective}, extended by zero, is a continuous function of $(P_0,P_1,\theta)\in\mathbb{R} ^{n}\times\mathbb{R}^{n}\times\Sp ^{n-1}$ for fixed $|y|$, since $s^\kappa\mc{B}$ is bounded, continuous where $s>0$, and tends to zero as $s\to0$. Thus $\mc{F}_u(0,x_1) = m_0$.
\end{proof}

At a maximizing pair both gradients are nonzero, so $u$ is smooth near the two points by Lemma \ref{lem: smoothness}, and the maximized function is twice differentiable. We state the resulting conditions for a general function of the two gradients and the displacement. The second order condition is tested on pairs of directions $(\xi_0,\xi_1)\in\mathbb{R} ^{n}\times\mathbb{R}^{n}$ and then averaged. For the average we use a centered random vector $(\xi_0,\xi_1)$ whose two components have the covariance matrices of the equation at the two points, namely
\begin{equation}\label{eq: marginals}
\E  \,\xi_i\otimes\xi_i = A_{v_i} = I  +  (a-1)v_i\otimes v_i\quad\text{for }i\in\{0,1\}.
\end{equation}
With these marginals, the third derivatives of $u$ can be removed using the differentiated equation. The mixed covariance $\E \,\xi_0\otimes\xi_1$ is not determined by \eqref{eq: marginals}. It may be any matrix for which the joint covariance matrix is positive semi-definite, and its choice, depending on the geometry of the maximizing pair, is the main degree of freedom in Sections \ref{sec: intermediate} and \ref{sec: large}. Only second moments enter, since all averaged expressions are quadratic forms. Equivalently, for a symmetric matrix $M$ of order $2n$ and a positive semi-definite matrix $\Sigma$, we have $\E  \,M[(\xi_0,\xi_1)] = M:\Sigma$ whenever $(\xi_0,\xi_1)$ is centered with covariance matrix $\Sigma$. The next lemma gives the first and second order conditions at a maximum.

\begin{lemma}\label{lem: second order}
Let $u$ be a $p$-harmonic function in an open set $\Omega\subset\mathbb{R} ^{n}$, and let $x_0,x_1\in\Omega$ be distinct points with $P_0\neq0$ and $P_1\neq0$. Let $\Phi = \Phi(Q_0,Q_1,Q_2)$ be of class $C^{2}$ in a neighborhood of $(P_0,P_1,y)$ in $\mathbb{R}^{n}\times\mathbb{R} ^{n}\times\mathbb{R}^{n}$, and suppose that the function
$$
(z_0,z_1)\longmapsto\Phi\bigl(Du(z_0),Du(z_1),z_1-z_0\bigr)
$$
attains a local maximum at $(x_0,x_1)$. Set
$$
\begin{aligned}
&T_i: = \frac{D^{2}u(x_i)}{|P_i|},\qquad q_i: = |P_i|\,D_{Q_i}\Phi(P_0,P_1,y)\qquad\text{and}\\
&\mathbf{H}[(b_0,b_1,b_2)]: = \frac{d^{2}}{dt^{2}}\Big|_{t = 0}\Phi\bigl(P_0+t|P_0|b_0,P_1+t|P_1|b_1,y  +  tb_2\bigr)
\end{aligned}
$$
for $i\in\{0,1\}$ and $b_0,b_1,b_2\in\mathbb{R} ^{n}$. Then the following statements hold.
\begin{enumerate}[label=\textup{(\roman*)}]
\item\label{item: first order} We have
\begin{equation}\label{eq: first order}
T_iq_i = \epsilon_i\,D_{Q_2}\Phi(P_0,P_1,y)\quad\text{for }i\in\{0,1\}.
\end{equation}
\item\label{item: second order} For every centered random vector $(\xi_0,\xi_1)$ in $\mathbb{R}^{n}\times\mathbb{R} ^{n}$ satisfying \eqref{eq: marginals},
\begin{equation}\label{eq: second order}
\E \,\mathbf{H}\bigl[(T_0\xi_0,T_1\xi_1,\xi_1-\xi_0)\bigr]-2(a-1)\sum_{i = 0}^{1}(\Pi_iT_iq_i)\cdot(T_iv_i)\leq0.
\end{equation}
\end{enumerate}
\end{lemma}
\begin{proof}
By Lemma \ref{lem: smoothness}, $u$ is smooth near $x_0$ and $x_1$. Let $\xi_0,\xi_1\in\mathbb{R}^{n}$ and consider $t\mapsto\Phi(Du(x_0+t\xi_0),Du(x_1+t\xi_1),y  +  t(\xi_1-\xi_0))$, which has a local maximum at $t = 0$. Since
$$
Du(x_i+t\xi_i) = P_i+t|P_i|T_i\xi_i  +  \frac{t^{2}}{2}D^{3}u(x_i)[\xi_i,\xi_i,\,\cdot\,]+O(t^{3}),
$$
the vanishing of its first derivative for all $\xi_0$ and $\xi_1$ yields \eqref{eq: first order}, and the sign of its second derivative gives
\begin{equation}\label{eq: second derivative}
\mathbf{H}\bigl[(T_0\xi_0,T_1\xi_1,\xi_1-\xi_0)\bigr]+\sum_{i = 0}^{1}\frac{1}{|P_i|}D^{3}u(x_i)[\xi_i,\xi_i,q_i]\leq0.
\end{equation}
We take the expectation. By \eqref{eq: marginals}, the expectation of the $i$-th term in the sum is $|P_i|^{-1}A_{v_i}:D_{q_i}D^{2}u(x_i)$, where $D_{q_i}$ denotes the derivative in the direction $q_i$. To compute this, we differentiate \eqref{eq: nondivergence form}, which holds near $x_i$ with $\nu = \frac{Du}{|Du|}$. Since $D_q\nu = |Du|^{-1}\Pi_\nu D^{2}u\,q$, we obtain
$$
A_\nu:D_qD^{2}u = -(a-1)\,D_q(\nu\otimes\nu):D^{2}u = -\frac{2(a-1)}{|Du|}\bigl(\Pi_\nu D^{2}u\,q\bigr)\cdot\bigl(D^{2}u\,\nu\bigr).
$$
At $x_i$ with $q = q_i$ this reads $|P_i|^{-1}A_{v_i}:D_{q_i}D^{2}u(x_i) = -2(a-1)(\Pi_iT_iq_i)\cdot(T_iv_i)$, and \eqref{eq: second order} follows from \eqref{eq: second derivative}.
\end{proof}

The second term in \eqref{eq: second order} arises from the dependence of the coefficients of the equation on the gradient. We refer to it as the drift. By \eqref{eq: first order} it equals $-2(a-1)\sum_i\epsilon_i(\Pi_iD_{Q_2}\Phi)\cdot(T_iv_i)$, so it is linear in the Hessians, whereas the first term is quadratic in them. For large $p$ the drift is the main difficulty, and the weight in Section \ref{sec: large} is constructed so that it cancels.

In the applications of Lemma \ref{lem: second order}, $\Phi$ is the logarithm of \eqref{eq: objective}, the Hessians $T_0$ and $T_1$ are unknown symmetric matrices restricted only by \eqref{eq: first order}, and we must show that the left-hand side of \eqref{eq: second order} is positive for all such matrices. Because this expression is a quadratic polynomial in the entries of $T_0$ and $T_1$, its positivity is a matrix inequality. The dimension enters only in a mild way. The three vectors $v_0$, $v_1$, and $\theta$ span a subspace of dimension at most three, and all first derivatives of $\Phi$ lie in this subspace. In its orthogonal complement we always let the two components $\xi_0$ and $\xi_1$ coincide. Then the entries of $T_i$ split into three parts according to the number of indices in the complement, and the complement gives sums of identical terms, one for each of its dimensions. In this way positivity reduces to matrix inequalities of fixed size, depending on the geometry of the pair through three or four real parameters, and these inequalities are verified with computer aid.

\section{\bf Intermediate exponents}\label{sec: intermediate}
In this section we establish the Liouville property for $\frac{113}{50}\leq p\leq14$, namely for $a = p-1\in[\frac{63}{50},13]$. We use the notation of Section \ref{sec: two-point}.

\begin{theorem}\label{thm: intermediate}
There exists an absolute constant $c_2\in(0,\frac14)$ such that, for every $n\geq2$ and every $p\in[\frac{113}{50},14]$, the Liouville property $\mathrm{(L}_\gamma\mathrm{)}$ holds in $\mathbb{R} ^{n}$ for the exponent $p$ with $\gamma = \frac{1  +  c_2}{p-1}$.
\end{theorem}

The interval $[\frac{63}{50},13]$ is covered by $23$ closed intervals listed in Table \ref{table: intervals} in Appendix \ref{app: verification}, and the weight in \eqref{eq: objective} is chosen separately on each interval. We fix one such interval and denote it by $[a_-,a_+]$. Let $a\in[a_-,a_+]$, let $0<\beta<1$, and let $u\in\mc{C}_\beta$. We set
$$
\tau: = a_-\beta.
$$
For a pair of distinct points with non-vanishing gradients we use, in addition to \eqref{eq: pair notation} and \eqref{eq: direction notation}, the quantities
$$
\begin{aligned}
&m: = \tfrac12(v_1-v_0)\cdot\theta,\qquad z: = \tfrac12(v_1  +  v_0)\cdot\theta,\\
&X: = s^{2},\qquad Y: = m^{2}\qquad\text{and}\qquad Z: = z^{2}.
\end{aligned}
$$
The weight is the exponential of
$$
\psi: = \psi_0(X)+\tau\,\psi_1(X,Y,Z),
$$
where $\psi_0$ and $\psi_1$ are polynomials with rational coefficients depending only on the interval $[a_-,a_+]$. They have degree at most six, and every monomial $X^{i}Y^{j}Z^{k}$ appearing in them satisfies $i  +  j\geq1$. We maximize
\begin{equation}\label{eq: objective intermediate}
\mc{F}_u(x_0,x_1): = \frac{\sqrt{|P_0||P_1|}\;s\,\exp(\psi)}{|y|^\beta},
\end{equation}
which has the form \eqref{eq: objective} with $\kappa = 1$. The polynomial $\psi_1$ is multiplied by $\tau$ because the displacement enters \eqref{eq: objective intermediate} through the factor $|y|^{-\beta}$, whose derivatives are of order $\beta$, so the dependence of the weight on $\theta$ must be of the same order. The number $\tau$ is defined using the left endpoint $a_-$ rather than $a$. Thus the weight does not depend on $a$, which allows us to interpolate between the endpoints of the interval.

Suppose that $\mc{C}_\beta$ contains a non-affine function for some $\beta<1$. By the remark after Definition \ref{def: Liouville property} we may assume $n\geq3$. By Lemma \ref{lem: maximizing pair}, there exist $u\in\mc{C}_\beta$ and a pair $(x_0,x_1)$ with $|y| = 1$ at which $\mc{F}_u$ attains its positive supremum over the class. Replacing $u$ by $-u$ changes the signs of $m$ and $z$, while exchanging the two points changes only the sign of $z$. Both operations preserve the class and the supremum. Thus we may assume $m\geq0$ and $z\geq0$. After an orthogonal change of coordinates we then have
\begin{equation}\label{eq: frame}
v_0 = (-s,h,0,\dots,0),\qquad v_1 = (s,h,0,\dots,0)\qquad\text{and}\qquad\theta = (c,r,k,0,\dots,0)
\end{equation}
with $0<s\leq1$, $h = \sqrt{1-s^{2}}$ and
\begin{equation}\label{eq: crk}
c,r,k\geq0,\qquad c^{2}+r^{2}+k^{2} = 1.
\end{equation}
Here $e_1$ is the direction of $v_1-v_0$, so $c = \frac ms\geq0$. When $h>0$, $e_2$ is the direction of $v_1  +  v_0$ and $r = \frac zh\geq0$; when $h = 0$, we choose $e_2$ so that $r\geq0$. The sign of $e_3$ is chosen so that $k\geq0$. In all cases $m = sc$ and $z = hr$. We denote by $V$ the span of $e_1$, $e_2$ and $e_3$, and by $V^\perp$ its orthogonal complement.

We now apply Lemma \ref{lem: second order} to the logarithm of \eqref{eq: objective intermediate},
$$
\Phi = F_0+\psi-\beta\log|Q_2|\quad\text{with}\quad F_0: = \tfrac12\log\Bigl(\tfrac12\bigl(|Q_0||Q_1|-Q_0\cdot Q_1\bigr)\Bigr),
$$
where $\psi$ is evaluated at the directions of $Q_0$, $Q_1$ and $Q_2$. Recall that the quadratic form $\mathbf{H}$ of that lemma acts on triples $(b_0,b_1,b_2)$, where $b_0$ and $b_1$ are variations of the two gradients normalized by their lengths, and $b_2$ is a variation of the displacement. For $i,j\in\{0,1,2\}$ we denote by $H_i\in\mathbb{R}^{n}$ and by the $n\times n$ matrices $H_{ij}$ the first and second derivatives of $\psi$ with respect to these variations, so that the second derivative of $\psi$ along these variations is $\sum_{i,j}H_{ij}[b_i,b_j]$, and we denote by $H^{1}_i$ and $H^{1}_{ij}$ the corresponding derivatives of $\psi_1$. Since $\psi_0$ depends only on $X$, we have $H_2 = \tau H^{1}_2$, $H_{i2} = \tau H^{1}_{i2}$, and $H_{22} = \tau H_{22}^{1}$. Explicit formulas for these derivatives in terms of the partial derivatives of $\psi$ are given in Appendix \ref{app: verification}. Here we only need their symmetry properties. The function $\psi$ is invariant under orthogonal transformations fixing $V$ pointwise. Hence the vectors $H_i$ lie in $V$, the matrices $H_{ij}$ map $V$ into $V$ and $V^\perp$ into $V^\perp$, and on $V^\perp$ they are multiples of the identity.

A direct computation, using the expansion $|v+b| = 1  +  v\cdot b+\frac12|\Pi_vb|^{2}+O(|b|^{3})$ for a unit vector $v$, gives the derivatives of $F_0$. Its first derivative with respect to $b_i$ is $-\frac{\epsilon_i}{2s}e_1$, and
\begin{equation}\label{eq: squares}
4s^{2}D^{2}F_0[(b_0,b_1)] = |B_0b_0  +  B_1b_1|^{2}-2\sum_{i = 0}^{1}(b_i\cdot e_1)^{2},
\end{equation}
where $B_i:\mathbb{R} ^{n}\to\mathbb{R}^{n-1}$ is defined for $b = (b^{1},b^{2},b')$ with $b'\in\mathbb{R} ^{n-2}$ by
$$
B_ib: = \bigl(hb^{1}+\epsilon_isb^{2},\ \epsilon_ib'\bigr).
$$
The derivative of $\Phi$ with respect to the displacement is $-\beta\theta+\tau H^{1}_2$. We therefore define
\begin{equation}\label{eq: g and ell}
\ell: = \theta-a_-H^{1}_2\qquad\text{and}\qquad g_i: = e_1-2\epsilon_isH_i\quad\text{for }i\in\{0,1\},
\end{equation}
which are vectors in $V$. The vector $q_i$ of Lemma \ref{lem: second order} is $-\frac{\epsilon_i}{2s}g_i$, and \eqref{eq: first order} becomes
\begin{equation}\label{eq: critical}
T_ig_i = 2s\beta\,\ell\quad\text{for }i\in\{0,1\}.
\end{equation}
The second derivative of $-\beta\log|Q_2|$ at a unit vector $Q_2 = \theta$ is $\beta(2\theta\otimes\theta-I)$. Setting
$$
J: = 2\theta\otimes\theta-I  +  a_-H^{1}_{22}
$$
and $\Delta: = \xi_1-\xi_0$, we rewrite \eqref{eq: second order} as
\begin{equation}\label{eq: second order intermediate}
\begin{aligned}
0\geq{}&\E  \Bigl\{D^{2}F_0[(T_0\xi_0,T_1\xi_1)]+\sum_{i,j = 0}^{1}H_{ij}[T_i\xi_i,T_j\xi_j]+2\tau\sum_{i = 0}^{1}H^{1}_{i2}[T_i\xi_i,\Delta]  +  \beta J[\Delta]\Bigr\}\\
&+2(a-1)\beta\sum_{i = 0}^{1}\epsilon_i(\Pi_i\ell)\cdot(T_iv_i).
\end{aligned}
\end{equation}
The last term is the drift, rewritten using \eqref{eq: critical}. We shall show that, for a suitable choice of the random vector $(\xi_0,\xi_1)$, the right-hand side of \eqref{eq: second order intermediate} is positive for all symmetric matrices $T_0$ and $T_1$ satisfying \eqref{eq: critical}.

We choose the joint distribution as follows. The components of $\xi_0$ and $\xi_1$ in $V$ have the joint covariance matrix
\begin{equation}\label{eq: covariance}
\Sigma = \begin{pmatrix}A_{v_0}&C\\ C^\top&A_{v_1}\end{pmatrix}\geq0,
\end{equation}
where $A_{v_i}$ denotes the restriction of this matrix to $V$ and $C$ is a real $3\times3$ matrix to be chosen. The components of $\xi_0$ and $\xi_1$ in $V^\perp$ coincide, have the identity as covariance matrix, and are uncorrelated with the components in $V$. Since $v_0,v_1\in V$, this is consistent with \eqref{eq: marginals}. We write $\Sigma_{ij}$ for the blocks of $\Sigma$, and from now on $\xi_i$ and $\Delta$ denote the components in $V$.

According to the decomposition $\mathbb{R}^{n} = V\oplus V^\perp$, each matrix $T_i$ consists of a block acting on $V$, a block acting on $V^\perp$, and a mixed block. Since $g_i,\ell\in V$, condition \eqref{eq: critical} restricts the first block and the mixed block separately. The contributions of these three kinds of blocks to \eqref{eq: second order intermediate} do not interact. By the symmetry properties above, the quadratic form in \eqref{eq: second order intermediate} has no cross terms between components in $V$ and $V^\perp$, the drift involves only the blocks acting on $V$ because $\Pi_i\ell$ and $v_i$ lie in $V$, and the components of the random vectors in $V$ and $V^\perp$ are uncorrelated. We treat the three contributions in turn.

We start with the blocks acting on $V$, which we write as $2s\beta\,U_i$ for symmetric $3\times3$ matrices $U_i$. By \eqref{eq: critical},
\begin{equation}\label{eq: U constraint}
U_ig_i = \ell.
\end{equation}
We require that the first component of $g_i$ be positive. Then \eqref{eq: U constraint} determines the first row of $U_i$ in terms of the remaining entries, and the solutions form a three-dimensional affine space, parameterized by
\begin{equation}\label{eq: free variables}
\sigma_i: = \bigl(s(U_i)_{22},(U_i)_{23},(U_i)_{33}\bigr)\in\mathbb{R} ^{3}.
\end{equation}
The factor $s$ in the first entry is not essential here; it ensures that the formulas of Appendix \ref{app: verification} are regular as $s\to0$. We set
\begin{equation}\label{eq: L}
L: = a_-\,\E \,J[\Delta] = a_-\,J:\bigl(A_{v_0}+A_{v_1}-C-C^\top\bigr)
\end{equation}
and
\begin{equation}\label{eq: q polynomial}
\begin{aligned}
\mathbf{q}: = {}&\E  \Bigl\{\Bigl|\sum_{i = 0}^{1}B_iU_i\xi_i\Bigr|^{2}-2\sum_{i = 0}^{1}(e_1\cdot U_i\xi_i)^{2}\Bigr\}  +  4s^{2}\,\E \sum_{i,j = 0}^{1}H_{ij}[U_i\xi_i,U_j\xi_j]\\
&+4a_-s\,\E  \sum_{i = 0}^{1}H^{1}_{i2}[U_i\xi_i,\Delta]+4(a-1)s\sum_{i = 0}^{1}\epsilon_i(\Pi_i\ell)\cdot U_iv_i,
\end{aligned}
\end{equation}
where $J$, $B_i$, and $H_{ij}$ are restricted to $V$. Through \eqref{eq: U constraint}, $\mathbf{q}$ is a quadratic polynomial in $\sigma = (\sigma_0,\sigma_1)\in\mathbb{R}^{6}$, and we denote by $[\mathbf{q}]$ the symmetric $7\times7$ matrix such that
$$
\mathbf{q}(\sigma) = [\mathbf{q}]\bigl[(1,\sigma)\bigr]\quad\text{for }\sigma\in\mathbb{R} ^{6}.
$$
The next lemma collects the contribution of the blocks acting on $V$ to the second order condition.

\begin{lemma}\label{lem: plane}
The terms on the right-hand side of \eqref{eq: second order intermediate} involving only the blocks of $T_0$ and $T_1$ acting on $V$, including the drift and the term $\beta\,\E \,J[\Delta]$, sum to
\begin{equation}\label{eq: plane sum}
\beta^{2}\Bigl(\mathbf{q}(\sigma)  +  \frac{L}{\tau}\Bigr).
\end{equation}
We denote by $[\mathbf{q}+(2-\tau)L]$ the matrix of the polynomial $\mathbf{q}+(2-\tau)L$, obtained from $[\mathbf{q}]$ by adding $(2-\tau)L$ to its upper left entry. If $L>0$ and this matrix is positive definite, then the sum \eqref{eq: plane sum} is positive.
\end{lemma}
\begin{proof}
We substitute $T_i\xi_i = 2s\beta\,U_i\xi_i$. By \eqref{eq: squares}, the term with $D^{2}F_0$ yields $\beta^{2}$ times the first expectation in \eqref{eq: q polynomial}. The terms with $H_{ij}$ yield $4s^{2}\beta^{2}\sum_{i,j}H_{ij}[U_i\xi_i,U_j\xi_j]$, and the mixed terms with the displacement yield $4s\beta\tau\sum_iH_{i2}^{1}[U_i\xi_i,\Delta]$, where $\beta\tau = a_-\beta^{2}$. The drift equals $4(a-1)s\beta^{2}\sum_i\epsilon_i(\Pi_i\ell)\cdot U_iv_i$. Finally, $\beta\,\E  \,J[\Delta] = \frac{\beta L}{a_-} = \frac{\beta^{2}L}{\tau}$ by \eqref{eq: L}. This proves \eqref{eq: plane sum}. For the final statement, note that
$$
\frac1\tau-(2-\tau) = \frac{(1-\tau)^{2}}{\tau}\geq0,
$$
so $\mathbf{q}(\sigma)  +  \frac L\tau\geq\mathbf{q}(\sigma)+(2-\tau)L$ when $L>0$, and the right-hand side is the value of the positive definite quadratic form at the nonzero vector $(1,\sigma)$.
\end{proof}

The bound $\frac1\tau\geq2-\tau$ is used because the resulting condition is polynomial in $\tau$ and remains valid as $\tau\to0$. Equality holds at $\tau = 1$, which corresponds to the critical exponent $\beta = \frac{1}{a_-}$.

We now turn to the blocks acting on $V^\perp$ and the mixed blocks, which appear only when $n>3$. Let $\zeta$ be a unit vector in $V^\perp$. For $i,j\in\{0,1\}$, let $E_{ij}$ denote the coefficient of $(b_i\cdot\zeta)(b_j\cdot\zeta)$ in the second derivative of $F_0+\psi$. By \eqref{eq: squares} and the formulas in Appendix \ref{app: verification}, the matrix $E = (E_{ij})$ is independent of $\zeta$ and is given by
\begin{equation}\label{eq: E}
E = \frac{1}{4s^{2}}\begin{pmatrix}1&-1\\-1&1\end{pmatrix}  +  \begin{pmatrix}-t_{01}l_{01}-t_{02}l_{02}&l_{01}\\ l_{01}&-t_{01}l_{01}-t_{12}l_{12}\end{pmatrix},
\end{equation}
where $t_{01}: = v_0\cdot v_1$, $t_{02}: = v_0\cdot\theta$, $t_{12}: = v_1\cdot\theta$, and $l_{01}$, $l_{02}$, $l_{12}$ are the partial derivatives of $\psi$ with respect to these three scalar products. In the basis $\frac{1}{s\sqrt2}(1,1)$, $\frac{s}{\sqrt2}(1,-1)$ of $\mathbb{R}^{2}$, the matrix of the quadratic form $E$ is
\begin{equation}\label{eq: E hat}
\widehat{E}: = \begin{pmatrix}-\psi_X-c^{2}\psi_Y-\dfrac{Z\psi_Z}{X}&mz(\psi_Y+\psi_Z)\\[2mm] mz(\psi_Y+\psi_Z)&\dfrac12  +  X\bigl((1-X)\psi_X-Y\psi_Y-Z\psi_Z\bigr)\end{pmatrix},
\end{equation}
where subscripts denote partial derivatives. This follows from \eqref{eq: E} using $t_{01} = 1-2X$, $t_{02} = z-m$, $t_{12} = z+m$, $l_{01} = -\frac12\psi_X$, $l_{02} = -m\psi_Y+z\psi_Z$, and $l_{12} = m\psi_Y  +  z\psi_Z$. The entries of $\widehat{E}$ are polynomials in $s$, $h$, $c$, $r$, and $\tau$, since $Y = Xc^{2}$ and every monomial of $\psi$ contains $X$ or $Y$.

For the mixed blocks, let $\rho_i$ be the orthogonal projection of $T_i\zeta$ onto $V$. By \eqref{eq: critical} and the symmetry of $T_i$, we have $\rho_i\cdot g_i = 0$, so $\rho_i = N_i\varrho_i$ for some $\varrho_i\in\mathbb{R} ^{2}$, where
$$
N_i: = \begin{pmatrix}-\dfrac{(g_i)_2}{(g_i)_1}&-\dfrac{(g_i)_3}{(g_i)_1}\\[2mm]1&0\\0&1\end{pmatrix}.
$$
We define the symmetric $4\times4$ matrix
\begin{equation}\label{eq: O}
\mc{O}: = \Bigl(N_i^\top\bigl[B_i^\top B_j-2\delta_{ij}\,e_1\otimes e_1+4s^{2}H_{ij}+4s^{2}E_{ij}\Sigma_{ij}\bigr]N_j\Bigr)_{i,j\in\{0,1\}},
\end{equation}
where $B_i$ and $H_{ij}$ are restricted to $V$ and $\delta_{ij}$ is the Kronecker symbol. The next lemma treats the remaining blocks.

\begin{lemma}\label{lem: orthogonal}
If $\widehat{E}\geq0$ and $\mc{O}\geq0$, then the terms on the right-hand side of \eqref{eq: second order intermediate} involving the blocks of $T_0$ and $T_1$ acting on $V^\perp$ or the mixed blocks have a nonnegative sum.
\end{lemma}
\begin{proof}
We fix an orthonormal basis of $V^\perp$. Since $\xi_0$ and $\xi_1$ have the same component in $V^\perp$, the displacement variation has no component in $V^\perp$. Let $T_i^\perp$ denote the block of $T_i$ acting on $V^\perp$. The blocks acting on $V^\perp$ give
$$
\sum_{i,j = 0}^{1}E_{ij}\,T_i^\perp:T_j^\perp,
$$
which is the contraction of $E$ with a Gram matrix and therefore nonnegative when $E\geq0$, that is, when $\widehat{E}\geq0$. The mixed blocks enter in two ways. Let $\zeta$ be one of the basis vectors. Under the common variation in the direction $\zeta$, the two gradients vary in $V$ by $\rho_i$, the projection of $T_i\zeta$ onto $V$, and by \eqref{eq: squares} the corresponding terms, multiplied by $4s^{2}$, are
$$
\sum_{i,j = 0}^{1}\bigl(B_i^\top B_j-2\delta_{ij}\,e_1\otimes e_1  +  4s^{2}H_{ij}\bigr)[\rho_i,\rho_j].
$$
Under variations in $V$, the two gradients vary in the direction $\zeta$ by $\zeta\cdot T_i\xi_i = \rho_i\cdot\xi_i$, and the corresponding terms, with the same factor, are $4s^{2}\sum_{i,j}E_{ij}\,\Sigma_{ij}[\rho_i,\rho_j]$. The sum of both is $\mc{O}[(\varrho_0,\varrho_1)]\geq0$. No other terms occur, by the remarks preceding \eqref{eq: U constraint}.
\end{proof}

Combining the two lemmas gives a sufficient condition for the Liouville property independent of the dimension. For $\tau_0>0$ we consider the parameter set
$$
\mc{D}_{\tau_0}: = \bigl\{(s,c,r,k,\tau) \;:\; 0<s\leq1,\ c,r,k\geq0,\ c^{2}+r^{2}+k^{2} = 1,\ 0<\tau\leq\tau_0\bigr\}.
$$
All quantities defined above are functions of a point in this set, of $a$, and of the matrix $C$, with $h = \sqrt{1-s^{2}}$ and the vectors \eqref{eq: frame}.

\begin{proposition}\label{prop: criterion}
Let $1<a_-\leq a_  +  $ and $1\leq\tau_0<a_-$, and let $\psi_0$ and $\psi_1$ be polynomials as above. Assume that at every point of $\mc{D}_{\tau_0}$ we have
\begin{equation}\label{eq: assumption 1}
(g_0)_1>0,\qquad(g_1)_1>0\qquad\text{and}\qquad\widehat{E}\geq0,
\end{equation}
and that at every such point and for each $a\in\{a_-,a_+\}$ there exists a real $3\times3$ matrix $C$, which may depend on the point, such that \eqref{eq: covariance} holds and
\begin{equation}\label{eq: assumption 2}
L>0,\qquad[\mathbf{q}+(2-\tau)L]>0\qquad\text{and}\qquad\mc{O}\geq0.
\end{equation}
Then, for every $n\geq2$ and every $p$ with $p-1\in[a_-,a_  +  ]$, the Liouville property $\mathrm{(L}_\gamma\mathrm{)}$ holds in $\mathbb{R}^{n}$ for the exponent $p$ with $\gamma = \frac{\tau_0}{p-1}$.
\end{proposition}
\begin{proof}
We first verify that the assumptions hold for every $a\in[a_-,a_+]$. Fix a point in $\mc{D}_{\tau_0}$. The vectors $g_i$ and $\ell$, the matrices $J$, $H_{ij}$, $E$, and $N_i$, and the parameterization of $U_i$ by $\sigma_i$ are independent of $a$ and $C$. The parameter $a$ enters $\mathbf{q}$, $L$, and $\mc{O}$ only through the diagonal blocks of $\Sigma$ and the factor $a-1$ of the drift, and every expectation is linear in $\Sigma$. Hence the left-hand sides of \eqref{eq: covariance} and \eqref{eq: assumption 2} are affine functions of $(a,C)$. If $C_-$ and $C_+$ are admissible matrices for $a_-$ and $a_  +  $ and $a = (1-t)a_-+ta_+$ with $t\in[0,1]$, then $C: = (1-t)C_-  +  tC_+$ is admissible for $a$, since the cones of positive definite and positive semi-definite matrices are convex.

Now let $p-1 = a\in[a_-,a_+]$ and suppose that $\mathrm{(L}_\gamma\mathrm{)}$ fails. Then $\mc{C}_\beta$ contains a non-affine function for some $\beta\leq\frac{\tau_0}{a}$, and $\beta<1$. As explained at the beginning of this section, we obtain a maximizing pair with the normalization \eqref{eq: frame} and \eqref{eq: crk}. The corresponding point $(s,c,r,k,\tau)$ with $\tau = a_-\beta\leq\tau_0$ lies in $\mc{D}_{\tau_0}$. We choose $C$ as above. By Lemmas \ref{lem: plane} and \ref{lem: orthogonal}, the right-hand side of \eqref{eq: second order intermediate} is positive, a contradiction.
\end{proof}

The matrix $C$ is never differentiated. It is chosen after the maximizing pair is fixed, and it may depend on the point of $\mc{D}_{\tau_0}$ in an arbitrary way. The polynomials $\psi_0$ and $\psi_1$, on the other hand, are fixed on each interval $[a_-,a_  +  ]$.

To apply Proposition \ref{prop: criterion} with $\tau_0>1$, we first verify the strict inequalities by computer for $0<\tau\leq1$. We cover $\mc{D}_1$ by finitely many closed boxes in suitable coordinates. On each box a single matrix is prescribed which determines $C$, and the inequalities \eqref{eq: covariance}, \eqref{eq: assumption 1} and \eqref{eq: assumption 2} are proved in their strict form on the whole box by interval arithmetic with integers. On the boxes meeting the face $\tau=1$, continuity then gives a uniform extension of the strict inequalities beyond that face. We state the result and describe the verification in Appendix \ref{app: verification}.

\begin{lemma}\label{lem: verification intermediate}
For each of the $23$ intervals $[a_-,a_+]$ of Table \ref{table: intervals} there are polynomials $\psi_0$ and $\psi_1$ as above, and for each $a\in\{a_-,a_+\}$ there is a finite family of closed boxes $K\subset[0,1]^4$ covering $[0,1]^4$, together with a real $3\times3$ matrix $S_K$ for each box, such that the following holds. Let
$$
\begin{aligned}
&(s,h)=\Bigl(\frac{2x_1}{1+x_1^2},\frac{1-x_1^2}{1+x_1^2}\Bigr),\qquad c=\frac{2x_2}{1+x_2^2},\\
&(r,k)=\frac{1-x_2^2}{1+x_2^2}\Bigl(\frac{2x_3}{1+x_3^2},\frac{1-x_3^2}{1+x_3^2}\Bigr),\qquad\tau=x_4
\end{aligned}
$$
for $(x_1,x_2,x_3,x_4)\in K$, and let
\begin{equation}\label{eq: C from S}
C:=\bigl(I+\delta\,v_0\otimes v_0\bigr)S_K\bigl(I+\delta\,v_1\otimes v_1\bigr)
\end{equation}
where $\delta:=2^{-44}\lfloor2^{44}\sqrt a\rfloor-1$, so that $\delta$ is rational and $0\leq\delta\leq\sqrt a-1$. Then the functions $(g_i)_1$ and $L$ and the entries of $\widehat{E}$, $[\mathbf{q}]$ and $\mc{O}$, which are defined for $s>0$, extend continuously to $K$, and at every point of $K$ we have
$$
\begin{aligned}
&(g_i)_1>0,\qquad\begin{pmatrix}I&S_K\\S_K^\top&I\end{pmatrix}>0,\qquad\widehat{E}>0,\\
&L>0,\qquad[\mathbf{q}+(2-\tau)L]>0\qquad\text{and}\qquad\mc{O}>0.
\end{aligned}
$$
\end{lemma}

The parametrization in Lemma \ref{lem: verification intermediate} maps $[0,1]^4$ onto the closure of $\mc{D}_1$. The second inequality implies \eqref{eq: covariance}. Conjugation with the block diagonal matrix formed by $R_i:=I+\delta\,v_i\otimes v_i$ shows that the matrix with diagonal blocks $R_0^2$, $R_1^2$ and off-diagonal block $C$ is positive definite, and $R_i^2=I+(2\delta+\delta^2)v_i\otimes v_i\leq A_{v_i}$ because $(1+d)^2\leq a$.

\begin{proof}[Proof of Theorem \ref{thm: intermediate}]
Fix one of the $23$ intervals and one of its endpoints $a$. By Lemma \ref{lem: verification intermediate}, the strict inequalities hold on each of the finitely many compact boxes $K$ with the matrix $S_K$, and by the formulas of Subsection \ref{subsec: data intermediate} all quantities are rational functions of $\tau=x_4$ whose denominators are powers of $(g_0)_1$ and $(g_1)_1$ and whose coefficients are continuous functions of the first three coordinates. Since $(g_i)_1$ is bounded from below by a positive constant on $K$, these functions are continuous on a neighborhood of $K$, in which $\tau$ may exceed one. Hence there is a number $c_2\in(0,\frac14)$ such that for each box $K$ whose last coordinate interval contains $1$, the same inequalities hold with the same matrix $S_K$ at all points whose first three coordinates belong to $K$ and for which $1\leq\tau\leq1+c_2$. We choose $c_2$ uniformly for the finitely many boxes, intervals and endpoints. Consequently the assumptions of Proposition \ref{prop: criterion} hold with $\tau_0=1+c_2<\frac{63}{50}\leq a_-$ on each interval, and the theorem follows because the intervals cover $[\frac{63}{50},13]$.
\end{proof}

\section{\bf Large exponents}\label{sec: large}
In this section we prove the Liouville property for $p\geq14$. We use the notation of Section \ref{sec: two-point}.

\begin{theorem}\label{thm: large}
There exists an absolute constant $c_3>0$ such that, for every $n\geq2$ and every $p\geq14$, the Liouville property $\mathrm{(L}_\gamma\mathrm{)}$ holds in $\mathbb{R}^{n}$ for the exponent $p$ with $\gamma = \frac{1  +  c_3}{p-1}$.
\end{theorem}

With the weight of Section \ref{sec: intermediate}, the drift in \eqref{eq: second order} does not become negligible relative to the other terms as $p\to\infty$. Indeed, it contains the factor $a-1 = p-2$, whereas the relevant H\"older exponents are of order $\frac1a$. We therefore replace the distance $|y|$ in \eqref{eq: objective} by a modified distance in which displacements along the two gradient directions can be compensated at a cost. The compensating variables follow the components of the random vectors along the gradients, whose variance is large by \eqref{eq: marginals}, and their second variation cancels the drift. After this cancellation all quantities have limits as $p\to\infty$, and the whole range $p\geq14$ can be treated using a compact set of parameters.

Throughout this section $p\geq14$, $0<\beta<1$, and
$$
\lambda: = \sqrt{p-2},\qquad t: = \frac1\lambda,\qquad l: = \frac{1}{\sqrt{1+t^{2}}}\qquad\text{and}\qquad\tau: = a\beta.
$$
Thus $0<t\leq\frac{1}{\sqrt{12}}$, and
\begin{equation}\label{eq: large identities}
\sqrt a = \frac{1}{tl},\qquad\sqrt\beta = \sqrt\tau\,tl\qquad\text{and}\qquad\lambda\sqrt\beta = \sqrt\tau\,l.
\end{equation}
The symbols $c$, $m$, and $z$ from Section \ref{sec: intermediate} are not used with their previous meaning.

Let $u\in\mc{C}_\beta$ and let $x_0,x_1$ be distinct points with non-vanishing gradients. In addition to \eqref{eq: pair notation} and \eqref{eq: direction notation}, we define
$$
\begin{aligned}
&w_-: = \tfrac12(v_1-v_0),\qquad w_+: = \tfrac12(v_1  +  v_0),\\
&X: = |w_-|^{2} = s^{2}\qquad\text{and}\qquad H: = |w_+|^{2} = h^{2} = 1-X.
\end{aligned}
$$
The vectors $w_-$ and $w_+$ are orthogonal. We set
$$
C: = 1  +  \tfrac{33}{20}H\qquad\text{and}\qquad c: = \sqrt C.
$$
For real numbers $b_-$ and $b_+$, let
\begin{equation}\label{eq: eta}
\eta: = y-\lambda\bigl(b_-w_-+b_  +  w_+\bigr) = y-\lambda(b_0v_0+b_1v_1)\quad\text{with}\quad b_i: = \tfrac12(b_  +  -\epsilon_ib_-).
\end{equation}
The modified distance $\varrho>0$ is defined by
$$
\varrho^{2}: = \min_{b_-,b_+\in\mathbb{R} }\bigl(b_-^{2}+Cb_  +  ^{2}+|\eta|^{2}\bigr).
$$
Since $w_-\perp w_+$, the minimum is attained precisely at
\begin{equation}\label{eq: minimizer}
b_- = \frac{t\,w_-\cdot y}{t^{2}  +  X}\qquad\text{and}\qquad b_+ = \frac{t\,w_+\cdot y}{Ct^{2}  +  H},
\end{equation}
which are smooth functions of $v_0$, $v_1$, and $y$, even where $w_-$ or $w_+$ vanishes. Equivalently, the minimizer is characterized by
\begin{equation}\label{eq: constraints}
\Theta_-: = \lambda\,w_-\cdot\eta-b_- = 0\qquad\text{and}\qquad \Theta_+: = \lambda\,w_  +  \cdot\eta-Cb_+ = 0.
\end{equation}
From now on, $b_-$, $b_+$, and $\eta$ always denote the values at the minimizer. The modified distance is comparable to $|y|$, since $\varrho\leq|y|$ by choosing $b_- = b_  + = 0$, while $|y|\leq|\eta|+\lambda(|b_-|+|b_  +  |)\leq(1+2\lambda)\varrho$.

The weight is constructed from a function $f$ of $X$ and a polynomial $\mc{P}$ in three variables. Let $k_0,k_1,k_2$ be rational numbers, let
$$
k(X): = \frac{3}{4-3X}+k_0  +  k_1X+k_2X^{2}\qquad\text{and}\qquad\kappa(X): = (1-X)\,k(X),
$$
and let $f$ be the function on $(0,1]$ satisfying
\begin{equation}\label{eq: f}
f(1) = 0\qquad\text{and}\qquad2Xf'(X) = \kappa(X).
\end{equation}
Let $\mc{P} = \mc{P}(X,W,V)$ be a polynomial with rational coefficients that is affine in $X$ and vanishes when $W = V = 0$. The numbers $k_0,k_1,k_2$ and the polynomial $\mc{P}$ depend only on the interval of $t$ under consideration. There are three such intervals, with the data given in Table \ref{table: profiles} in Appendix \ref{app: verification}. In each case,
\begin{equation}\label{eq: k positive}
k>0\quad\text{on }[0,1]\qquad\text{and}\qquad\kappa(0) = \tfrac34+k_0>\tfrac12.
\end{equation}
We set
\begin{equation}\label{eq: phi}
W: = \frac{b_-^{2}}{\varrho^{2}},\qquad V: = \frac{Cb_  +  ^{2}}{\varrho^{2}}\qquad\text{and}\qquad\varphi: = -\log\varrho+\mc{P}(X,W,V),
\end{equation}
and maximize
\begin{equation}\label{eq: objective large}
\mc{F}_u(x_0,x_1): = \sqrt{|P_0||P_1|}\,\exp\bigl(f(X)+\beta\varphi\bigr),
\end{equation}
defined to be zero if $s = 0$ or if either gradient vanishes. This function has the form \eqref{eq: objective} with $\kappa = \kappa(0)$. Indeed, by \eqref{eq: f} the function $f(X)-\kappa(0)\log s$ has a finite limit as $X\to0$, so $e^{f(X)}s^{-\kappa(0)}$ extends to a positive continuous function on $[0,1]$. Moreover, $\frac{\varrho}{|y|}$, $W$, and $V$ are continuous functions of the three directions $v_0$, $v_1$, and $\theta$ by \eqref{eq: minimizer}, and $\frac{\varrho}{|y|}$ is bounded above and below.

Assume that $\mc{C}_\beta$ contains a non-affine function for some $\beta<\kappa(0)$. As in Section \ref{sec: intermediate}, we may assume $n\geq3$. By Lemma \ref{lem: maximizing pair}, there exist $u\in\mc{C}_\beta$ and a pair $(x_0,x_1)$ at which \eqref{eq: objective large} attains its positive supremum over the class. The dilations \eqref{eq: dilation} divide $b_-$, $b_  +  $, and $\eta$ by $r$, so a further dilation allows us to assume that
$$
\varrho = 1
$$
at the maximizing pair. We choose coordinates so that $w_- = se_1$, $w_+ = he_2$, and $y\in\spn\{e_1,e_2,e_3\}$, where for $h = 0$ the vector $e_2$ is any admissible unit vector. Then
$$
v_i = (-\epsilon_is,h,0,\dots,0)\qquad\text{and we set}\qquad\nu_i: = (h,\epsilon_is,0,\dots,0)
$$
for $i\in\{0,1\}$, so that $\nu_i$ is a unit vector orthogonal to $v_i$. Exchanging the two points changes the sign of $b_+$ while leaving $b_-$ unchanged, and replacing $u$ by $-u$ changes both signs. Hence we may assume $b_-\geq0$ and $b_  +  \geq0$, and we choose $e_3$ and, if $h = 0$, also $e_2$ so that the corresponding components of $\eta$ are nonnegative. We set
\begin{equation}\label{eq: ABMN}
\begin{aligned}
A&: = \frac{s}{\sqrt{X+t^{2}}},&\qquad B&: = \frac{t}{\sqrt{X+t^{2}}},\\
M&: = \frac{h}{\sqrt{H  +  Ct^{2}}},&\qquad N&: = \frac{ct}{\sqrt{H+Ct^{2}}}.
\end{aligned}
\end{equation}
By \eqref{eq: constraints}, the first two components of $\eta$ are $\frac tsb_-$ and, when $h>0$, $\frac{Ct}{h}b_+$. Thus there exists a unit vector $\omega = (\omega_1,\omega_2,\omega_3)$ with nonnegative components such that
\begin{equation}\label{eq: sphere}
b_- = A\omega_1,\qquad cb_  + = M\omega_2\qquad\text{and}\qquad\eta = (B\omega_1,N\omega_2,\omega_3,0,\dots,0),
\end{equation}
where for $h = 0$ the second relation is read as $b_+ = 0$. In particular, $W = A^{2}\omega_1^{2}$ and $V = M^{2}\omega_2^{2}$. The geometry of the maximizing pair is therefore described by $t$, $s$, $\omega$, and $\tau$. We denote by $V_3$ the span of $e_1$, $e_2$, and $e_3$.

We now compute the derivatives of the logarithm of \eqref{eq: objective large}, which is the function $\Phi$ to which we apply Lemma \ref{lem: second order}. The variables $b_-$ and $b_+$ depend on the pair through the minimization, and they are stationary for $\varrho$ but not for $\varphi$. To avoid second derivatives of the minimizer, we add multiples of the functions \eqref{eq: constraints}, which vanish identically. Set
$$
L_-: = 2b_-\mc{P}_WB^{2},\qquad L_  +  : = 2b_+\mc{P}_VN^{2}\qquad\text{and}\qquad\mu_i: = \tfrac12(L_+-\epsilon_iL_-),
$$
where the subscripts of $\mc{P}$ denote partial derivatives. The numbers $L_-$, $L_  +  $, $\mu_0$, and $\mu_1$ are evaluated at the maximizing pair and treated as constants. We replace $\varphi$ by
\begin{equation}\label{eq: phi tilde}
\begin{aligned}
&\widetilde\varphi: = \varphi+L_-\Theta_-+L_  +  \Theta_+ = F(X,b_-,b_+,\eta)  +  \lambda\sum_{i = 0}^{1}\mu_i\,v_i\cdot\eta\\
&\text{with}\quad F: = \varphi-L_-b_--L_+Cb_+,
\end{aligned}
\end{equation}
which does not change \eqref{eq: objective large}. In the last expression we regard $X$, $b_-$, $b_  +  $, $\eta$, $v_0$, and $v_1$ as independent variables, and $\varphi$ as a function of the first four through \eqref{eq: phi} with $\varrho^{2} = b_-^{2}+Cb_+^{2}  +  |\eta|^{2}$. Here $C = 1+\frac{33}{20}H$ depends on $X$, both in $\varrho^{2}$ and in the term $L_+Cb_  +  $ of $F$. Partial derivatives of $F$ are understood in this sense, and we write
$$
F_{b_i}: = F_{b_+}-\epsilon_iF_{b_-}
$$
for the derivative with respect to $b_i$. The multipliers are chosen so that $\widetilde\varphi$ is stationary with respect to $b_-$ and $b_+$ when $\eta$ is given by \eqref{eq: eta}. For fixed directions and fixed $y$, the derivative of $\varphi$ with respect to $b_-$ along \eqref{eq: eta} is $2b_-\mc{P}_W$ at the minimizer, since $\varrho$ is stationary, the derivative of $\Theta_-$ is $-(1  +  \lambda^{2}X) = -B^{-2}$, and that of $\Theta_+$ vanishes. The variable $b_+$ is treated similarly, with $-(C  +  \lambda^{2}H) = -CN^{-2}$. We define
$$
\ell: = -\frac{\partial\widetilde\varphi}{\partial\eta} = -F_\eta-\lambda\sum_{i = 0}^{1}\mu_iv_i.
$$
Since $\frac{\partial\eta}{\partial b_i} = -\lambda v_i$ in \eqref{eq: eta}, the stationarity of $\widetilde\varphi$ is equivalent to the identity
\begin{equation}\label{eq: F b}
F_{b_i} = -\lambda\,\ell\cdot v_i\quad\text{for }i\in\{0,1\}.
\end{equation}
In particular, $\lambda\,\ell\cdot v_i$ remains bounded as $t\to0$. We can write $\ell$ explicitly. Let $\varphi_3$ denote the partial derivative of $\varphi$ with respect to $|\eta|^{2}$ when $\varphi$ is viewed as a function of $X$, $b_-^{2}$, $Cb_+^{2}$, and $|\eta|^{2}$. At the maximizing pair,
$$
\varphi_3 = -\tfrac12-W\mc{P}_W-V\mc{P}_V\qquad\text{and}\qquad\ell = -2\bigl(\varphi_3\,\eta+AB\,b_-\mc{P}_W\,e_1  +  cMN\,b_+\mc{P}_V\,e_2\bigr),
$$
where we used $\lambda sB^{2} = AB$ and $\lambda hN^{2} = cMN$. Hence $\ell\in V_3$.

We denote by $F_X$ and $F_{XX}$ the partial derivatives of $F$ with respect to $X$, and set
\begin{equation}\label{eq: K}
\varkappa: = \kappa+2\beta XF_X\qquad\text{and}\qquad \varkappa_X: = \kappa'  +  2\beta(F_X+XF_{XX}),
\end{equation}
so that $\varkappa = 2X(f'+\beta F_X)$. The derivative of $X = \frac12(1-v_0\cdot v_1)$ with respect to a normalized variation of the gradient at $x_i$ is $-\epsilon_ish\,\nu_i$. Together with \eqref{eq: eta} and \eqref{eq: phi tilde}, this yields the vector $q_i$ of Lemma \ref{lem: second order},
\begin{equation}\label{eq: q large}
q_i = \frac{v_i-G_i}{2}\quad\text{with}\quad G_i: = \epsilon_i\frac{h\varkappa}{s}\nu_i-2\lambda\beta\,\Pi_i(b_i\ell  +  \mu_i\eta).
\end{equation}
The vectors $G_i$ lie in the span of $\nu_i$ and $e_3$. The derivative of $\Phi$ with respect to the displacement is $-\beta\ell$, so \eqref{eq: first order} becomes
\begin{equation}\label{eq: first order large}
T_iq_i = -\epsilon_i\beta\,\ell\quad\text{for }i\in\{0,1\}.
\end{equation}

We now turn to the second order condition. Let $(\xi_0,\xi_1)$ be a centered random vector satisfying \eqref{eq: marginals}, and consider the curve along which the gradients $P_i$ move with constant velocities $|P_i|T_i\xi_i$, the displacement moves with constant velocity $\xi_1-\xi_0$, and $b_-$ and $b_+$ follow the minimizer \eqref{eq: minimizer}. To first order, this is the variation of the pair of points with velocities $\xi_0$ and $\xi_1$. We denote derivatives along this curve by dots. To include the drift in the term involving $\dot b_i$ in the second variation of $\Phi$, we use $\E [(v_i\cdot\xi_i)\xi_i] = av_i$ and define
\begin{equation}\label{eq: velocities}
\begin{aligned}
&U_i: = \Pi_iT_i\xi_i,\qquad Y_i: = \dot b_i+\epsilon_i\frac{\lambda}{a}\,v_i\cdot\xi_i,\\
&\dot X = sh(U_1\cdot\nu_1-U_0\cdot\nu_0),\qquad\dot\eta = \xi_1-\xi_0-\lambda\sum_{i = 0}^{1}\bigl(\dot b_iv_i  +  b_iU_i\bigr).
\end{aligned}
\end{equation}
Here $U_i$ is the velocity of the direction $v_i$, and the formulas for $\dot X$ and $\dot\eta$ follow from the definitions. We denote by $\mc{H}$ the Hessian of $F$ with respect to $(X,b_-,b_+,\eta)$, evaluated on the velocity $(\dot X,\dot b_-,\dot b_+,\dot\eta)$, with the term $F_{XX}\dot X^{2}$ removed. We also set
$$
\delta_i: = b_iF_{b_i}-\mu_i(Cb_  +  -\epsilon_ib_-)\qquad\text{and}\qquad\Omega: = -\frac{\varkappa}{2X}+H\varkappa_X.
$$
A vector $U_i$ orthogonal to $v_i$ splits as $U_i = \upsilon_i\nu_i+U_i^\perp$ with $\upsilon_i: = U_i\cdot\nu_i$ and $U_i^\perp\perp\spn\{e_1,e_2\}$. For a pair $U = (U_0,U_1)$ of such vectors we define
$$
\mc{K}(U): = \tfrac12\bigl(\upsilon_0^{2}  +  \upsilon_1^{2}\bigr)+\tfrac12\,\Omega\,(\upsilon_1-\upsilon_0)^{2}+E_\varkappa[U^\perp],
$$
where $E_\varkappa$ is the symmetric $2\times2$ matrix with eigenvectors $(1,1)$ and $(1,-1)$ and corresponding eigenvalues
$$
\frac{1-\varkappa}{2}\qquad\text{and}\qquad \frac12\Bigl(1  +  \frac{H\varkappa}{X}\Bigr),
$$
and where $E_\varkappa[U^\perp]: = \sum_{i,j}(E_\varkappa)_{ij}\,U_i^\perp\cdot U_j^\perp$. The second order condition of Lemma \ref{lem: second order} then takes the following form.

\begin{lemma}\label{lem: cancellation}
At the maximizing pair,
\begin{equation}\label{eq: cancellation}
\begin{aligned}
0\geq\E  \Bigl\{&\mc{K}(U)+\frac12\sum_{i = 0}^{1}(G_i\cdot U_i)^{2}-2\beta^{2}\sum_{i = 0}^{1}(\ell\cdot\xi_i)^{2}+\beta\sum_{i = 0}^{1}\delta_i|U_i|^{2}\\
&  +  \beta\,\mc{H}+2\lambda\beta\sum_{i = 0}^{1}U_i\cdot\bigl(\mu_i\dot\eta+Y_i\ell\bigr)\Bigr\}.
\end{aligned}
\end{equation}
\end{lemma}
\begin{proof}
We apply Lemma \ref{lem: second order} \ref{item: second order}. The quadratic form $\mathbf{H}$ evaluated at $(T_0\xi_0,T_1\xi_1,\xi_1-\xi_0)$ is the second derivative of $\Phi$ along the curve introduced before \eqref{eq: velocities}. Along this curve the direction $v_i$ has velocity $U_i$. Set $\alpha_i: = v_i\cdot T_i\xi_i$. Then
$$
\ddot v_i = -|U_i|^{2}v_i-2\alpha_iU_i\qquad\text{and}\qquad\ddot\eta = -\lambda\sum_{i = 0}^{1}\bigl(\ddot b_iv_i  +  2\dot b_iU_i+b_i\ddot v_i\bigr).
$$
We differentiate $\frac12\log(|Q_0||Q_1|)+f(X)  +  \beta\widetilde\varphi$ twice using the second expression in \eqref{eq: phi tilde}. The coefficient of $\ddot b_i$ is $\beta(F_{b_i}+\lambda\ell\cdot v_i)$, which vanishes by \eqref{eq: F b}. The terms $2\dot b_iU_i$ in $\ddot\eta$ give $2\lambda\beta\,\dot b_i\,\ell\cdot U_i$, and the derivative of the bilinear term in \eqref{eq: phi tilde} gives $2\lambda\beta\mu_iU_i\cdot\dot\eta$. The second derivatives $\ddot v_i$ enter through $\lambda\beta(b_i\ell+\mu_i\eta)\cdot\ddot v_i$. Their components along $v_i$ yield $\beta\delta_i|U_i|^{2}$, since $\lambda\,\ell\cdot v_i = -F_{b_i}$ by \eqref{eq: F b} and $\lambda\,v_i\cdot\eta = Cb_  +  -\epsilon_ib_-$ by \eqref{eq: constraints}.

Next we collect the terms containing $\alpha_i$. The second derivative of $\frac12\log|Q_i|$ is $\frac12(|U_i|^{2}-\alpha_i^{2})$. The second derivative of $X$ is
$$
\ddot X = \tfrac12(1-2X)\bigl(|U_0|^{2}+|U_1|^{2}\bigr)-U_0\cdot U_1+2sh\sum_{i = 0}^{1}\epsilon_i\alpha_i\,\nu_i\cdot U_i,
$$
and it is multiplied by $f'  +  \beta F_X = \frac{\varkappa}{2X}$. Together with the part $-2\alpha_iU_i$ of $\ddot v_i$, we get $-\frac12\alpha_i^{2}+\alpha_i\,G_i\cdot U_i$ by \eqref{eq: q large}. Completing the square,
$$
-\tfrac12\alpha_i^{2}+\alpha_i\,G_i\cdot U_i = \tfrac12(G_i\cdot U_i)^{2}-\tfrac12(\alpha_i-G_i\cdot U_i)^{2},
$$
and noting that $\alpha_i-G_i\cdot U_i = 2q_i\cdot T_i\xi_i = -2\epsilon_i\beta\,\ell\cdot\xi_i$ by \eqref{eq: first order large}, we obtain the second and third terms in \eqref{eq: cancellation}.

The remaining terms that do not contain $\beta\mc{H}$ are
$$
\tfrac12\sum_{i = 0}^{1}|U_i|^{2}  +  \frac{\varkappa}{2X}\Bigl(\tfrac12(1-2X)\bigl(|U_0|^{2}+|U_1|^{2}\bigr)-U_0\cdot U_1\Bigr)+(f''  +  \beta F_{XX})\dot X^{2}.
$$
We substitute $U_i = \upsilon_i\nu_i+U_i^\perp$, $\nu_0\cdot\nu_1 = 1-2X$, and $\dot X = sh(\upsilon_1-\upsilon_0)$. Since $X(f''+\beta F_{XX}) = \frac12(\varkappa_X-\frac{\varkappa}{X})$ by \eqref{eq: K}, the terms with $\upsilon_0$ and $\upsilon_1$ sum to $\frac12(\upsilon_0^{2}  +  \upsilon_1^{2})+\frac12\Omega(\upsilon_1-\upsilon_0)^{2}$, while the terms with $U_0^\perp$ and $U_1^\perp$ sum to $E_\varkappa[U^\perp]$. All other second derivatives of $F$ are contained in $\mc{H}$. Therefore
$$
\begin{aligned}
\mathbf{H}\bigl[(T_0\xi_0,T_1\xi_1,\xi_1-\xi_0)\bigr] = {}&\mc{K}(U)+\frac12\sum_{i = 0}^{1}(G_i\cdot U_i)^{2}-2\beta^{2}\sum_{i = 0}^{1}(\ell\cdot\xi_i)^{2}  +  \beta\sum_{i = 0}^{1}\delta_i|U_i|^{2}\\
&+\beta\,\mc{H}+2\lambda\beta\sum_{i = 0}^{1}U_i\cdot\bigl(\mu_i\dot\eta  +  \dot b_i\ell\bigr).
\end{aligned}
$$
Finally, by \eqref{eq: first order large} the drift in \eqref{eq: second order} equals $2\lambda^{2}\beta\sum_i\epsilon_i\,\ell\cdot\Pi_iT_iv_i$. Since $\E \,(v_i\cdot\xi_i)\,\xi_i = A_{v_i}v_i = av_i$ by \eqref{eq: marginals}, we have $\E  \,(v_i\cdot\xi_i)\,U_i = a\,\Pi_iT_iv_i$. Thus the drift is the expectation of $2\lambda\beta\sum_i(Y_i-\dot b_i)\,\ell\cdot U_i$, and \eqref{eq: cancellation} follows from \eqref{eq: second order}.
\end{proof}

The drift replaces $\dot b_i$ by $Y_i$, canceling the large term proportional to $v_i\cdot\xi_i$. We now express the right-hand side of \eqref{eq: cancellation} as a quadratic polynomial in the entries of $T_0$ and $T_1$.

We choose the random vectors as follows. Their components in $V_3$ are
\begin{equation}\label{eq: noise}
\xi_i = \sqrt a\,Z_iv_i+R_i\nu_i+S_ie_3,
\end{equation}
where $\mathbf{z}_i: = (Z_i,R_i,S_i)$ are centered random vectors in $\mathbb{R}^{3}$ such that $\mathbf{z}: = (\mathbf{z}_0,\mathbf{z}_1)$ has covariance matrix
$$
\Sigma = \begin{pmatrix}I&\Gamma\\ \Gamma^\top&I\end{pmatrix}\geq0
$$
for a real $3\times3$ matrix $\Gamma$ to be chosen. As in Section \ref{sec: intermediate}, the components of $\xi_0$ and $\xi_1$ in $V_3^\perp$ coincide, have the identity as covariance matrix, and are uncorrelated with $\mathbf{z}$. Since $(v_i,\nu_i,e_3)$ is an orthonormal basis of $V_3$, this is consistent with \eqref{eq: marginals}. By \eqref{eq: large identities} we have $\frac\lambda a\,v_i\cdot\xi_i = lZ_i$, so that
\begin{equation}\label{eq: b dot}
\dot b_i = -\epsilon_il\,Z_i  +  Y_i.
\end{equation}

We first treat the contribution to \eqref{eq: cancellation} from the entries of $T_0$ and $T_1$ with both indices in $V_3$, for which only the components \eqref{eq: noise} matter. In this case $U_i$ lies in the span of $\nu_i$ and $e_3$, and we write
$$
U_i = s\sqrt\beta\,\widehat U_i,\qquad\widehat U_i = \widehat U_i^{1}\nu_i+\widehat U_i^{2}e_3\qquad\text{and}\qquad\widehat U: = \bigl(\widehat U_0^{1},\widehat U_0^{2},\widehat U_1^{1},\widehat U_1^{2}\bigr).
$$
The scaling by $s\sqrt\beta$ is the natural choice, as it turns out that all coefficients remain bounded as $s\to0$ and as $t\to0$. We define the vectors
$$
g_i: = 2l^{2}\Bigl(\epsilon_isht\,F_X\,\nu_i-\Pi_i(b_i\ell+\mu_i\eta)\Bigr) = g_i^{1}\nu_i  +  g_i^{2}e_3\quad\text{for }i\in\{0,1\}.
$$
Since $\varkappa = Hk+2\beta XF_X$, $\beta = \tau t^{2}l^{2}$, and $\lambda\beta = \tau tl^{2}$, the vectors $G_i$ of \eqref{eq: q large} satisfy
\begin{equation}\label{eq: sG}
sG_i = \epsilon_ih^{3}k\,\nu_i+\tau st\,g_i.
\end{equation}
Dividing the first, second, and fourth terms in \eqref{eq: cancellation} by $\beta$ gives the quadratic form
\begin{equation}\label{eq: R ang}
\mc{R}_{\mathrm{ang}}(\tau)[\widehat U]: = X\,\mc{K}(\widehat U)  +  \frac12\sum_{i = 0}^{1}\bigl(sG_i\cdot\widehat U_i\bigr)^{2}+\beta X\sum_{i = 0}^{1}\delta_i|\widehat U_i|^{2},
\end{equation}
where $X\Omega = -\frac{\varkappa}{2}+XH\varkappa_X$ extends continuously to $X = 0$.

Next we express the velocities in terms of $\widehat U$ and $\mathbf{z}$. We set
$$
\begin{aligned}
&\mathbf{n}_i: = tl\,Z_iv_i  +  R_i\nu_i+S_ie_3,\qquad H_0: = \mathbf{n}_1-\mathbf{n}_0-\sqrt\tau\,ls\sum_{i = 0}^{1}b_i\widehat U_i,\\
&I_-: = \tfrac12\sqrt\tau\,ls\,\eta\cdot(\widehat U_1-\widehat U_0)-l(Z_0+Z_1),\\
&I_  +  : = \tfrac12\sqrt\tau\,ls\,\eta\cdot(\widehat U_1+\widehat U_0)-Cl(Z_1-Z_0)+\tfrac{33}{20}\,b_  +  \dot X,\qquad\dot X = \sqrt\tau\,tl\,Xh\,\bigl(\widehat U_1^{1}-\widehat U_0^{1}\bigr),
\end{aligned}
$$
and $Y_-: = Y_1-Y_0$, $Y_+: = Y_1+Y_0$. Then
\begin{equation}\label{eq: Y}
\begin{aligned}
Y_-& = AB\,(H_0)_1  +  B^{2}I_-,&\qquad Y_+& = \frac{MN}{c}(H_0)_2+\frac{N^{2}}{C}I_  +  ,\\
\dot\eta_1& = B^{2}(H_0)_1-AB\,I_-,&\qquad\dot\eta_2& = N^{2}(H_0)_2-\frac{MN}{c}I_+,
\end{aligned}
\end{equation}
and $\dot\eta_3 = (H_0)_3$, where the subscripts $1,2,3$ denote components. To verify this, we substitute \eqref{eq: noise} and \eqref{eq: b dot} into the formula for $\dot\eta$ in \eqref{eq: velocities}. Since $\sqrt a-\lambda l = tl$ and $\lambda\sqrt\beta = \sqrt\tau\,l$, we get
$$
\dot\eta = H_0-\lambda(Y_-w_-+Y_  +  w_+).
$$
Differentiating the two identities \eqref{eq: constraints} along the variation, with $\dot w_\mp = \frac12(U_1\mp U_0)$ and $\dot C = -\frac{33}{20}\dot X$, gives
$$
(1+\lambda^{2}X)\,Y_- = \lambda s\,(H_0)_1  +  I_-\qquad\text{and}\qquad(C+\lambda^{2}H)\,Y_+ = \lambda h\,(H_0)_2  +  I_+,
$$
and \eqref{eq: Y} follows from \eqref{eq: ABMN}. In particular, no negative power of $t$ remains. Hence $\dot X$, $\dot b_- = l(Z_0+Z_1)  +  Y_-$, $\dot b_+ = l(Z_1-Z_0)+Y_  +  $, and $\dot\eta$ are linear functions of $(\sqrt\tau\,\widehat U,\mathbf{z})$ whose coefficients are independent of $\tau$. Consequently, there exist matrices $\mc{T}$, $\mc{L}$, and $\mc{J}$ of sizes $4\times4$, $4\times6$, and $6\times6$, independent of $\tau$, such that
$$
\mc{H}+2\sqrt\tau\,ls\sum_{i = 0}^{1}\widehat U_i\cdot\bigl(\mu_i\dot\eta+Y_i\ell\bigr) = \tau\,\mc{T}[\widehat U]  +  2\sqrt\tau\,\widehat U\cdot\mc{L}\mathbf{z}+\mc{J}[\mathbf{z}],
$$
where $Y_i = \frac12(Y_+-\epsilon_iY_-)$. The left-hand side is the part of \eqref{eq: cancellation} involving the displacement, divided by $\beta$. We define
$$
\mc{R}(\tau): = \mc{R}_{\mathrm{ang}}(\tau)  +  \tau\,\mc{T},\qquad J: = \mc{J}:\Sigma\qquad\text{and}\qquad J_1: = 2t^{2}\sum_{i = 0}^{1}\bigl(F_{b_i}^{2}+l^{2}|\Pi_i\ell|^{2}\bigr).
$$
The quantity $J_1$ gives the third term in \eqref{eq: cancellation}, because \eqref{eq: marginals} and \eqref{eq: F b} yield
$$
2\beta\sum_{i = 0}^{1}\E \,(\ell\cdot\xi_i)^{2} = 2\beta\sum_{i = 0}^{1}\bigl(a(\ell\cdot v_i)^{2}+|\Pi_i\ell|^{2}\bigr) = \tau J_1.
$$
In total, the contribution of the entries with both indices in $V_3$ to the right-hand side of \eqref{eq: cancellation}, divided by $\beta$, equals
\begin{equation}\label{eq: in-plane total}
\E  \Bigl\{\mc{R}(\tau)[\widehat U]  +  2\sqrt\tau\,\widehat U\cdot\mc{L}\mathbf{z}\Bigr\}+J-\tau J_1.
\end{equation}
The matrix $\mc{R}(\tau)$ is a quadratic polynomial in $\tau$, since $\varkappa$, $\Omega$, $E_\varkappa$, and $\beta$ are affine in $\tau$, and by \eqref{eq: sG} only the squares in \eqref{eq: R ang} yield a second order term. Let $\mc{R}_2$ denote the coefficient of $\tau^{2}$ in $\mc{R}(\tau)$. Then
$$
\mc{R}_2[\widehat U] = \tfrac12s^{2}t^{2}\sum_{i = 0}^{1}\bigl(g_i\cdot\widehat U_i\bigr)^{2}\geq0,
$$
and we will use the lower bound
\begin{equation}\label{eq: R star}
\mc{R}(\tau)\geq\mc{R}_*(\tau): = \mc{R}(\tau)-(1-\tau)^{2}\mc{R}_2 = (1-\tau)(\mc{R}(0)-\mc{R}_2)+\tau\,\mc{R}(1),
\end{equation}
which is affine in $\tau$ and becomes an equality at $\tau = 1$.

We now use the constraint \eqref{eq: first order large}. By \eqref{eq: q large}, it reads
\begin{equation}\label{eq: free}
T_iv_i = T_iG_i-2\epsilon_i\beta\,\ell.
\end{equation}
Since $G_i$ is orthogonal to $v_i$, this determines the entries of $T_i$ involving $v_i$ in terms of those of the block $\Pi_iT_i\Pi_i$, while the latter block is free. For the entries of this block with both indices in $V_3$ we use the following parameterization. Set
\begin{equation}\label{eq: varpi}
d: = \frac{t}{h^{3}  +  st}\qquad\text{and}\qquad\varsigma_i = (\varsigma_i^{1},\varsigma_i^{2}): = \frac{2l}{k}\bigl(\ell\cdot\nu_i,\ell\cdot e_3\bigr),
\end{equation}
and write the matrix of $\Pi_iT_i\Pi_i$ in the basis $(\nu_i,e_3)$, divided by $s\sqrt{\tau\beta}$, as
$$
\begin{pmatrix}d(s\sigma_{i1}+\varsigma_i^{1})&d(s\sigma_{i2}+\varsigma_i^{2})\\ d(s\sigma_{i2}  +  \varsigma_i^{2})&\sigma_{i3}\end{pmatrix}
$$
with $\sigma_i = (\sigma_{i1},\sigma_{i2},\sigma_{i3})\in\mathbb{R} ^{3}$. Because $s$, $t$, and $k$ are positive, every symmetric $2\times2$ matrix has this form for a unique $\sigma_i$. The shift $\varsigma_i$ is chosen so that the factor $\frac1s$ in \eqref{eq: free} is removed. Under \eqref{eq: noise} we then have $\widehat U_i = \sqrt\tau\,\check U_i$ with
$$
\begin{pmatrix}\check U_i^{1}\\ \check U_i^{2}\end{pmatrix} = \begin{pmatrix}\Lambda_i^{1}&d(s\sigma_{i1}+\varsigma_i^{1})&d(s\sigma_{i2}+\varsigma_i^{2})\\ \Lambda_i^{2}&d(s\sigma_{i2}  +  \varsigma_i^{2})&\sigma_{i3}\end{pmatrix}\mathbf{z}_i,
$$
where
\begin{equation}\label{eq: Lambda}
\begin{aligned}
\Lambda_i&: = \frac1l\bigl(\epsilon_i(1-sd)k+\tau sd\,g_i^{1}\bigr),\\
\Lambda_i^{1}&: = \Lambda_i\sigma_{i1}+\frac{d}{l}\bigl(\tau g_i^{1}-\epsilon_ik\bigr)\varsigma_i^{1}  +  \frac{\tau d\,g_i^{2}}{l}\bigl(s\sigma_{i2}+\varsigma_i^{2}\bigr),\\
\Lambda_i^{2}&: = \Lambda_i\sigma_{i2}+\frac{d}{l}\bigl(\tau g_i^{1}-\epsilon_ik\bigr)\varsigma_i^{2}  +  \frac{\tau g_i^{2}}{l}\sigma_{i3}.
\end{aligned}
\end{equation}
By \eqref{eq: free}, \eqref{eq: sG}, and $\sqrt a = \frac{1}{tl}$, the coefficient vector of $Z_i$ in $(\check U_i^{1},\check U_i^{2})$ is
$$
\frac{1}{tl}\begin{pmatrix}d(s\sigma_{i1}+\varsigma_i^{1})&d(s\sigma_{i2}+\varsigma_i^{2})\\ d(s\sigma_{i2}  +  \varsigma_i^{2})&\sigma_{i3}\end{pmatrix}\begin{pmatrix}\epsilon_i\dfrac{h^{3}k}{s}+\tau t\,g_i^{1}\\[2mm] \tau t\,g_i^{2}\end{pmatrix}-\frac{2\epsilon_i}{s}\begin{pmatrix}\ell\cdot\nu_i\\ \ell\cdot e_3\end{pmatrix},
$$
and \eqref{eq: Lambda} follows from the identity $\frac{d h^{3}}{t} = 1-sd$. In particular, the vector $\check U: = (\check U_0^{1},\check U_0^{2},\check U_1^{1},\check U_1^{2})$ is affine in the parameter $\sigma: = (\sigma_0,\sigma_1)\in\mathbb{R}^{6}$ and affine in $\tau$.

We substitute $\widehat U = \sqrt\tau\,\check U$ into \eqref{eq: in-plane total} and divide by $\tau$. When $J>0$, \eqref{eq: R star} and the inequality $\frac1\tau\geq2-\tau$ bound the result from below by
$$
Q(\tau)\bigl[(1,\sigma)\bigr]: = \E \Bigl\{\mc{R}_*(\tau)[\check U]+2\,\check U\cdot\mc{L}\mathbf{z}\Bigr\}  +  (2-\tau)J-J_1.
$$
This defines a symmetric $7\times7$ matrix $Q(\tau)$ whose entries are polynomials in $\tau$ of degree at most three. The difference between the two expressions is
$$
(1-\tau)^{2}\Bigl(\E  \,\mc{R}_2[\check U]+\frac{J}{\tau}\Bigr)\geq0,
$$
which vanishes at $\tau = 1$.

It remains to treat the entries of $T_0$ and $T_1$ with at least one index in $V_3^\perp$, which appear only when $n>3$. Let $\zeta$ be a unit vector in $V_3^\perp$, and consider the components $U_i\cdot\zeta$ in \eqref{eq: cancellation}. Since $G_i$, $\eta$, and $\ell$ lie in $V_3$, these components do not enter $\dot X$, $\dot b_-$, and $\dot b_+$, they add $-\lambda\sum_ib_i\,U_i\cdot\zeta$ to $\dot\eta\cdot\zeta$, and the second derivative of $F$ with respect to this component of $\eta$ is $2\varphi_3$, with no mixed derivatives. Thus the components $(U_0\cdot\zeta,U_1\cdot\zeta)$ enter \eqref{eq: cancellation} through the quadratic form with matrix
$$
\mc{E}(\tau): = E_\varkappa  +  \beta\begin{pmatrix}\delta_0&0\\0&\delta_1\end{pmatrix}+\tau l^{2}\bigl(2\varphi_3\,b\otimes b-b\otimes\mu-\mu\otimes b\bigr)
$$
with $b: = (b_0,b_1)$ and $\mu: = (\mu_0,\mu_1)$, which is affine in $\tau$, and there are no cross terms with components in $V_3$. We set
\begin{equation}\label{eq: E hat large}
E(\tau): = X\,\mc{E}(\tau)\qquad\text{and}\qquad\widehat E(\tau): = \begin{pmatrix}1&1\\s&-s\end{pmatrix}\mc{E}(\tau)\begin{pmatrix}1&s\\1&-s\end{pmatrix}.
\end{equation}
Both matrices extend continuously to $s = 0$. For instance, the diagonal entries of the contribution of $E_\varkappa$ to $\widehat E(\tau)$ are $1-\varkappa$ and $X+H\varkappa$, while the off-diagonal entries vanish.

The entries of $T_i$ with both indices in $V_3^\perp$ give a contribution to \eqref{eq: cancellation} equal to the contraction of $\mc{E}(\tau)$ with a Gram matrix, as in the proof of Lemma \ref{lem: orthogonal}. This contribution is nonnegative when $\widehat E(\tau)\geq0$. For entries with one index in $V_3^\perp$, let $\zeta$ be as above and write the two entries of $T_i$ connecting $\zeta$ to $\nu_i$ and to $e_3$, divided by $s\sqrt{\tau\beta}$, as $(sd\,r_i^{1},r_i^{2})$ with $r_i = (r_i^{1},r_i^{2})\in\mathbb{R} ^{2}$. Since $\ell\cdot\zeta = 0$, the entry connecting $\zeta$ to $v_i$ is determined by \eqref{eq: free} without a shift. As in Section \ref{sec: intermediate}, these entries enter in two ways. Under the random vectors \eqref{eq: noise}, the component of $U_i$ along $\zeta$ is $s\sqrt{\tau\beta}\,\check W_i$ with
$$
\check W_i: = \Bigl(\Lambda_ir_i^{1}  +  \frac{\tau g_i^{2}}{l}r_i^{2}\Bigr)Z_i+sd\,r_i^{1}R_i+r_i^{2}S_i,
$$
and under the common component of $\xi_0$ and $\xi_1$ along $\zeta$, which has unit variance, the vectors $\widehat U_i$ equal $\sqrt\tau$ times this component times the entries of
$$
\check B: = \bigl(sd\,r_0^{1},r_0^{2},sd\,r_1^{1},r_1^{2}\bigr).
$$
In the second case there is no displacement and no contribution from $\mathbf{z}$, so only the first term of \eqref{eq: in-plane total} appears. The two contributions are uncorrelated with each other and with the terms treated earlier. After dividing by $\beta\tau$ and applying \eqref{eq: R star}, their sum is bounded from below by
$$
O(\tau)[r]: = \E \,E(\tau)\bigl[(\check W_0,\check W_1)\bigr]  +  \mc{R}_*(\tau)[\check B],\qquad r: = (r_0,r_1)\in\mathbb{R}^{4}.
$$
This defines a symmetric $4\times4$ matrix $O(\tau)$ whose entries are polynomials in $\tau$ of degree at most three.

The dependence on $\tau\in[0,1]$ is controlled via Bernstein coefficients. For a matrix polynomial $\mathbf{M}(\tau)$ of degree at most three, we write
\begin{equation}\label{eq: Bernstein cubic}
\mathbf{M}(\tau) = \sum_{m = 0}^{3}\binom3m\tau^{m}(1-\tau)^{3-m}\,\mathbf{M}_{[m]}.
\end{equation}
The weights are nonnegative and sum to one. Thus $\mathbf{M}(\tau)$ is positive definite for every $\tau\in[0,1]$ if the four matrices $\mathbf{M}_{[m]}$ are positive definite. The first and last coefficients are $\mathbf{M}_{[0]} = \mathbf{M}(0)$ and $\mathbf{M}_{[3]} = \mathbf{M}(1)$. The next proposition reduces the Liouville property for $p\geq14$ to matrix inequalities in $(t,s,\omega,\tau)$.

\begin{proposition}\label{prop: criterion large}
Let $p\geq14$ and $\tau_0\geq1$, and let $k_0,k_1,k_2$ and $\mc{P}$ be as above, satisfying \eqref{eq: k positive}. Assume that for every $s\in(0,1]$, every unit vector $\omega$ with nonnegative components, and every $\tau\in(0,\tau_0]$, there exists a real $3\times3$ matrix $\Gamma$ such that, with $t = (p-2)^{-\frac12}$, $h = \sqrt{1-s^{2}}$, and \eqref{eq: sphere},
\begin{equation}\label{eq: tests large}
\Sigma\geq0,\qquad J>0,\qquad\widehat E(\tau)\geq0,\qquad Q(\tau)>0\qquad\text{and}\qquad O(\tau)\geq0.
\end{equation}
Then, for every $n\geq2$, the Liouville property $\mathrm{(L}_\gamma\mathrm{)}$ holds in $\mathbb{R} ^{n}$ for the exponent $p$ with $\gamma = \min\bigl\{\frac{\tau_0}{p-1},\frac12\bigr\}$.
\end{proposition}
\begin{proof}
Suppose that $\mathrm{(L}_\gamma\mathrm{)}$ fails. Then $\mc{C}_\beta$ contains a non-affine function for some $\beta\leq\gamma<\kappa(0)$, and we obtain a maximizing pair as described after \eqref{eq: objective large}, with $s>0$ and $\tau = a\beta\in(0,\tau_0]$. We choose $\Gamma$ as in the assumption. By the preceding discussion, the right-hand side of \eqref{eq: cancellation}, divided by $\beta\tau$, is bounded from below by the sum of $Q(\tau)[(1,\sigma)]$, the terms $O(\tau)[r]$ for the vectors $\zeta$ in an orthonormal basis of $V_3^\perp$, and a nonnegative contribution from the entries with both indices in $V_3^\perp$. Since $(1,\sigma)$ is nonzero, this sum is positive, contradicting Lemma \ref{lem: cancellation}.
\end{proof}

The assumptions of Proposition \ref{prop: criterion large} for $\tau_0=1$ are verified with computer assistance, simultaneously for all $t\in(0,\frac{19}{64}]$. This interval contains $(0,\frac{1}{\sqrt{12}}]$ because $12\cdot19^2>64^2$. For $t\geq\frac{1}{32}$ we use $t$ itself as a coordinate, together with rational parametrizations of $(s,h)$ and of $\omega$. Near $t=0$ the functions \eqref{eq: ABMN} and \eqref{eq: varpi} are not continuous at the points with $s=0$ or $h=0$, and we resolve them by six coordinate charts, in which a ratio such as $\frac ts$ or $\frac{t}{h^2}$ serves as a coordinate. In these charts all entries of the matrices in \eqref{eq: tests large} extend continuously to $t=0$. The charts and the verification are described in Appendix \ref{app: verification}.

\begin{lemma}\label{lem: verification large}
For each of the three intervals $(0,\frac{1}{32}]$, $[\frac{1}{32},\frac{15}{128}]$ and $[\frac{15}{128},\frac{19}{64}]$ of $t$ let $k_0$, $k_1$, $k_2$ and $\mc{P}$ be given by the corresponding profile of Table \ref{table: profiles}. Then \eqref{eq: k positive} holds, and the set of all $(t,s,\omega)$ with $t$ in the interval, $s\in[0,1]$ and $\omega$ a unit vector with nonnegative components is covered by the images of finitely many closed boxes $K$ under the coordinate charts of Appendix \ref{app: verification}, with a real $3\times3$ matrix $\Gamma_K$ for each box, such that the following holds. The functions $J$ and the entries of $\widehat E(\tau)$, $Q(\tau)$ and $O(\tau)$, formed with $\Gamma=\Gamma_K$, extend continuously to $K$, and at every point of $K$ we have
$$
\begin{aligned}
&\begin{pmatrix}I&\Gamma_K\\ \Gamma_K^\top&I\end{pmatrix}>0,\qquad J>0,\qquad\widehat E(0)>0,\qquad\widehat E(1)>0,\\
&Q_{[m]}>0\qquad\text{and}\qquad O_{[m]}>0
\end{aligned}
$$
for $m\in\{0,1,2,3\}$.
\end{lemma}

\begin{proof}[Proof of Theorem \ref{thm: large}]
By Lemma \ref{lem: verification large} and \eqref{eq: Bernstein cubic}, and since $\widehat E(\tau)$ is affine in $\tau$, the assumptions of Proposition \ref{prop: criterion large} hold with $\tau_0=1$ for every $p\geq14$. To pass to some $\tau_0>1$ we argue as in the proof of Theorem \ref{thm: intermediate}. On each of the finitely many compact boxes $K$ the entries of $\widehat E(\tau)$, $Q(\tau)$ and $O(\tau)$ are polynomials in $\tau$ whose coefficients are continuous functions on $K$, and $\widehat E(1)$, $Q(1)=Q_{[3]}$ and $O(1)=O_{[3]}$ are positive definite on $K$. Hence there is $c_3>0$ such that these three matrices remain positive definite on every box for $1\leq\tau\leq1+c_3$, with the same matrices $\Gamma_K$, while $\Sigma$ and $J$ do not depend on $\tau$. The inequalities \eqref{eq: R star} and $\frac1\tau\geq2-\tau$, on which the definitions of $Q(\tau)$ and $O(\tau)$ are based, hold for every $\tau>0$. Thus the assumptions of Proposition \ref{prop: criterion large} hold with $\tau_0=1+c_3$ for every $p\geq14$. We may assume that $c_3\leq1$, so that $\frac{1+c_3}{p-1}\leq\frac{2}{13}<\frac12$, and the theorem follows.
\end{proof}

\section{\bf Proofs of the main results}\label{sec: proofs}
We combine the reduction in Section \ref{sec: reduction} with the three Liouville theorems. Let $c_1$, $c_2$, and $c_3$ be the absolute constants from Theorems \ref{thm: gaussian}, \ref{thm: intermediate}, and \ref{thm: large}, respectively. For $p>2$ we define
$$
c_0: = \tfrac12\min\{c_1,c_2,c_3\},\qquad
\gamma_p: = \frac{1  +  2c_0\min\{p-2,1\}}{p-1}.
$$
Since $2c_0\min\{p-2,1\}\leq\min\{c_1(p-2),c_2,c_3\}$, each theorem yields the Liouville property with an exponent at least $\gamma_p$ in the corresponding range of $p$. By Definition \ref{def: Liouville property}, this property passes to smaller positive exponents. Hence $\mathrm{(L}_{\gamma_p}\mathrm{)}$ holds in $\mathbb{R}^{n}$ for all $n\geq2$ and all $p>2$. Because $0<2c_0\leq c_1<1$, we obtain
\begin{equation}\label{eq: gamma p}
\alpha_*(p)<\gamma_p<1,
\end{equation}
where $\alpha_*(p)$ is given by \eqref{eq: alpha star} for the above choice of $c_0$.

\begin{proof}[Proof of Theorem \ref{thm: main A}]
Applying Corollary \ref{cor: estimates} \ref{item: homogeneous estimate} with $\gamma = \gamma_p$, we see that \eqref{eq: main estimate} holds for $\alpha = \gamma_p$, while $\gamma_p\in(\alpha_*(p),1)$ follows from \eqref{eq: gamma p}.
\end{proof}

\begin{proof}[Proof of Corollary \ref{cor: Liouville}]
This follows from Corollary \ref{cor: estimates} \ref{item: growth} with $\gamma = \gamma_p$ and $\sigma = \alpha_*(p)$, which is admissible by \eqref{eq: gamma p}.
\end{proof}

\begin{proof}[Proof of Theorems \ref{thm: conjecture} and \ref{thm: main B}]
Since $0<\alpha_q\leq\frac{1}{p-1}<\gamma_p$, the property $\mathrm{(L}_{\alpha_q}\mathrm{)}$ holds in $\mathbb{R} ^{n}$ for the exponent $p$, and \eqref{eq: gamma q} is satisfied with equality for $\gamma = \alpha_q$. Thus Corollary \ref{cor: estimates} \ref{item: inhomogeneous estimate} applies with $\gamma = \alpha_q$. Because
$$
R^{-\alpha_q}\Bigl(R^{1-\frac nq}\|f\|_{L^{q}(B_{4R}(x_0))}\Bigr)^{\frac{1}{p-1}} = \|f\|_{L^{q}(B_{4R}(x_0))}^{\frac{1}{p-1}},
$$
the estimate \eqref{eq: inhomogeneous estimate} reduces to \eqref{eq: main estimate B}. Each point of $\Omega$ is the center of a ball $B_{4R}(x_0)\subset\subset\Omega$ on which $u\in W^{1,p}$ and $f\in L^{q}$. By a standard covering argument, $[Du]_{C^{0,\alpha_q}(B)}$ is finite for every ball $B\subset\subset\Omega$, which means that $u\in C^{1,\alpha_q}_{\loc}(\Omega)$. This completes the proof of Theorem~\ref{thm: main B}. Taking $q = \infty$ gives the local regularity stated in Theorem~\ref{thm: conjecture}, since $\alpha_\infty = \frac{1}{p-1}$. Combining \eqref{eq: main estimate} with the gradient bound of Lemma~\ref{lem: classical estimate} yields the full $C^{1,\alpha}(\overline{B}_{1/2})$ estimate for bounded $p$-harmonic functions in $B_1$. Since $\alpha>\frac{1}{p-1}$, the norm estimate of Theorem~\ref{thm: conjecture} follows from \cite[Theorem A]{LL26}.
\end{proof}

\appendix
\section{\bf Computer-assisted verification}\label{app: verification}
This appendix contains the proofs of Lemmas \ref{lem: verification intermediate} and \ref{lem: verification large}, and it describes the numerical evaluation behind the tables of Section \ref{sec: gaussian}. We first explain the logical status of the computations. The two lemmas assert that finitely many explicit continuous functions, the entries of certain symmetric matrices, satisfy strict matrix inequalities on a compact set of parameters. Each lemma comes with data, which consist of polynomials with rational coefficients and of a finite covering of the parameter set by boxes with dyadic endpoints, each box carrying a $3\times3$ matrix with dyadic entries. We found the data by numerical optimization in floating-point arithmetic. The proof relies on an independent verification of these data. It is carried out by a program which uses only integer arithmetic, with rounding errors that are bounded rigorously at every step, and it rests on three points, which are discussed in Subsections \ref{subsec: enclosures} and \ref{subsec: certificates}.
\begin{enumerate}[label=\textup{(\roman*)}]
\item On each box, every function that occurs is enclosed between explicit polynomials. The enclosures are obtained by rules for sums, products, quotients and square roots whose validity is proved below.
\item A symmetric matrix of enclosures is certified to be positive definite on the whole box by a test which is also proved below. The test is one-sided. It may fail for a positive definite matrix, in which case the box is rejected, but it cannot succeed for a matrix that is not positive definite at some point of the box.
\item The boxes are the leaves of binary trees obtained by repeated bisection of the full parameter set, and the program checks that each tree is complete. Hence the closed boxes cover the parameter set, including their common faces.
\end{enumerate}
All inequalities are tested in their strict form on closed boxes, which is what the stability arguments in the proofs of Theorems \ref{thm: intermediate} and \ref{thm: large} require. The programs and the data are contained in the verification package which accompanies this paper, and Subsection \ref{subsec: results} explains how the verification is reproduced.

\subsection{Enclosures and the positivity test}\label{subsec: enclosures}
We fix the denominator $b:=2^{44}$. A box is a product
$$
K=\prod_{i=1}^4[c_i-r_i,c_i+r_i],
$$
where $bc_i$ and $br_i$ are integers, and its points are written as $x_i=c_i+r_it_i$ with $t=(t_1,\dots,t_4)\in[-1,1]^4$. An enclosure of a real function $f$ on $K$ consists of integers $u_\lambda$, indexed by the $35$ multi-indices $\lambda$ of length $|\lambda|\leq3$ in four variables, and of an integer $\rho\geq0$ such that
$$
\Bigl|\,b\,f(x)-\sum_{|\lambda|\leq3}u_\lambda t^\lambda\Bigr|\leq\rho\quad\text{for all }t\in[-1,1]^4.
$$
The number $\rho+\sum_\lambda|u_\lambda|$ is called the mass of the enclosure. It bounds $b|f|$ on $K$. The coordinate functions $x_i$ have the exact enclosures $bc_i+br_it_i$ with $\rho=0$. A rational constant $\frac nd$ is enclosed by the integer obtained from $\frac{nb}{d}$ by truncation toward zero, with $\rho=0$ if the division is exact and $\rho=1$ otherwise. Enclosures of sums and of integer multiples are obtained by adding or multiplying the coefficients and the numbers $\rho$. The remaining operations are as follows.

Let $(u_\lambda,\rho)$ and $(v_\lambda,\rho')$ be enclosures of $f$ and $g$, and let $U_j$ and $V_j$ be the sums of $|u_\lambda|$ and $|v_\lambda|$ over $|\lambda|=j$. For the product $fg$ we form the coefficients
$$
w_\lambda=\sum_{\mu+\mu'=\lambda}u_\mu v_{\mu'}\quad\text{for }|\lambda|\leq3
$$
and take the integers $z_\lambda$ nearest to $\frac{w_\lambda}{b}$. Then $(z_\lambda,\rho'')$ is an enclosure of $fg$ with
$$
\rho'':=18+\Bigl\lceil\frac1b\Bigl(\rho\Bigl(\rho'+\sum_{j=0}^3V_j\Bigr)+\sum_{i=0}^3U_i\Bigl(\rho'+\sum_{j>3-i}V_j\Bigr)\Bigr)\Bigr\rceil.
$$
Every monomial is bounded by one on $[-1,1]^4$. The rounding of the $35$ coefficients costs at most $\frac{35}{2}$, the products of $\sum u_\lambda t^\lambda$ with the error of $g$ and with the omitted terms of degree larger than three and the error of $f$ times $bg$ are bounded by
$$
\frac1b\sum_{i=0}^3U_i\Bigl(\rho'+\sum_{j>3-i}V_j\Bigr)\qquad\text{and}\qquad\frac1b\,\rho\Bigl(\rho'+\sum_{j=0}^3V_j\Bigr),
$$
respectively.

For the reciprocal of $f$ we require that the number
$$
D:=|u_0|-\rho-\sum_{\lambda\neq0}|u_\lambda|
$$
is positive, so that $b|f|\geq D$ on $K$. Let $(v_\lambda)$ be any integer coefficients, regarded as an enclosure with $\rho'=0$ of the polynomial $g:=\frac1b\sum v_\lambda t^\lambda$, and let $m$ be the mass of the enclosure of $1-fg$ obtained by the preceding rules. Then
$$
\Bigl|\frac1f-g\Bigr|=\frac{|1-fg|}{|f|}\leq\frac mD,
$$
so that $(v_\lambda,\lceil\frac{bm}{D}\rceil)$ is an enclosure of $\frac1f$. The program takes for $(v_\lambda)$ the formal reciprocal of $\sum u_\lambda t^\lambda$ up to degree three, but the validity of the enclosure does not depend on this choice. The square root of a function with a positive lower bound is treated in the same way. If $(v_\lambda)$ is a candidate with a positive integer lower bound $D$ for $bg$ and $m$ is the mass of the enclosure of $f-g^2$, then $|\sqrt f-g|=\frac{|f-g^2|}{\sqrt f+g}\leq\frac mD$. Quotients are formed as products with reciprocals.

We now describe the positivity test. Let $(f_{ij})$ be a symmetric matrix of functions on $K$, of order $N\leq7$, with enclosures $(u^{ij}_\lambda,\rho_{ij})$.

\begin{lemma}\label{lem: positivity test}
The matrix $(f_{ij}(x))$ is positive definite for every $x\in K$ if the following three steps succeed.
\begin{enumerate}[label=\textup{(\roman*)}]
\item In each polynomial $\sum_\lambda u^{ij}_\lambda t^\lambda$ every factor $t_k^2$ is replaced by $\frac12$ and every factor $t_k^3$ by $\frac34t_k$. This gives polynomials $p_{ij}$ which are affine in each variable. Let $e_{ij}$ be the sum of $\rho_{ij}$, of $\frac12|u^{ij}_\lambda|$ over the monomials containing a square, and of $\frac14|u^{ij}_\lambda|$ over the monomials containing a cube.
\item Positive numbers $\omega_1,\dots,\omega_N$ are chosen, and the symmetric matrix
$$
P(t):=\bigl(p_{ij}(t)\bigr)-\diag\Bigl(\sum_{j=1}^Ne_{ij}\frac{\omega_j}{\omega_i}\Bigr)_{i=1,\dots,N}
$$
is formed at the $16$ vertices $t\in\{-1,1\}^4$.
\item At each vertex, the matrix $4P(t)=:(a_{jl})$ passes the following elimination. For $i=1,\dots,N$ the current diagonal entry $a_{ii}$ is required to be positive, the current entries in the positions $j,l>i$ are replaced by $a_{jl}-q_{jl}$, where $q_{jl}$ is the number $\frac{a_{ji}a_{li}}{a_{ii}}$ rounded toward zero, and $N-i$ is subtracted from each diagonal entry in the positions $j>i$.
\end{enumerate}
\end{lemma}
\begin{proof}
On $[-1,1]$ we have $|t_k^2-\frac12|\leq\frac12$ and $|t_k^3-\frac34t_k|\leq\frac14$, and a monomial of degree at most three contains at most one square or cube. Hence $|bf_{ij}-p_{ij}|\leq e_{ij}$ on $K$. For every vector $\xi$ we have $2|\xi_i\xi_j|\leq\frac{\omega_j}{\omega_i}\xi_i^2+\frac{\omega_i}{\omega_j}\xi_j^2$, and therefore the matrix $(bf_{ij})$ is bounded from below, in the order of symmetric matrices, by $P(t)$. The entries of $P$ are affine in each variable, so that $P(t)$ is a convex combination of its values at the $16$ vertices, and it suffices to show that these values, or their multiples by four, are positive definite. A symmetric matrix with a positive entry in the first diagonal position is positive definite if and only if its Schur complement with respect to this entry is positive definite. The rounding in the third step changes each entry of the Schur complement by less than one, and a symmetric matrix of order $N-i$ whose entries are smaller than one in absolute value is bounded from below by $-(N-i)$ times the identity. Hence the matrix produced by an elimination step is a lower bound for the Schur complement, and the claim follows by induction on $N$.
\end{proof}

The factor four in the third step makes the entries of the matrix integers. In the program the correction terms in the second step are rounded upward, and the weights $\omega_i$ are integers computed from the central values of the diagonal entries. Products are formed with signed integers of $128$ bits. The program checks that the mass of every enclosure is at most $2^{60}$, so that the products in the arithmetic of the enclosures stay below $2^{120}$, and that the entries in the elimination stay below $2^{62}$, so that their products stay below $2^{124}$. A violation of one of these bounds, a nonpositive number $D$ in a reciprocal or a square root, and a failure of the test of Lemma \ref{lem: positivity test} all lead to the rejection of the box. A scalar function with the enclosure $(u_\lambda,\rho)$ is certified to be positive if
$$
u_0>\rho+\sum_{\lambda\neq0}|u_\lambda|.
$$

\subsection{Certificates and coverings}\label{subsec: certificates}
The coverings are stored as binary trees. A tree is a sequence of bytes in preorder. A byte with value $k\in\{1,2,3,4\}$ stands for an inner node at which the current box is bisected in the coordinate $x_k$, and it is followed by the subtree of the lower half and then by the subtree of the upper half. A byte with value $0$ stands for a leaf. It is followed by nine signed integers of $32$ bits, stored with the least significant byte first, which are the entries of $2^{30}S_K$ or $2^{30}\Gamma_K$ in row order. For the trees of Section \ref{sec: large} a byte with value $5$ stands for a box which is excluded because it lies outside the region of its chart, as explained in Subsection \ref{subsec: data large}.

The verifying program starts from the root box, which has dyadic endpoints, and reads the tree. Bisections of dyadic boxes are exact. The program requires that both subtrees of every inner node are present, that the file ends with the tree, and that the number of nodes is twice the number of leaves and excluded boxes minus one. By induction over the tree, the closed boxes of the leaves and the excluded boxes cover the root box. At each leaf the program forms the enclosures of all quantities of the corresponding lemma on the box, with the matrix read from the leaf, and applies the positivity tests. In the program for Section \ref{sec: intermediate}, a leaf at which a test is inconclusive is bisected further, up to eight times and cyclically in the four coordinates, with the same matrix $S_K$, and all sub-boxes have to pass. These finer boxes are then the boxes of Lemma \ref{lem: verification intermediate}. In the program for Section \ref{sec: large} an inconclusive leaf is a failure. The program reports success only if every leaf passes.

\subsection{Data and formulas for Section \ref{sec: intermediate}}\label{subsec: data intermediate}
The $23$ intervals $[a_-,a_+]$ are listed in Table \ref{table: intervals}. For each interval the package contains the coefficients of the polynomial $\psi_0(X)+\psi_1(X,Y,Z)$, which are integer multiples of $10^{-6}$, and two trees, one for each of the endpoints $a=a_-$ and $a=a_+$. A monomial $X^iY^jZ^k$ belongs to $\psi_0$ if $j=k=0$ and to $\psi_1$ otherwise, and the program checks that $i+j\geq1$ for every monomial. The root box of each tree is $[0,1]^4$ in the coordinates $(x_1,x_2,x_3,x_4)$ of Lemma \ref{lem: verification intermediate}. The table also gives the degree and the number of monomials of $\psi_0+\psi_1$ and the numbers of leaves of the two trees.

\begin{table}[ht]
\centering
\caption{The intervals $[a_-,a_+]$ of Section \ref{sec: intermediate}.}\label{table: intervals}
\footnotesize
\begin{tabular}{rcccrrr}
\toprule
&$a_-$&$a_+$&degree&monomials&leaves for $a_-$&leaves for $a_+$\\
\midrule
1 & $\tfrac{63}{50}$ & $\tfrac{129}{100}$ & 4 & 30 & 15{,}802 & 81{,}706\\
2 & $\tfrac{129}{100}$ & $\tfrac{133}{100}$ & 4 & 30 & 13{,}481 & 24{,}586\\
3 & $\tfrac{133}{100}$ & $\tfrac{137}{100}$ & 4 & 30 & 16{,}112 & 69{,}655\\
4 & $\tfrac{137}{100}$ & $\tfrac{71}{50}$ & 4 & 30 & 16{,}759 & 65{,}509\\
5 & $\tfrac{71}{50}$ & $\tfrac{37}{25}$ & 4 & 30 & 16{,}166 & 30{,}957\\
6 & $\tfrac{37}{25}$ & $\tfrac{77}{50}$ & 4 & 30 & 15{,}933 & 24{,}713\\
7 & $\tfrac{77}{50}$ & $\tfrac{161}{100}$ & 4 & 30 & 16{,}787 & 26{,}832\\
8 & $\tfrac{161}{100}$ & $\tfrac{17}{10}$ & 4 & 30 & 17{,}521 & 28{,}813\\
9 & $\tfrac{17}{10}$ & $\tfrac{9}{5}$ & 4 & 30 & 18{,}671 & 31{,}658\\
10 & $\tfrac{9}{5}$ & $\tfrac{19}{10}$ & 4 & 30 & 19{,}843 & 30{,}460\\
11 & $\tfrac{189}{100}$ & $2$ & 4 & 30 & 20{,}637 & 32{,}401\\
12 & $2$ & $\tfrac{109}{50}$ & 4 & 30 & 20{,}290 & 44{,}235\\
13 & $\tfrac{109}{50}$ & $\tfrac{12}{5}$ & 4 & 30 & 22{,}281 & 69{,}429\\
14 & $\tfrac{12}{5}$ & $\tfrac{27}{10}$ & 4 & 30 & 18{,}622 & 54{,}189\\
15 & $\tfrac{27}{10}$ & $\tfrac{31}{10}$ & 4 & 30 & 20{,}053 & 75{,}113\\
16 & $\tfrac{31}{10}$ & $\tfrac{18}{5}$ & 4 & 30 & 20{,}370 & 83{,}656\\
17 & $\tfrac{18}{5}$ & $\tfrac{21}{5}$ & 4 & 30 & 16{,}389 & 80{,}591\\
18 & $\tfrac{21}{5}$ & $5$ & 5 & 50 & 48{,}573 & 160{,}246\\
19 & $5$ & $6$ & 5 & 50 & 50{,}601 & 101{,}938\\
20 & $6$ & $\tfrac{15}{2}$ & 5 & 50 & 55{,}858 & 186{,}185\\
21 & $\tfrac{15}{2}$ & $9$ & 5 & 50 & 79{,}089 & 194{,}572\\
22 & $9$ & $11$ & 6 & 77 & 278{,}398 & 651{,}504\\
23 & $11$ & $13$ & 6 & 77 & 301{,}311 & 603{,}010\\
\bottomrule
\end{tabular}
\end{table}

We now give the formulas by which the matrices of Section \ref{sec: intermediate} are evaluated. We write $v_2:=\theta$ and $\Pi_2:=I-\theta\otimes\theta$, and we use the scalar products $t_{ij}:=v_i\cdot v_j$ for $0\leq i<j\leq2$, with $t_{ji}:=t_{ij}$. Then
$$
X=\tfrac12(1-t_{01}),\qquad m=\tfrac12(t_{12}-t_{02})\qquad\text{and}\qquad z=\tfrac12(t_{12}+t_{02}).
$$
Let $l=(l_{01},l_{02},l_{12})$ and $R$ be the gradient and the Hessian of $\psi$ as a function of $(t_{01},t_{02},t_{12})$, and let $l_{ji}:=l_{ij}$. They are computed from the partial derivatives of $\psi$ with respect to $(X,Y,Z)$ by the chain rule, with $Y=m^2$ and $Z=z^2$. For $i\in\{0,1,2\}$ let $\Theta_i$ be the matrix with three rows, indexed by the pairs $01$, $02$ and $12$, whose row with index $ij$ is $\Pi_iv_j$ and whose row with the index not containing $i$ vanishes. These rows are the derivatives of the scalar products with respect to the variation $b_i$. The derivatives of $\psi$ are
\begin{equation}\label{eq: angular derivatives}
\begin{aligned}
H_i&=\Theta_i^\top l,\\
H_{ij}&=\Theta_i^\top R\,\Theta_j+l_{ij}\Pi_i\Pi_j\quad\text{for }i\neq j,\\
H_{ii}&=\Theta_i^\top R\,\Theta_i-\sum_{j\neq i}l_{ij}\bigl(t_{ij}\Pi_i+v_i\otimes\Pi_iv_j+\Pi_iv_j\otimes v_i\bigr).
\end{aligned}
\end{equation}
They follow from the fact that the direction of $v+b$ is $v+\Pi_vb-\frac12|\Pi_vb|^2v-(v\cdot b)\Pi_vb$ up to terms of third order. The same formulas with $\psi_1$ in place of $\psi$ give $H^1_i$ and $H^1_{ij}$. On a vector $\zeta\in V^\perp$ they give
$$
H_{ij}[\zeta]=l_{ij}|\zeta|^2\quad\text{for }i\neq j\qquad\text{and}\qquad H_{ii}[\zeta]=-\sum_{j\neq i}l_{ij}t_{ij}|\zeta|^2,
$$
which together with \eqref{eq: squares} is \eqref{eq: E}.

The entries of $U_i$ are not bounded as $s\to0$, and the program works with the matrices $W_i:=\diag(1,s,1)\,U_i$, for which $sU_i=\diag(s,1,s)\,W_i$. With
$$
\phi_i:=-\frac{2\epsilon_i(H_i)_2}{(g_i)_1},\qquad\vartheta_i:=\frac{(g_i)_3}{(g_i)_1}\qquad\text{and}\qquad\hat\ell_i:=\frac{\ell}{(g_i)_1},
$$
so that $(g_i)_2=s\phi_i(g_i)_1$ by \eqref{eq: g and ell}, the constraint \eqref{eq: U constraint} and the definition \eqref{eq: free variables} of $\sigma_i=(\sigma_{i1},\sigma_{i2},\sigma_{i3})$ give
$$
\begin{aligned}
(U_i)_{12}&=(\hat\ell_i)_2-\phi_i\sigma_{i1}-\vartheta_i\sigma_{i2},\\
(U_i)_{13}&=(\hat\ell_i)_3-s\phi_i\sigma_{i2}-\vartheta_i\sigma_{i3},\\
(U_i)_{11}&=(\hat\ell_i)_1-s\phi_i(U_i)_{12}-\vartheta_i(U_i)_{13}.
\end{aligned}
$$
Hence the entries of $W_i$ are affine functions of $\sigma_i$ whose coefficients are continuous on every box on which $(g_i)_1$ is positive, including the points with $s=0$. With $D_s:=\diag(s,1,s)$ and
$$
\widetilde B_i:=\begin{pmatrix}h&\epsilon_i&0\\0&0&\epsilon_i\end{pmatrix},\qquad K_{ij}:=\widetilde B_i^\top\widetilde B_j-2\delta_{ij}\,e_1\otimes e_1+4D_sH_{ij}D_s,
$$
the restriction of $B_iU_i$ to $V$ is $\widetilde B_iW_i$, and \eqref{eq: q polynomial} becomes
$$
\begin{aligned}
\mathbf{q}={}&\sum_{i,j=0}^1K_{ij}:\bigl(W_i\Sigma_{ij}W_j^\top\bigr)+4a_-\sum_{i=0}^1H^1_{i2}:\bigl(D_sW_i(\Sigma_{i1}-\Sigma_{i0})\bigr)\\
&+4(a-1)\sum_{i=0}^1\epsilon_i(\Pi_i\ell)\cdot D_sW_iv_i.
\end{aligned}
$$
The matrix $[\mathbf{q}]$ is obtained by inserting the affine expressions for $W_i$ and collecting the coefficients. In the same way, the matrix in brackets in \eqref{eq: O} equals
$$
\diag(1,s,1)\widetilde B_i^\top\widetilde B_j\diag(1,s,1)-2\delta_{ij}\,e_1\otimes e_1+4s^2H_{ij}+4s^2E_{ij}\Sigma_{ij},
$$
where $4s^2E_{ij}$ is regular at $s=0$ by \eqref{eq: E}, and the columns of $N_i$ are $(-s\phi_i,1,0)$ and $(-\vartheta_i,0,1)$. These expressions and \eqref{eq: E hat} are the continuous extensions referred to in Lemma \ref{lem: verification intermediate}.

\begin{proof}[Proof of Lemma \ref{lem: verification intermediate}]
For each of the $46$ trees the program evaluates, on every leaf box $K$ and in this order, the enclosures of $s$, $h$, $c$, $r$, $k$ and $\tau$ in the coordinates of the lemma, of the derivatives of $\psi$ and $\psi_1$, of the vectors $g_i$ and $\ell$ and of the matrices \eqref{eq: angular derivatives}. It certifies that $(g_0)_1$ and $(g_1)_1$ are positive and that the matrix with the diagonal blocks $I$ and the off-diagonal block $S_K$ is positive definite. It then forms $C$ by \eqref{eq: C from S} with $\delta=2^{-44}\lfloor2^{44}\sqrt a\rfloor-1$, which is computed by integer comparisons, and certifies in turn that $\widehat E$ is positive definite, that $L$ is positive, that $\mc{O}$ is positive definite, and that $[\mathbf{q}+(2-\tau)L]$ is positive definite, using the expressions above. All $46$ trees are complete and all leaves pass. The total number of leaves is $3{,}871{,}505$, and at six of them the further bisection described in Subsection \ref{subsec: certificates} was used. The two trees of each interval use the same polynomials, and the intervals cover $[\frac{63}{50},13]$, which the program also checks.
\end{proof}

\subsection{Data and formulas for Section \ref{sec: large}}\label{subsec: data large}
The three sets of data $(k_0,k_1,k_2,\mc{P})$, which we call profiles, are given in Table \ref{table: profiles}. The first profile is used for $t\in[0,\frac{1}{32}]$, the second for $t\in[\frac{1}{32},\frac{15}{128}]$ and the third for $t\in[\frac{15}{128},\frac{19}{64}]$. The polynomial is
$$
\mc{P}(X,W,V)=10^{-7}\sum_{b=0}^1X^b\sum_{1\leq i+j\leq5}p_{bij}W^iV^j,
$$
and $k_0$, $k_1$, $k_2$ are $10^{-7}$ times the integers in the first row of the table. The first assertion of \eqref{eq: k positive} follows from $\frac{3}{4-3X}\geq\frac34$ on $[0,1]$, since the negative numbers among $k_0$, $k_1$ and $k_2$ sum to more than $-\frac12$ in each profile, and the second assertion is read off from the table.

\begin{table}[ht]
\centering
\caption{The three profiles of Section \ref{sec: large}. The entries are the integers $10^7k_0$, $10^7k_1$, $10^7k_2$ and $p_{bij}$.}\label{table: profiles}
\scriptsize
\setlength{\tabcolsep}{2pt}
\begin{tabular}{crrrrrr}
\toprule
&\multicolumn{2}{c}{first profile}&\multicolumn{2}{c}{second profile}&\multicolumn{2}{c}{third profile}\\
\midrule
$10^7(k_0,k_1,k_2)$ & \multicolumn{2}{c}{$(0,0,0)$} & \multicolumn{2}{c}{$(-999242,1136463,-2983052)$} & \multicolumn{2}{c}{$(-1039535,-110406,4651136)$}\\
\midrule
$(i,j)$ & $b=0$ & $b=1$ & $b=0$ & $b=1$ & $b=0$ & $b=1$\\
\midrule
$(1,0)$ & $1275414$ & $-1312925$ & $1079288$ & $-1213164$ & $649166$ & $-965892$\\
$(2,0)$ & $424474$ & $197750$ & $836934$ & $235812$ & $-1109094$ & $5308893$\\
$(3,0)$ & $-1158847$ & $4023147$ & $-1534610$ & $1250798$ & $-5664925$ & $851215$\\
$(4,0)$ & $4151901$ & $-7428776$ & $2003668$ & $-217366$ & $15690761$ & $-15130351$\\
$(5,0)$ & $-3914882$ & $4343149$ & $-1545597$ & $-355165$ & $-9620193$ & $10384452$\\
$(0,1)$ & $2417766$ & $-1758550$ & $2954214$ & $-2770536$ & $2792662$ & $-3337558$\\
$(1,1)$ & $-1986258$ & $-360158$ & $566244$ & $-3830738$ & $-6144162$ & $8429276$\\
$(2,1)$ & $-4604911$ & $4753865$ & $-6887464$ & $5120694$ & $12058775$ & $-25973305$\\
$(3,1)$ & $13612323$ & $-20664663$ & $14521111$ & $-10487759$ & $14695329$ & $-4874741$\\
$(4,1)$ & $-13867155$ & $21861685$ & $-11332431$ & $10132692$ & $-24901760$ & $27730217$\\
$(0,2)$ & $-2033288$ & $3303806$ & $30514$ & $-2810557$ & $-2530251$ & $1690754$\\
$(1,2)$ & $-1664709$ & $9074532$ & $-7883896$ & $23573696$ & $20084146$ & $-19891214$\\
$(2,2)$ & $8331699$ & $-16162540$ & $18775812$ & $-36313665$ & $-23884347$ & $13003496$\\
$(3,2)$ & $-13181430$ & $5367001$ & $-15478540$ & $18267161$ & $-2952005$ & $8361049$\\
$(0,3)$ & $1928392$ & $-5540386$ & $5263384$ & $-8552086$ & $15379599$ & $-21426434$\\
$(1,3)$ & $8680416$ & $-28750603$ & $4508612$ & $-23698918$ & $-34909350$ & $24535707$\\
$(2,3)$ & $-13054902$ & $40025554$ & $-16909428$ & $39059966$ & $8138151$ & $26515405$\\
$(0,4)$ & $-4678774$ & $8260287$ & $-8782505$ & $22596418$ & $-24512208$ & $36455239$\\
$(1,4)$ & $-3629284$ & $12348346$ & $3526152$ & $-4193034$ & $22356854$ & $-21591527$\\
$(0,5)$ & $2507984$ & $-4063735$ & $2227308$ & $-11201019$ & $10036302$ & $-15795308$\\
\bottomrule
\end{tabular}
\end{table}

For $x\in[0,1]$ we write $S(x):=\frac{2x}{1+x^2}$ and $D(x):=\frac{1-x^2}{1+x^2}$. In all charts the last two coordinates $(x_3,x_4)\in[0,1]^2$ parametrize the unit vector $\omega$ by
$$
\omega=\bigl(S(x_3),D(x_3)S(x_4),D(x_3)D(x_4)\bigr).
$$
For the second and the third profile the first two coordinates are $x_1=t$ and $x_2\in[0,1]$ with $(s,h)=(S(x_2),D(x_2))$. We refer to these coordinates as chart $0$. For the first profile, that is, for $0<t\leq\frac{1}{32}$, we use six charts with first coordinates $(x_1,x_2)\in[0,1]\times[0,x_2^*]$, which are given in Table \ref{table: charts}. In each chart one of the numbers $s$ and $h$ and the number $t$ are monomials in $(x_1,x_2)$, and the other one of $s$ and $h$ is the nonnegative square root of one minus the square of the first.

\begin{table}[ht]
\centering
\caption{The six charts for $0<t\leq\frac{1}{32}$.}\label{table: charts}
\footnotesize
\begin{tabular}{clllc}
\toprule
chart&region&coordinates&restrictions&$x_2^*$\\
\midrule
1&$t\leq s\leq\frac{23}{32}$&$s=x_2,\ t=x_1x_2$&$x_1x_2\leq\frac{1}{32}$&$\frac{23}{32}$\\[1mm]
2&$s\leq t$&$s=x_1x_2,\ t=x_2$&&$\frac{1}{32}$\\[1mm]
3&$h\leq t$&$h=x_1x_2,\ t=x_2$&&$\frac{1}{32}$\\[1mm]
4&$h^2\leq t\leq h\leq\frac{23}{32}$&$h=x_1x_2,\ t=x_1^2x_2$&$x_1x_2\leq\frac{23}{32},\ x_1^2x_2\leq\frac{1}{32}$&$1$\\[1mm]
5&$h^3\leq t\leq h^2,\ h\leq\frac{23}{32}$&$h=x_1x_2,\ t=x_1^3x_2^2$&$x_1x_2\leq\frac{23}{32},\ x_1^3x_2^2\leq\frac{1}{32}$&$1$\\[1mm]
6&$t\leq h^3,\ h\leq\frac{23}{32}$&$h=x_2,\ t=x_1x_2^3$&$x_1x_2^3\leq\frac{1}{32}$&$\frac{23}{32}$\\
\bottomrule
\end{tabular}
\end{table}

Since $2(\frac{23}{32})^2>1$, every pair $(s,h)$ with $s^2+h^2=1$ has $s\leq\frac{23}{32}$ or $h\leq\frac{23}{32}$, and the six regions cover all $(t,s)$ with $0<t\leq\frac{1}{32}$ and $0\leq s\leq1$. Each region is the image of the part of $[0,1]\times[0,x_2^*]$ described by the restrictions in the fourth column. For instance, in chart $4$ we have $x_1=\frac th$ and $x_2=\frac{h^2}{t}$. The monomials in the restrictions are nondecreasing in each coordinate. A box of a tree is excluded, by the byte $5$ of Subsection \ref{subsec: certificates}, only if one of the restrictions is violated at its lower corner, where the products are computed with rounding downward, and then the box does not meet the region. In the charts the quantities \eqref{eq: ABMN} and \eqref{eq: varpi} are evaluated by the following expressions, which coincide with the definitions for $t>0$ and are continuous on the closed boxes. In charts $1$ and $2$, the pair $(A,B)$ is the normalization of $(1,x_1)$ and of $(x_1,1)$, respectively. In chart $3$, the pair $(M,N)$ is the normalization of $(x_1,c)$, and in charts $4$, $5$ and $6$ it is the normalization of $(1,c\,\frac th)$ with $\frac th=x_1$, $x_1^2x_2$ and $x_1x_2^2$, respectively. Finally,
$$
d=\frac{1}{s+x_1^3x_2^2},\qquad\frac{1}{s+x_1x_2^2},\qquad\frac{1}{s+x_2}\qquad\text{and}\qquad\frac{x_1}{1+sx_1}
$$
in charts $3$, $4$, $5$ and $6$, respectively. In the remaining cases the definitions themselves are continuous. No equation for $p=\infty$ is used. The boxes reach $t=0$ only as limits of configurations with finite $p$.

The matrices of Section \ref{sec: large} are evaluated as follows. We regard $\varphi$ as a function of $X$ and of $(\alpha_1,\alpha_2,\alpha_3):=(b_-^2,Cb_+^2,|\eta|^2)$, and we denote its partial derivatives with respect to $\alpha_i$ by subscripts $i$. At $\varrho=1$, with $\bar\sigma:=W\mc{P}_W+V\mc{P}_V$, $\bar\rho:=(\mc{P}_W,\mc{P}_V,0)$, $\pi_i:=\delta_{i1}-W$ and $\pi_i':=\delta_{i2}-V$,
\begin{equation}\label{eq: phi derivatives}
\begin{aligned}
\varphi_i&=-\tfrac12-\bar\sigma+\bar\rho_i,\qquad\varphi_{Xi}=\mc{P}_{XW}\pi_i+\mc{P}_{XV}\pi_i',\\
\varphi_{ij}&=\tfrac12+2\bar\sigma-\bar\rho_i-\bar\rho_j+\mc{P}_{WW}\pi_i\pi_j+\mc{P}_{WV}(\pi_i\pi_j'+\pi_i'\pi_j)+\mc{P}_{VV}\pi_i'\pi_j',
\end{aligned}
\end{equation}
while $\varphi_X=\mc{P}_X$ and $\varphi_{XX}=0$. A velocity $(\dot X,\dot b_-,\dot b_+,\dot\eta)$ induces
$$
\dot\alpha=\bigl(2b_-\dot b_-,\ 2Cb_+\dot b_+-\tfrac{33}{20}b_+^2\dot X,\ 2\eta\cdot\dot\eta\bigr),
$$
and the Hessian of $F$ on this velocity is the Hessian of $\varphi$ in $(X,\alpha)$ on $(\dot X,\dot\alpha)$ plus
$$
2\varphi_1\dot b_-^2+\varphi_2\bigl(2C\dot b_+^2-\tfrac{33}{5}\,b_+\dot X\dot b_+\bigr)+2\varphi_3|\dot\eta|^2+\tfrac{33}{10}\,L_+\dot X\dot b_+.
$$
In particular
$$
F_X=\mc{P}_X-\tfrac{33}{20}\,b_+^2\varphi_2+\tfrac{33}{20}\,L_+b_+\qquad\text{and}\qquad F_{XX}=-\tfrac{33}{10}\,b_+^2\varphi_{X2}+\bigl(\tfrac{33}{20}\,b_+^2\bigr)^2\varphi_{22}.
$$
The derivative $f'$ is singular at $X=0$, but it enters only through the products $X\Omega$, $XE_\varkappa$ and $sG_i$, which are regular. To reduce cancellation, the polynomial $\mc{P}$ is expanded around a point $(\frac{i}{8},\frac{j}{8})$ near the center of the range of $(W,V)$ on the box. This translation is carried out exactly, with the common denominator $8^5\cdot10^7$. The cubic polynomials $Q(\tau)$ and $O(\tau)$ are products of the affine matrix $\mc{R}_*(\tau)$, or $E(\tau)$, with two affine factors. If such a product $\mathbf{D}^\top\mathbf{R}\mathbf{D}$ has the values $\mathbf{D}_0$, $\mathbf{D}_1$ and $\mathbf{R}_0$, $\mathbf{R}_1$ of its factors at $\tau=0$ and $\tau=1$, then its Bernstein coefficients in \eqref{eq: Bernstein cubic} with the indices $0$ and $3$ are $\mathbf{D}_0^\top\mathbf{R}_0\mathbf{D}_0$ and $\mathbf{D}_1^\top\mathbf{R}_1\mathbf{D}_1$, and those with the indices $1$ and $2$ are
$$
\tfrac13\bigl(\mathbf{D}_0^\top\mathbf{R}_1\mathbf{D}_0+2\sym(\mathbf{D}_0^\top\mathbf{R}_0\mathbf{D}_1)\bigr)\qquad\text{and}\qquad\tfrac13\bigl(\mathbf{D}_1^\top\mathbf{R}_0\mathbf{D}_1+2\sym(\mathbf{D}_0^\top\mathbf{R}_1\mathbf{D}_1)\bigr),
$$
where $\sym\mathbf{M}:=\frac12(\mathbf{M}+\mathbf{M}^\top)$. The Bernstein coefficient with index $m$ of an affine term is its value at $\tau=\frac m3$.

\begin{table}[ht]
\centering
\caption{The trees of Section \ref{sec: large}. Each row gives the profile, the chart, the intervals of the coordinates $x_1$ and $x_2$ of the root box, and the numbers of leaves and of excluded boxes.}\label{table: trees}
\footnotesize
\begin{tabular}{ccccrr}
\toprule
profile&chart&$x_1$&$x_2$&leaves&excluded\\
\midrule
1 & 1 & $[0,1]$ & $[0,\tfrac{23}{32}]$ & 74{,}604 & 1{,}854\\[0.6mm]
1 & 2 & $[0,1]$ & $[0,\tfrac{1}{32}]$ & 1{,}131 & 0\\[0.6mm]
1 & 3 & $[0,1]$ & $[0,\tfrac{1}{32}]$ & 1{,}435 & 0\\[0.6mm]
1 & 4 & $[0,1]$ & $[0,1]$ & 16{,}477 & 1{,}151\\
1 & 5 & $[0,1]$ & $[0,1]$ & 53{,}595 & 1{,}626\\
1 & 6 & $[0,1]$ & $[0,\tfrac{23}{32}]$ & 81{,}051 & 1{,}994\\[0.6mm]
2 & 0 & $[\tfrac{1}{32},\tfrac{27}{512}]$ & $[0,1]$ & 128{,}242 & 0\\[0.6mm]
2 & 0 & $[\tfrac{27}{512},\tfrac{19}{256}]$ & $[0,1]$ & 67{,}233 & 0\\[0.6mm]
2 & 0 & $[\tfrac{19}{256},\tfrac{49}{512}]$ & $[0,1]$ & 45{,}154 & 0\\[0.6mm]
2 & 0 & $[\tfrac{49}{512},\tfrac{15}{128}]$ & $[0,1]$ & 31{,}170 & 0\\[0.6mm]
3 & 0 & $[\tfrac{15}{128},\tfrac{53}{256}]$ & $[0,1]$ & 105{,}560 & 0\\[0.6mm]
3 & 0 & $[\tfrac{53}{256},\tfrac{19}{64}]$ & $[0,1]$ & 56{,}646 & 0\\[0.6mm]
\bottomrule
\end{tabular}
\end{table}

\begin{proof}[Proof of Lemma \ref{lem: verification large}]
There are $12$ trees, whose root boxes are listed in Table \ref{table: trees}. The program checks that the roots with chart $0$ cover the interval $[\frac{1}{32},\frac{19}{64}]$ of $t$ without gaps and that the roots of the six charts are the full domains of Table \ref{table: charts}. On every leaf box it evaluates the enclosures of the coordinates, of the quantities \eqref{eq: ABMN}, \eqref{eq: varpi} and \eqref{eq: sphere}, of the derivatives \eqref{eq: phi derivatives} and of all matrices of Section \ref{sec: large}. It certifies that $k$ is positive, that $\widehat E(0)$ and $\widehat E(1)$ are positive definite, that the matrix with the diagonal blocks $I$ and the off-diagonal block $\Gamma_K$ is positive definite, that $J$ is positive, and that $O_{[m]}$ and $Q_{[m]}$ are positive definite for $m\in\{0,1,2,3\}$. All trees are complete. They have $1{,}337{,}834$ nodes in total, of which $662{,}298$ are leaves that pass all tests and $6{,}625$ are excluded boxes, and their maximal depth is $26$.
\end{proof}

\subsection{Results, cross-checks and reproduction}\label{subsec: results}
The verification package contains the two verifying programs, which are written in C\texttt{++} and use no library beyond the standard one, the data described above, and scripts which compile and run the programs and check the coverings. The programs require a compiler with signed integers of $128$ bits and must be compiled with assertions enabled. The run reported in the proofs above was carried out with the GNU compiler, version 16.2, on a laptop computer with ten parallel processes, and it took about $21$ minutes. The processor time was about $1.5$ hours for the $46$ trees of Section \ref{sec: intermediate} and about $18$ minutes for the $12$ trees of Section \ref{sec: large}. The package also contains the script for the tables of Section \ref{sec: gaussian}, which is described in Subsection \ref{subsec: gaussian tables}.

The formulas of Sections \ref{sec: intermediate} and \ref{sec: large} are lengthy, and an error in their implementation would not be detected by the verification itself. The package therefore contains two further programs which compare the matrices computed by the verifier with a direct computation. They form the function \eqref{eq: objective intermediate} or \eqref{eq: objective large} in Cartesian coordinates in dimension four, differentiate it twice by exact arithmetic with second order jets, insert Hessians which satisfy the first order conditions, and compare the result entry by entry, in rational arithmetic, with the quantities of the verifier. For Section \ref{sec: intermediate} these are $(g_i)_1$, $L$ and the matrices $\widehat E$, $\mc{O}$ and $[\mathbf{q}]$. For Section \ref{sec: large} they are $J$ and the matrices $E(\tau)$, $O(\tau)$ and $Q(\tau)$, where $\widehat E(\tau)$ is obtained from $E(\tau)$ by the change of basis in \eqref{eq: E hat large}, and the comparison includes the vanishing of all cross terms between the blocks. This is done at $46$ rational configurations for Section \ref{sec: intermediate}, with $3{,}312$ entries, and at $18$ configurations for Section \ref{sec: large}, with $3{,}042$ entries, and all entries agree. These comparisons are checks of the implementation at finitely many points. They are not part of the proof, which consists of the derivations in the text and of the verification on the boxes. In addition, the second order condition \eqref{eq: cancellation} and the decomposition leading to Proposition \ref{prop: criterion large} were compared numerically, in dimension five and with randomly chosen Hessians, with second derivatives of \eqref{eq: objective large} computed by finite differences in high precision.

\subsection{The tables of Section \ref{sec: gaussian}}\label{subsec: gaussian tables}
The numbers in Tables \ref{table: spread} and \ref{table: Bernstein} are obtained by exact rational arithmetic. For Table \ref{table: spread} the five polynomials $\gamma_0,\dots,\gamma_4$ are formed from \eqref{eq: G integrand} with the rational constants given there, and their Bernstein coefficients on the three intervals are computed by \eqref{eq: Bernstein}. For Table \ref{table: Bernstein} the polynomials are formed from the entries of Table \ref{table: coefficients} on the curves listed in the proof of Lemma \ref{lem: L positive}.

The entries of Table \ref{table: coefficients} are values of integrals, and they are evaluated as follows. The expectation in \eqref{eq: L scalar} is an integral with respect to the measure $e^{-\rho}\,d\rho\otimes\frac1\pi\,d\varphi$ on $(0,\infty)\times(0,\pi)$, with $c=\cos\varphi$. We split it according to the sign $\varsigma$ of $c$. On each half circle the moments of $c$ are
$$
m_i:=\frac1\pi\int_{\{\varsigma\cos\varphi>0\}}\cos^i\varphi\,d\varphi,
$$
and they satisfy $m_0=\frac12$, $m_1=\frac{\varsigma}{\pi}$ and $m_i=\frac{i-1}{i}m_{i-2}$ for $i\geq2$.
For a fixed sign let $\alpha:=a_0+\varsigma a_1$ and $\beta:=b_0+\varsigma b_1$. By \eqref{eq: height} and \eqref{eq: recentering},
$$
T=\begin{cases}t_0&\text{for }\rho\leq\rho_1,\\ \alpha\rho+\beta&\text{for }\rho\geq\rho_1,\end{cases}\qquad\text{and}\qquad m=\begin{cases}0&\text{for }\rho\leq\rho_2,\\ \varsigma\bigl(\theta\rho-\frac\delta2\bigr)&\text{for }\rho\geq\rho_2,\end{cases}
$$
where $\rho_1:=\frac{t_0-\beta}{\alpha}$ and $\rho_2:=\frac{\delta}{2\theta}$,
and $0<\rho_1<\rho_2$ in all cases. On each of the three intervals of $\rho$ determined by $\rho_1$ and $\rho_2$ the integrand of \eqref{eq: L scalar} is a polynomial in $q$, $h$, $y$, $\chi$, $c$ and $\rho$, divided by $T$ or by $T(T+\mu_1)$. Using $\frac{\mu_1}{T(T+\mu_1)}=\frac1T-\frac{1}{T+\mu_1}$, we are left with the integrals
$$
I_i(a):=\int_a^\infty\rho^ie^{-\rho}\,d\rho\qquad\text{and}\qquad K_i(a;\beta'):=\int_a^\infty\frac{\rho^i}{\alpha\rho+\beta'}\,e^{-\rho}\,d\rho
$$
for $a\in\{0,\rho_1,\rho_2\}$ and $\beta'\in\{\beta,\beta+\mu_1\}$, where the second kind occurs only for $a\geq\rho_1$. They satisfy $I_0(a)=e^{-a}$, the recurrences
$$
I_i(a)=a^ie^{-a}+i\,I_{i-1}(a)\qquad\text{and}\qquad K_i(a;\beta')=\frac{1}{\alpha}\bigl(I_{i-1}(a)-\beta'K_{i-1}(a;\beta')\bigr)
$$
for $i\geq1$, and
$$
\begin{aligned}
&K_0(a;\beta')=\frac{e^{-a}}{\alpha}\,\mathrm{E}\Bigl(a+\frac{\beta'}{\alpha}\Bigr),\\
&\mathrm{E}(x):=e^x\int_x^\infty\frac{e^{-r}}{r}\,dr=e^x\Bigl(-\gamma_{\mathrm E}-\log x-\sum_{j\geq1}\frac{(-x)^j}{j\cdot j!}\Bigr),
\end{aligned}
$$
where $\gamma_{\mathrm E}$ is Euler's constant. All arguments of $\mathrm{E}$ which occur lie in the interval $(\frac15,7)$. For example, the coefficient $\ell_4$ of $h^2$ stems from the term $\mu_4^2h^2\varkappa_0^2$ of $P_c$ alone, and
$$
\ell_4=-\frac{\mu_4^2\varkappa_0^2}{8}\sum_{\varsigma=\pm1}\Bigl(\frac{1-e^{-\rho_1}}{t_0}+K_0(\rho_1;\beta)\Bigr),
$$
which equals $-0.5544$ to four decimal places in the first row. The remaining coefficients are obtained in the same way from the coefficients of the monomials in $q$, $h$, $y$ and $\chi$. Thus every entry of Table \ref{table: coefficients} is a finite combination, with rational coefficients, of the numbers $\frac1\pi$, $e^{-\rho_1}$, $e^{-\rho_2}$ and of values of $\mathrm{E}$ at explicit rational points. These numbers can be enclosed to any accuracy by elementary means, for instance by the Taylor series of the exponential function, by the series above, whose terms are bounded by $\frac{7^j}{j\cdot j!}$, and by Machin's formula for $\pi$. The proof of Lemma \ref{lem: L positive} requires each entry with an error of less than one unit of the table, that is, less than $10^{-4}$. The verification package contains a script which carries out the expansion in exact rational arithmetic and evaluates the integrals by the formulas above with $40$ significant digits. The same script recomputes all integrals by numerical quadrature, without the recurrences, and the two computations agree to $30$ digits. All $105$ entries agree with the table to within half a unit. In addition, the inequality of Proposition \ref{prop: slice} was tested numerically for randomly chosen matrices $A$.

\section*{Computational verification}
The proofs of Theorems \ref{thm: conjecture}--\ref{thm: main B} and Corollary \ref{cor: Liouville} rely on the computer-assisted verification of the matrix inequalities in Lemmas \ref{lem: verification intermediate} and \ref{lem: verification large}. The verification uses exact integer arithmetic and rigorous enclosures over closed parameter boxes, as described in Appendix \ref{app: verification}. The argument of Section \ref{sec: gaussian} requires the $105$ coefficients in Table \ref{table: coefficients} to be evaluated with an absolute error of less than $10^{-4}$ each. The Bernstein coefficients underlying Tables \ref{table: spread} and \ref{table: Bernstein} are computed in exact rational arithmetic. The accompanying verification package~\cite{LeeOhVerification} contains the source code, the certificates and instructions for reproducing these computations.

\section*{Funding}
T. Lee was supported by the National Research Foundation of Korea (NRF) grant funded by the Korean government [grant number RS-2023-00211258].
J. Oh was supported by the National Research Foundation of Korea (NRF) grant funded by the Korean government [grant numbers RS-2025-00555316 and RS-2025-25415411].

\section*{Conflict of interest}
The authors declare no conflict of interest.

\section*{AI methodology}
The authors used ChatGPT (OpenAI) in developing and checking the mathematical arguments, preparing the verification programs, and writing the manuscript.

In the Gaussian argument, ChatGPT assisted in developing the estimates for the second and fourth Hermite components in Lemma \ref{lem: master}, the angular inequality in Proposition \ref{prop: slice}, and the polynomial bounds in Lemmas \ref{lem: spread} and \ref{lem: L positive} that yield the explicit range $2<p\leq\frac{113}{50}$. In the two-point arguments, it assisted in checking the second variation formulas and the resulting matrix inequalities in Sections \ref{sec: two-point}--\ref{sec: large}. It also contributed to the implementation and testing of the verification programs.

The authors have reviewed the mathematical arguments and the computational procedures and take full responsibility for the originality and correctness of the results, the accuracy of the references, and the content of the manuscript.

\bibliographystyle{scplain}
\bibliography{ref}
\end{document}